\documentclass[11pt]{amsart}

\usepackage{amsmath,amssymb,graphicx,microtype}
\usepackage[letterpaper,hmargin=1.10in,top=.84in,bottom=.84in,footskip=20pt]{geometry}
\usepackage{booktabs,placeins}

\usepackage[hidelinks,pdfversion=1.7]{hyperref}
\hypersetup{
  pdfauthor={R. \.Inan\c{c} Baykur and Noriyuki Hamada},
  pdftitle={Exotic symplectic S2 x S2 and CP2 \# CP2-bar via pencils}
}

\newtheorem{mainthm}{Theorem}

\newtheorem{prop}{Proposition}[section]
\newtheorem{lemma}[prop]{Lemma}
\theoremstyle{remark}
\newtheorem{remark}[prop]{Remark}

\newcommand{\Z}{\mathbb Z}
\newcommand{\CP}{\mathbb{CP}^2}
\newcommand{\CPb}{\overline{\mathbb{CP}}^2}
\newcommand{\eps}{\varepsilon}
\DeclareMathOperator{\Mod}{Mod}
\DeclareMathOperator{\PD}{PD}

\allowdisplaybreaks[2]
\title{Exotic symplectic $S^2\times S^2$ and $\CP\#\CPb$ via pencils}
\author[R. \.I. Baykur]{R. \.Inan\c{c} Baykur}
\address{Department of Mathematics and Statistics, University of Massachusetts, Amherst, MA 01003, USA}
\email{inanc.baykur@umass.edu}
\author[N. Hamada]{Noriyuki Hamada}
\address{Institute of Mathematics for Industry, Kyushu University, Fukuoka 819-0395, Japan}
\email{hamada@imi.kyushu-u.ac.jp}
\date{}
\begin{document}
\begin{abstract}
We construct symplectic Lefschetz pencils of genus nine with eight base points, whose total spaces are exotic symplectic $S^2\times S^2$ and $\CP\#\CPb$. The pencils are prescribed by explicit positive factorizations, obtained by the breeding technique introduced by the authors using genus--$1$ and genus--$3$ pencils.
\end{abstract}
\maketitle
\section{Introduction}\label{intro}
We construct exotic symplectic $4$--manifolds via Lefschetz pencils whose monodromies are prescribed by explicit positive factorizations in the mapping class group of a fiber. Our main theorem presents the smallest examples:

\begin{mainthm}\label{main}
There are genus--$9$ Lefschetz pencils $(X_\eps,f_\eps)$, $\eps=0,1$, with eight base points, where $X_0$ and $X_1$ are minimal symplectic $4$--manifolds homeomorphic but not diffeomorphic to $S^2\times S^2$ and $\CP\#\CPb$, respectively. Their monodromies are given by the positive factorizations
\begin{equation}\label{mainword}
 t_{c_{44}^\eps}\cdots t_{c_2^\eps}t_{c_1^\eps}
       =t_{\delta_1}\cdots t_{\delta_8} \quad\text{in }\Mod(\Sigma_9^8),
\end{equation}
where Figures~\ref{cycles0} and~\ref{cycles1} give the nonseparating curves $c_i^\eps$ and the dots mark the boundaries $\delta_j$.
\end{mainthm}

The exoticity follows from the topology of the pencils, since, by the first author's work~\cite[Lemma~2]{B}, a genus--$g$ Lefschetz pencil on either standard rational surface $S^2\times S^2$ or $\CP\#\CPb$ has at least $2g-2$ base points. For $g=9$ this is twice as many as we have. The proof rests on Taubes' study of Seiberg--Witten equations on symplectic $4$--manifolds~\cite{Tau,TauGr}.

We generalize the theorem in two notable ways. In Theorem~\ref{larger} we show that partially conjugating~\eqref{mainword} by powers of the same Dehn twist gives pencils on symplectic $4$--manifolds with fundamental group $\Z_d$ for any $d\geq1$. These lift to pencils on exotic symplectic copies of $\#_{2d-1}(S^2\times S^2)$ and $\#_{2d-1}(\CP\#\CPb)$. In Theorem~\ref{infinite} we prove that other surgeries on the Lagrangian torus realizing this conjugation in $X_\eps$ give infinitely many pairwise nondiffeomorphic nonsymplectic $4$--manifolds homeomorphic to $X_\eps$. So in fact, all the symplectic and nonsymplectic exotica we obtain in Theorems~\ref{main}--\ref{infinite} come from one equation, namely~\eqref{cyclicword}!

Building on the Alp\"oge--Claude construction in~\cite{AC}, Kronheimer~\cite{K} and Szab\'o~\cite{S} have very recently given examples of exotic symplectic $S^2\times S^2$ and $\CP\#\CPb$, respectively. We do not know whether our $4$--manifolds are diffeomorphic to theirs.

The construction of exotica on small rational surfaces has a long and rich history, drawing on a variety of techniques from geometry and topology. This includes work due to Donaldson, Gompf, Fintushel--Stern, J.~Park, Stipsicz--Szab\'o, Akhmedov--D.~Park and Baldridge--Kirk, among many others~\cite{ABP,AP,AP2,BK,Ba,D,FPS,FSR,FSK,FS,FrM,FrMII,GN,Ki,Kotschick,LP,P,PSS,SS,Sz}. While the recently announced counterexamples to the smooth $4$--dimensional Poincar\'e conjecture~\cite{AC,OA} would give even smaller exotica, these of course cannot be symplectic. For either standard rational surface $X=S^2\times S^2$ or $\CP\#\CPb$, the connected sum of $X$ with any of these homotopy $4$--spheres is still diffeomorphic to $X$~\cite[Theorem~A]{Bstab}.

How much does a geometric structure constrain the diffeomorphism type of a $4$--manifold? By Yau's theorem~\cite[Theorem~5]{Y}, a complex surface homotopy equivalent to $\CP$ is biholomorphic, and thus oriented diffeomorphic, to $\CP$. Whether an exotic $S^2\times S^2$ or $\CP\#\CPb$ admits a complex structure, i.e., whether a simply connected fake quadric exists, is open~\cite[Problems~4, $4'$ and~6]{CCCK} (see also~\cite{B0}). We do not know if $X_0$ or $X_1$ is complex, though our pencils and the resulting fibrations are nonholomorphic (Remark~\ref{hol}).

In Section~\ref{topology} we prove Theorem~\ref{main} assuming~\eqref{mainword}. Using the fundamental group and mod~$2$ homology calculations of Appendix~\ref{polygon}, we determine the homeomorphism types by Freedman's theorem~\cite{F}. In Sections~\ref{ellsec}--\ref{torsec} we build the genus--$9$ fibers and breed in the genus--$1$ pencils, and in Section~\ref{gthree} we complete both breedings with a genus--$3$ pencil.

In the \emph{breeding} construction introduced by the authors~\cite{B,H} (see also~\cite{Alt,AltFour,ArB,BH,BH0,BHS,HHtorus,Hu,L}), we embed the regular fibers of several pencils, minus small disks about the base points, in a surface of higher genus. We then cancel negative boundary twists from one pencil against positive twists from the others. The intermediate pencils can be achiral, whose total spaces need not be, and often won't be, symplectic~\cite[Remark~16]{BH}.

In our construction, we start by breeding lantern relations into a 4-holed torus relation. This gives a new relation on $\Sigma_1^{12}$ with $22$ positive twists in the interior. We glue two copies of this building block along eight pairs of boundary components to form the fiber surface $\Sigma_9^8$. Here there are two gluings we consider, each giving $44$ positive and $56$ negative twists on $\Sigma_9^8$. After Hurwitz moves, we breed in five genus--$1$ pencils, and then a genus--$3$ pencil and a few more lanterns. After all we match and cancel all $56$ negative twists against $56$ positive ones. Also see Remark~\ref{count}.

One can also check~\eqref{mainword} directly. Take the polygons~\eqref{polygons} and the words in Tables~\ref{evenwords} and~\ref{oddwords}, and follow the images of arcs cutting $\Sigma_9^8$ into a disk (Remark~\ref{directcheck}). These words also give the fundamental group relators. Both checks are included in \texttt{pencils.g}.

\subsection*{Conventions and background}
All manifolds and maps in this article are smooth. We refer the reader to~\cite{BH,GS} for background on Lefschetz pencils and positive factorizations, and to~\cite{FM} for mapping class groups. Write $\Sigma_g^b$ for the compact connected oriented surface of genus $g$ with $b$ boundary components, omitting $b$ when it is zero. In $\Mod(\Sigma_g^b)$, diffeomorphisms preserve orientation and fix the boundary pointwise, as do isotopies. We take curves up to isotopy and denote the right-handed Dehn twist about $c$ by $t_c$.

Mapping classes act from right to left; paths are concatenated from left to right. Our group notation is $\bar u=u^{-1}$, $[u,v]=uv\bar u\bar v$, $u^v=vuv^{-1}$, with $\Z_n$ the cyclic group of order $n$. To form $(W)^\phi$, replace each twist $t_c$ in $W$ by $\phi t_c\phi^{-1}=t_{\phi(c)}$.

The pencils and fibrations over $S^2$ considered here have connected regular fibers and positive critical points. We take the critical values to be distinct, perturbing slightly when we pass to covers. A fiber of a pencil means its closure. Blowing up the $b$ base points of a genus--$g$ pencil gives a fibration with $b$ disjoint $(-1)$--sections. Blowing down these sections recovers the pencil.

The pencil monodromy is a positive factorization $t_{u_n}\cdots t_{u_1}=t_{\delta_1}\cdots t_{\delta_b}$ in $\Mod(\Sigma_g^b)$, where the $\delta_i$ are the boundary components. We cap them off to get the fibration monodromy, a factorization of the identity in $\Mod(\Sigma_g)$.

Each $u_i$ is a \emph{vanishing cycle}, a simple closed curve in a regular fiber which collapses to a point in a singular fiber. We list them in the order in which the twists act. In Figures~\ref{cycles0} and~\ref{cycles1} the surface is the double of a disk with nine holes, punctured at the outer dots. Solid arcs are in front and dashed arcs in back. We underline the twist moving unchanged in the following positive and negative Hurwitz moves, respectively,
\begin{equation}\label{hurwitz}
 \underline{t_v}\,t_u\ \sim\ t_{t_v(u)}t_v,\qquad
 t_v\,\underline{t_u}\ \sim\ t_u t_{t_u^{-1}(v)}.
\end{equation}
We usually keep the curve labels under Hurwitz moves. When we need to distinguish a curve after these moves, we put a tilde over its name. Since the boundary multitwist is central, we can also cyclically permute its factorizations.

\enlargethispage{2\baselineskip}
\subsection*{Acknowledgements}
The first author was partially supported by the NSF grant DMS-2506431 and by a Simons Foundation Travel Grant. The second author was partially supported by JSPS KAKENHI Grant Numbers 25K24558, 25K06980, and 25K15247. We used OpenAI's ChatGPT to verify the monodromy calculations, generate figures, carry out the initial fundamental group calculations, and assist with the final editing.

\clearpage
\section{Proof of the main theorem}\label{topology}
Theorem~\ref{main} will follow from Proposition~\ref{monodromy} and Proposition~\ref{groups}, which we prove in Section~\ref{completion} and Appendix~\ref{polygon}, respectively.

By Proposition~\ref{monodromy}, each factorization in~\eqref{mainword} gives a genus--$9$ Lefschetz fibration with eight disjoint $(-1)$--sections. Blowing them down we get a pencil $(X,f)=(X_\eps,f_\eps)$ with eight base points. Let $F$ be a regular fiber. We kill the vanishing cycles in $\pi_1(\Sigma_9)$ to obtain $\pi_1(X)$ by van Kampen. Now Proposition~\ref{groups} tells us that we have killed the whole group.

Every fiber is irreducible and meets the base locus. We can therefore take a symplectic form $\omega$ supporting the pencil with $[\omega]=\PD[F]$, by Gompf~\cite{G}. From the genus, the $44$ critical points and the eight base points, we calculate
\[
 \mathrm e(X)=4-4\cdot9+44-8=4,\qquad b_2(X)=2 .
\]
Now $\sigma(X)\in\{-2,0,2\}$, and $(\mathrm e(X)+\sigma(X))/4$ is an integer since $X$ is almost complex. Thus $\sigma(X)=0$. Applying the Chern number formula and adjunction to $F$, we get
\[
 c_1^2(X)=2\mathrm e(X)+3\sigma(X)=8,\qquad
 \langle c_1(X),[F]\rangle=2-2\cdot9+8=-8.
\]
It follows that $c_1(X)+\PD[F]\in F^\perp$ has square zero. Now $F^\perp$ is negative definite. We therefore get $c_1(X)=-\PD[F]$ over $\mathbb R$, and the equality holds over $\Z$ too, since $H^2(X;\Z)$ has no torsion.

If there were a symplectic exceptional sphere, its pairing with $c_1(X)=-[\omega]$ would be $1$, whereas its area is positive. Thus $X$ is minimal, and since it is simply connected, it is irreducible~\cite{HK}.

Let us now look at the parity of the intersection form. We have $w_2(X)=\PD[F]\bmod 2$ and the exact sequence
\[
 H_2(X;\Z_2)\xrightarrow{\ \cdot [F]\ }\Z_2
 \longrightarrow H_1(X\setminus F;\Z_2)\longrightarrow 0.
\]
The middle map sends $1$ to a meridian of the fiber. Now remove a regular fiber and all eight sections from the blown-up pencil. Up to homotopy, the complement is $\Sigma_9^8$ with the vanishing thimbles attached. Its eight boundary curves give the fiber meridians.

By Proposition~\ref{groups}, this meridian is zero in mod~$2$ homology if and only if $\eps=1$. Exactness then says that intersection with $[F]$ is onto precisely in this case, or equivalently, $w_2(X)\ne0$ precisely when $\eps=1$.

Thus the intersection forms of $X_0$ and $X_1$ are the hyperbolic form and $\langle 1\rangle\oplus\langle -1\rangle$, respectively. By Freedman's theorem~\cite{F}, $X_0$ is homeomorphic to $S^2\times S^2$ and $X_1$ to $\CP\#\CPb$. By the first author's work~\cite[Lemma~2]{B}, a genus--$9$ Lefschetz pencil on either standard rational surface~\cite{LLruled} has at least $16$ base points. Since our pencils have only eight, both $X_0$ and $X_1$ are exotic.\hfill$\square$

\begin{remark}\label{hol}
Let us point out that we cannot make even one regular fiber $F$ of either pencil a complex curve for any complex structure on $X$ compatible with the orientation. Indeed, conjugating the complex structure if necessary, adjunction as above would give $K_X=\PD[F]$. Since $X$ is simply connected and $b^+(X)=1$, it would be K\"ahler with $q=p_g=0$. Now $q=0$ implies that a holomorphic line bundle is determined by its first Chern class, so $F$ would be a canonical divisor, contradicting $p_g=0$.

How about the Lefschetz fibrations we get by blowing up the base points? Here one has to be a little more careful, since even if the fibration on the blow-up $Y$ were holomorphic, the eight disjoint $(-1)$--sections $E_i$ need not be. But adding a sufficiently large multiple of the pullback of an area form on the base to a K\"ahler form on $Y$, we can make all the $E_i$ symplectic. By the argument in~\cite[proof of Theorem~1]{HK}, each $[E_i]$ is then represented by an effective divisor, possibly reducible. Denote a regular fiber of the fibration by $G$ and put $A=\sum [E_i]$, identifying homology and cohomology by Poincar\'e duality. Since $K_Y^2=G^2=0$ and by adjunction $K_Y\cdot G=16$ and $K_Y\cdot E_i=-1$, we have
\[
 (G+A)^2=8,\qquad (K_Y-G-2A)\cdot(G+A)=(K_Y-G-2A)^2=0 .
\]
Thus $K_Y=G+2A$, again a contradiction since $q=p_g=0$ for $Y$ as well.
\end{remark}

\clearpage
\section{A 12-holed torus relation}\label{ellsec}
In this section we derive the relation we will use for both of our constructions. We start with a 4-holed torus relation and successively breed in lantern relations.

Let $E=\Sigma_1^{12}$, with boundary components $\delta^E_1,\ldots,\delta^E_4$, $v_1,\ldots,v_4$ and $h_1,\ldots,h_4$. The four $\delta^E_j$ will give base points of our pencils. Put $\Delta_E=t_{\delta^E_1}t_{\delta^E_2}t_{\delta^E_3}t_{\delta^E_4}$.
\begin{lemma}\label{ell}
For the curves $a_1,\ldots,a_{22}$ on $E$ in Figure~\ref{toruscurves} (see also Table~\ref{input}), we have
\begin{equation}\label{eqell}
 W:=t_{a_{22}}\cdots t_{a_2}t_{a_1}
 =\Delta_E\, t_{v_1}^3\cdots t_{v_4}^3\,t_{h_1}^4\cdots t_{h_4}^4
 \quad\text{in }\Mod(\Sigma_1^{12}).
\end{equation}
\end{lemma}

Note that the 12-holed torus relation~\eqref{eqell} prescribes a non-relatively minimal elliptic Lefschetz fibration on $E(1)$ blown up at ten points with four $(-1)$--sections, four $(-3)$--sections and four $(-4)$--sections. Thus~\eqref{eqell} does not prescribe a Lefschetz pencil with twelve base points. The ten separating vanishing cycles account for these blow-ups.

For each separating $a_i$ we denote by $D_i$ the pair of pants it cuts off together with two of the $v_j,h_j$. For instance, $a_{21}$ cuts off $v_1$ and $h_2$ (Figure~\ref{toruscurves}).

\subsection{Lantern substitutions}
We will use a variation of the lantern breeding in~\cite[Section~2.3, Figure~4]{H}, allowing up to three successive lantern substitutions.

\begin{figure}[!htbp]
\centering
\includegraphics[page=3,width=.937\linewidth]{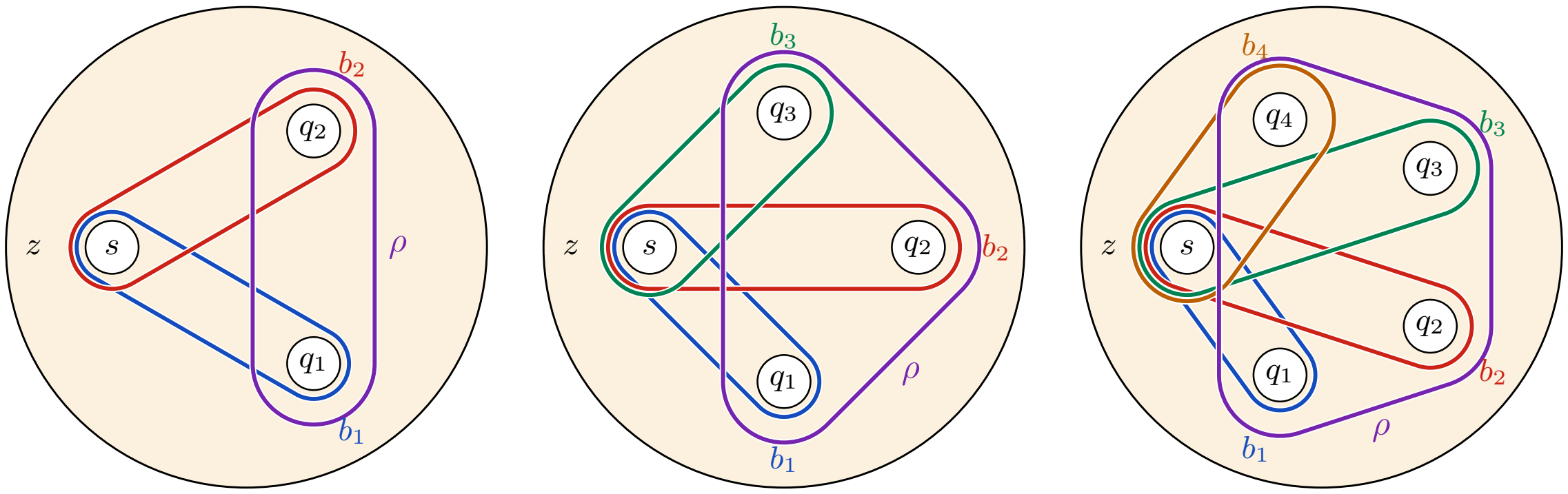}
\caption{The lantern relation on $\Sigma_0^4$ and the daisy relations on $\Sigma_0^5$ and $\Sigma_0^6$. The curves $b_1,\ldots,b_r$ are taken in counterclockwise order about $s$.}\label{lanternfig}
\end{figure}

\begin{figure}[!p]
\centering
\includegraphics[page=59,width=.995\linewidth]{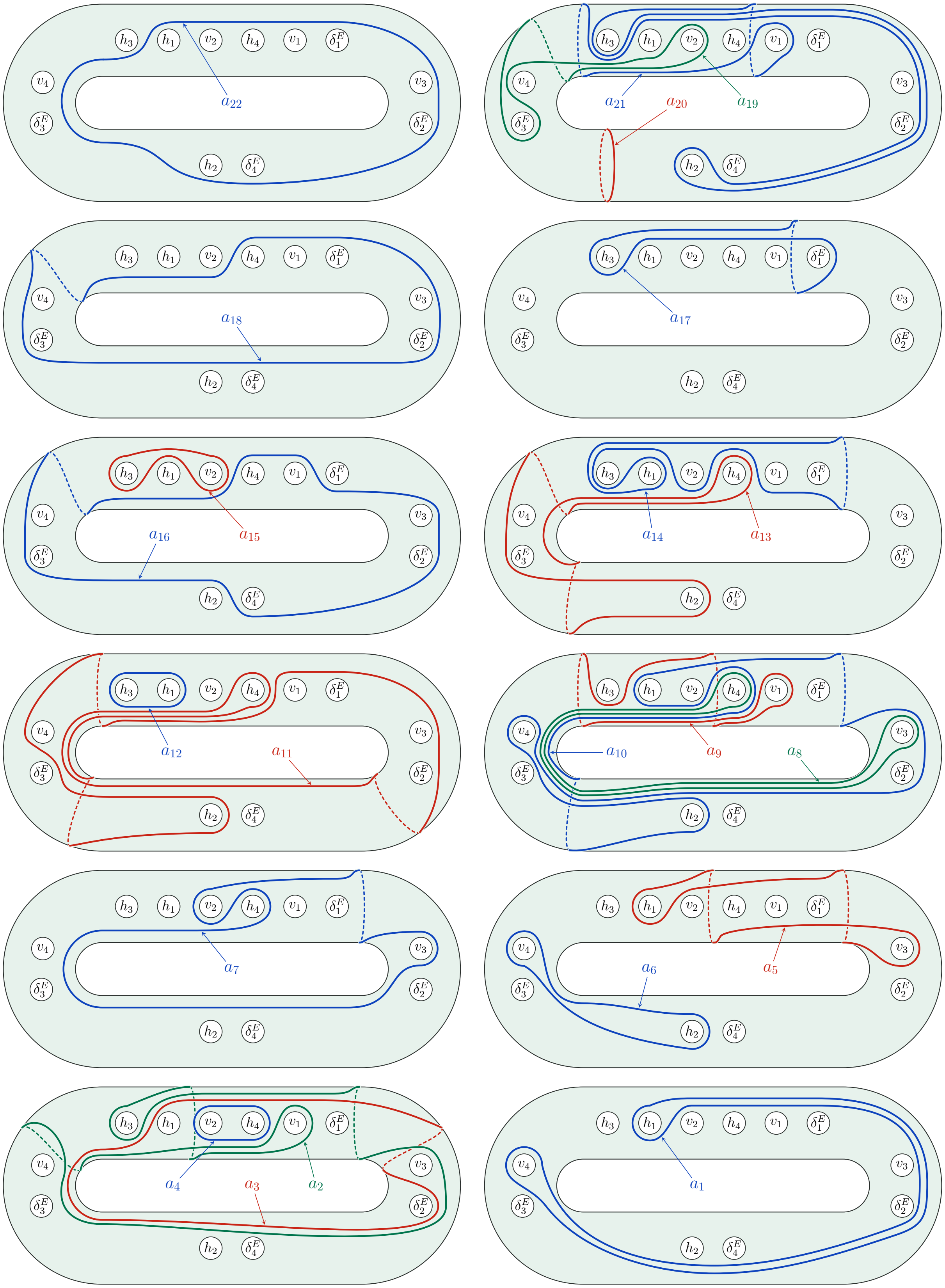}
\caption{The vanishing cycles $a_{22},\ldots,a_1$ of Lemma~\ref{ell}, read row by row from left to right as their twists appear in~$W$. Curves drawn together are disjoint, so their twists commute. Dashed arcs lie on the back of~$E$.}\label{toruscurves}

\end{figure}

For $r=2,3,4$ denote the boundary components of $\Sigma_0^{r+2}$ by $s,z,q_1,\ldots,q_r$ as in Figure~\ref{lanternfig}. Let $b_i$ encircle $s,q_i$ along the straight arc joining them, and $\rho$ encircle $q_1,\ldots,q_r$. The daisy relation of Endo, Mark and Van Horn-Morris~\cite{EMV} (see also~\cite[Proposition~11 and Remark~12]{BKM}) reads
\begin{equation}\label{daisy}
 t_\rho\,t_{b_r}\cdots t_{b_1}
       =t_z\,t_s^{r-1}t_{q_1}\cdots t_{q_r}.
\end{equation}

Indeed, let $\rho_j$ encircle $q_1,\ldots,q_j$ and $z_j$ encircle $s,q_1,\ldots,q_j$, following their cyclic order in the figure. Thus $\rho_1=q_1$, $z_1=b_1$, $\rho_r=\rho$ and $z_r=z$. For $j=2,\ldots,r$ the ordinary lantern relation gives
\[
 t_{\rho_j}t_{b_j}t_{z_{j-1}}
       =t_s t_{\rho_{j-1}}t_{q_j}t_{z_j}.
\]
Since $\rho_{j-1}$ is disjoint from $b_j$, successive substitutions give \eqref{daisy}.

Let $u,v$ be consecutive nonseparating vanishing cycles which, together with $r-1$ boundary components of $\Sigma_1^b$, bound a planar subsurface. Suppose one of these boundary components, $\rho$, has multiplicity one. Attach a pair of pants along $\rho$ with new boundary components $s,z$. This gives the copy of $\Sigma_0^{r+2}$ in Figure~\ref{lanternfig}, with $u,v$ among the $q_i$. Writing $C$ for the product of the twists about the remaining $r-2$ of the $q_i$, we substitute
\begin{equation}\label{trade}
 t_\rho^{-1}t_vt_u \ \longrightarrow\
 (t_z t_s^{r-1}C)^{-1}t_{b_r}\cdots t_{b_1}.
\end{equation}
Thus $z$ replaces $\rho$, $s$ has multiplicity $r-1$ and each multiplicity in $C$ increases by one.

\FloatBarrier

\subsection{From 4 holes to 12}
\begin{figure}[!htb]
\centering
\includegraphics[page=34,width=.79\linewidth]{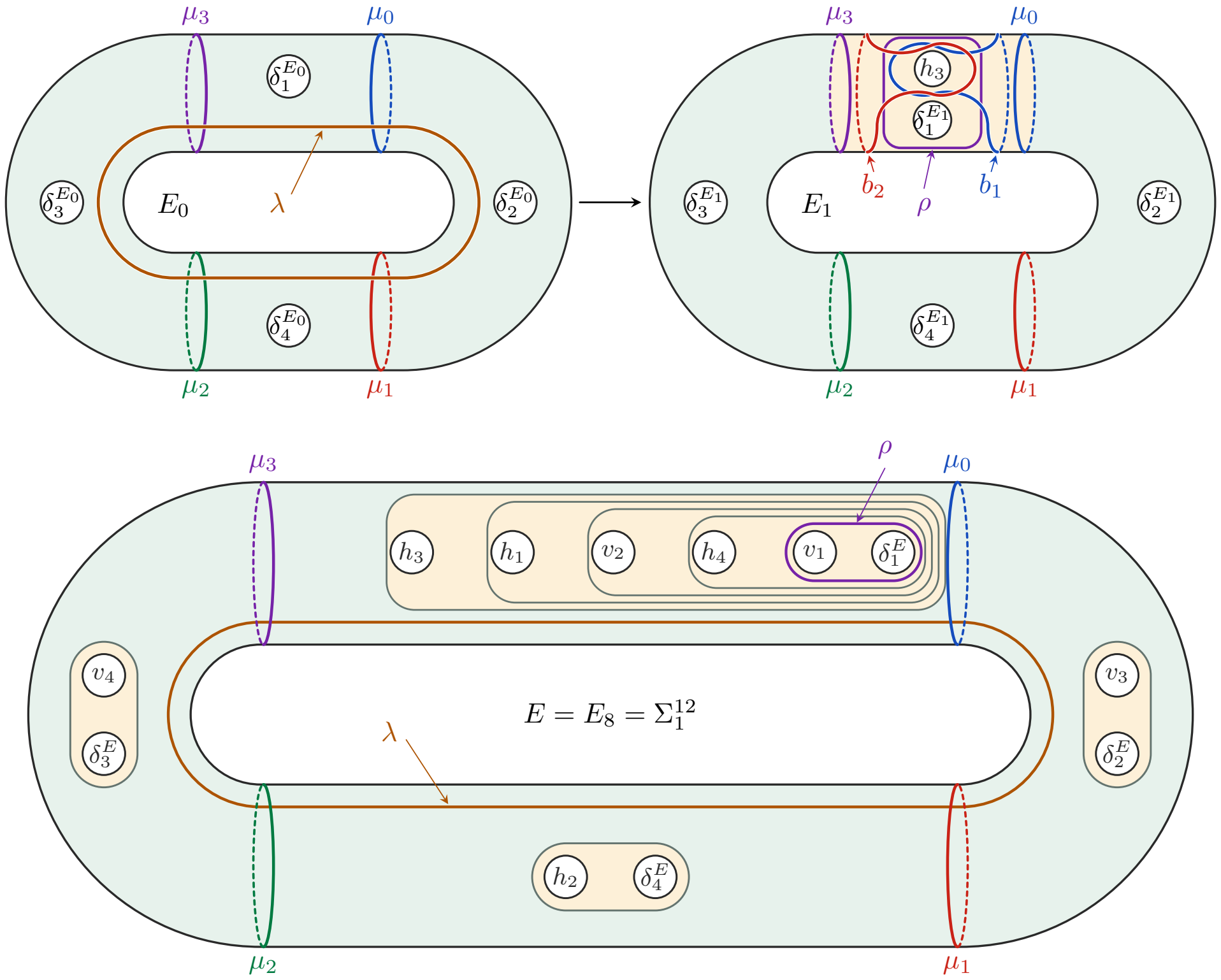}
\caption{From $E_0$ to $E=E_8$. Above, the first lantern with $(s,q_1,q_2)=(h_3,\mu_0,\mu_3)$. Below, we keep the original meridians and longitude for reference. The eight circles mark the attaching curves of the pairs of pants. The one about $v_1,\delta^E_1$ is $\rho$ in the first row of Table~\ref{lifts}.}\label{buildingE}
\end{figure}

On $E_0=\Sigma_1^4$, take the meridians $\mu_0,\ldots,\mu_3$ and longitude $\lambda$ in Figure~\ref{buildingE}. The holes between $\mu_i$ and $\mu_{i+1}$, for $i=0,1,2,3$ modulo $4$, are $\delta^{E_0}_2,\delta^{E_0}_4,\delta^{E_0}_3,\delta^{E_0}_1$, respectively. Write $\Delta_{E_0}$ for their boundary multitwist. Up to commutations and cyclic permutation, the 4-holed torus relation of Korkmaz--Ozbagci~\cite[Remark in Section~3.4]{KorkmazOzbagci} (see also~\cite[Remark~5.4]{HH}) is
\begin{equation}\label{ko}
 \big(t_\lambda t_{\mu_0}t_{\mu_2}\,t_\lambda t_{\mu_3}t_{\mu_1}\big)^2
 =\Delta_{E_0} .
\end{equation}

We apply \eqref{trade} eight times, adding the holes $h_3,h_1,v_2,h_4,v_4,h_2,v_3,v_1$ in this order. Let $E_k$ be the surface after $k$ attachments, so $E_8=E$, with distinguished boundaries $\delta_j^{E_k}$. At each step the new boundary $z$ inherits the index of $\rho$; the other three indices stay unchanged. The first step uses one lantern, the next four use two apiece and the last three use three apiece. In all, we use eighteen lantern relations and introduce ten separating curves.

\begin{proof}[Proof of Lemma~\ref{ell}]
Let us work backwards from $W$, undoing the eight substitutions in~\eqref{trade}. In each row of Table~\ref{lifts} the $q_i$ are the boundary curves of the sphere in Figure~\ref{lanternfig} other than $s,z$, numbered so that $b_i$ encircles $s$ and $q_i$. Two of them are $u,v$ and the others are boundary components of the torus. Upon capping $s$, each $b_i$ becomes isotopic to $q_i$. This is why we use the labels of the two nonseparating $b_i$ for $u,v$ in the last two columns.

\begin{table}[!htbp]
\centering
\caption{Undoing the lantern substitutions, from $E_8$ to $E_0$. We move the underlined twist one place to the right. The last column gives the two commuting twists left after capping~$s$, in the order we use below.}\label{lifts}
\renewcommand{\arraystretch}{1.32}
\begin{tabular}{@{}cclll@{}}
\toprule
$s$&$z$&Subfactorization&$q_1,\ldots,q_r$&$t_vt_u$\\\midrule
$v_1$&$\delta^{E_8}_1$&$t_{a_{9}}t_{a_{2}}t_{a_{21}}t_{a_{16}}$&$a_{16},h_2,a_2,h_3$&$t_{a_{16}}t_{a_{2}}$\\
$v_3$&$\delta^{E_7}_2$&$t_{a_{3}}t_{a_{8}}t_{a_{7}}t_{a_{5}}$&$h_1,a_7,h_4,a_3$&$t_{a_{3}}t_{a_{7}}$\\
$h_2$&$\delta^{E_6}_4$&$t_{a_{13}}\underline{t_{a_{11}}}\,t_{a_{10}}t_{a_{6}}t_{a_{16}}$&$a_{16},v_4,a_{11},h_4$&$t_{a_{11}}t_{a_{16}}$\\
$v_4$&$\delta^{E_5}_3$&$t_{a_{1}}t_{a_{19}}\underline{t_{a_{10}}}\,t_{a_{11}}$&$a_{10},a_{19},h_1$&$t_{a_{10}}t_{a_{19}}$\\
$h_4$&$\delta^{E_4}_1$&$t_{a_{4}}\underline{t_{a_{16}}}\,t_{a_{14}}t_{a_{7}}$&$a_7,a_{16},v_2$&$t_{a_{16}}t_{a_{7}}$\\
$v_2$&$\delta^{E_3}_1$&$t_{a_{18}}t_{a_{2}}t_{a_{15}}$&$h_3,a_2,a_{18}$&$t_{a_{18}}t_{a_{2}}$\\
$h_1$&$\delta^{E_2}_1$&$t_{a_{7}}\underline{t_{a_{19}}}\,t_{a_{2}}t_{a_{12}}$&$h_3,a_{19},a_7$&$t_{a_{19}}t_{a_{7}}$\\
$h_3$&$\delta^{E_1}_1$&$\underline{t_{a_{3}}}\,t_{a_{22}}t_{a_{17}}$&$a_{17},a_3$&$t_{a_{3}}t_{a_{17}}$\\
\bottomrule
\end{tabular}
\end{table}

Read the table from top to bottom. For each word $U$ in the third column, cyclically permute the factorization so that the rightmost twist of $U$ acts first. Collect the other twists of $U$ next to it from right to left by negative Hurwitz moves. Move any underlined twist one place to the right by a positive move, then its new left neighbor to the left end of $U$ by negative moves. This gives a factorization $P\,t_{b_r}\cdots t_{b_1}$.

For instance, in the first row we end with $t_{a_{16}}$ and perform the Hurwitz moves
\[
 t_{a_{21}}\,\underline{t_{a_{20}}\cdots t_{a_{17}}}\,t_{a_{16}}
  \ \sim\ t_{a_{20}}\cdots t_{a_{17}}\,t_{b_2}t_{b_1},
 \quad b_1=a_{16},\quad b_2=t_{a_{17}}^{-1}\cdots t_{a_{20}}^{-1}(a_{21}).
\]
Likewise we move the intervening twists to the left past $t_{a_{2}}$ and then past $t_{a_{9}}$ to get $t_{b_3}$ and $t_{b_4}$. Here $q_1=v$, $q_2=h_2$, $q_3=u$ and $q_4=h_3$, with $v,u$ labeled $a_{16},a_2$ upon capping $v_1$. Thus
\[
 t_\rho\, t_{b_4}t_{b_3}t_{b_2}t_{b_1}
   =t_{\delta^E_1}t_{v_1}^3 t_{h_2}t_{h_3}t_vt_u.
\]
In the forward direction we have added $v_1$ with multiplicity three and raised the multiplicities of $h_2,h_3$ from three to four.

In each row, the other vanishing cycles, as well as $u,v$, lie off the pair of pants bounded by $s,z,\rho$, as we check in Appendix~\ref{diskchecks}. Capping $s$ identifies $z=\delta_j^{E_k}$ with $\rho=\delta_j^{E_{k-1}}$ through the resulting collar. This gives the subfactorization $t_vt_u$ in the last column.

To illustrate the extra moves in the third row, put $d=t_{a_{11}}(a_{10})$. We have
\[
\begin{aligned}
 t_{a_{13}}\underline{t_{a_{11}}}\,t_{a_{10}}t_{a_{6}}t_{a_{16}}
   &\sim t_{a_{13}}\underline{t_d}\,t_{a_{11}}t_{a_{6}}t_{a_{16}}\\
   &\sim t_d\, t_{t_d^{-1}(a_{13})}t_{a_{11}}t_{a_{6}}t_{a_{16}}
    =t_d\,t_{b_4}t_{b_3}t_{b_2}t_{b_1}.
\end{aligned}
\]
After the last row, we move $t_{a_{18}}$ one place to the left and $t_{a_{7}}$ and $t_{a_{17}}$ two places each to the right, keeping these three twists and conjugating the ones they pass. Up to cyclic permutations, we get
\[
\begin{aligned}
 &t_{a_{11}}t_{a_{10}}\,\underline{t_{a_{18}}}t_{a_{2}}t_{a_{19}}\underline{t_{a_{7}}}\,t_{a_{14}}t_{a_{16}}t_{a_{20}}t_{a_{22}}t_{a_{3}}t_{a_{17}}\\
 &\quad\sim \underline{t_{a_{17}}}\,t_{a_{11}}t_{a_{18}}t_{a_{10}}t_{a_{2}}t_{a_{19}}t_{a_{14}}t_{a_{16}}t_{a_{7}}t_{a_{20}}t_{a_{22}}t_{a_{3}}\\
 &\quad\sim t_{a_{18}}t_{a_{17}}t_{a_{10}}t_{a_{2}}t_{a_{19}}t_{a_{14}}t_{a_{16}}t_{a_{7}}t_{a_{20}}t_{a_{22}}t_{a_{3}}t_{a_{11}}\\
 &\quad=\big(t_\lambda t_{\mu_0}t_{\mu_2}\,t_\lambda t_{\mu_3}t_{\mu_1}\big)^2,
\end{aligned}
\]
as seen from the marking in Appendix~\ref{diskchecks}. This is precisely \eqref{ko}.

Conversely, undo these Hurwitz moves and read Table~\ref{lifts} upwards. On $E_0$ we first apply~\eqref{trade} to $t_{a_{3}}t_{a_{17}}=t_{\mu_3}t_{\mu_0}$, as in Figure~\ref{buildingE}. At each step we extend the relation by the identity over the pair of pants, make the substitution \eqref{trade} and reverse the Hurwitz moves. In particular, every cyclic permutation is made on a factorization of a boundary multitwist. Counting the contributions of $t_s^{r-1}C$ gives three twists about each $v_i$ and four about each $h_i$. The length is $12+4+2\cdot3=22$.
\end{proof}

\enlargethispage{2\baselineskip}
\begin{remark}
We can also read off an 8-holed torus relation from~\eqref{eqell}. Upon capping off the four $h_i$, the curves $a_{12},a_{13}$ bound disks and the pairs $(a_9,a_{21})$, $(a_4,a_{15})$, $(a_5,a_8)$ and $(a_1,a_6)$ become parallel to $v_1,v_2,v_3,v_4$, respectively, as seen in Figure~\ref{toruscurves}. Canceling these eight boundary twists leaves a factorization of the boundary multitwist on $\Sigma_1^8$ into twelve nonseparating twists. Compare~\cite[Section~5.2.1]{HH}.
\end{remark}

\clearpage
\begingroup
\setlength{\parskip}{4pt}
\section{Breeding on \texorpdfstring{$\Sigma_9^8$}{the genus-9 surface}}\label{global}
We describe two gluings of $E$ and a second copy $E'$ of $\Sigma_1^{12}$. We call them the \emph{even} and \emph{odd} gluings according to the parity of the intersection forms of the resulting $X_0$ and $X_1$, respectively.

\subsection{The embeddings}
Mark the curves on $E'$ by primes. Join each pair of boundary components in the $i$th column below by an annulus with core $\alpha_i$, extending the orientations on the tori over the annuli (Figure~\ref{gluing}).
\begin{equation}\label{matching}
\setlength\arraycolsep{4pt}
\begin{array}{c|cccccccc}
 &\alpha_1&\alpha_2&\alpha_3&\alpha_4&\alpha_5&\alpha_6&\alpha_7&\alpha_8\\ \hline
\eps=0 &(v_1,v_2)&(v'_1,v'_2)&(v_3,v'_3)&(v_4,v'_4)&(h_1,h'_2)&(h_2,h'_1)&(h_3,h'_3)&(h_4,h'_4)\\
\eps=1 &(h_2,h_3)&(v'_3,v'_4)&(h_4,v'_1)&(h_1,v'_2)&(v_3,h'_4)&(v_4,h'_3)&(v_1,h'_1)&(v_2,h'_2)
\end{array}
\end{equation}
The first two gluings add a handle to each torus. The other six join the tori and add five more handles. The remaining boundary components give the eight base points of our pencils. In both cases we label them by
\[
\begin{aligned}
 (\delta_1^E,\delta_2^E,\delta_3^E,\delta_4^E)&=(\delta_2,\delta_3,\delta_4,\delta_5),\\
 (\delta_1^{E'},\delta_2^{E'},\delta_3^{E'},\delta_4^{E'})&=(\delta_1,\delta_6,\delta_7,\delta_8).
\end{aligned}
\]
\begin{figure}[!htb]
\centering
\includegraphics[page=1,width=1.0\linewidth]{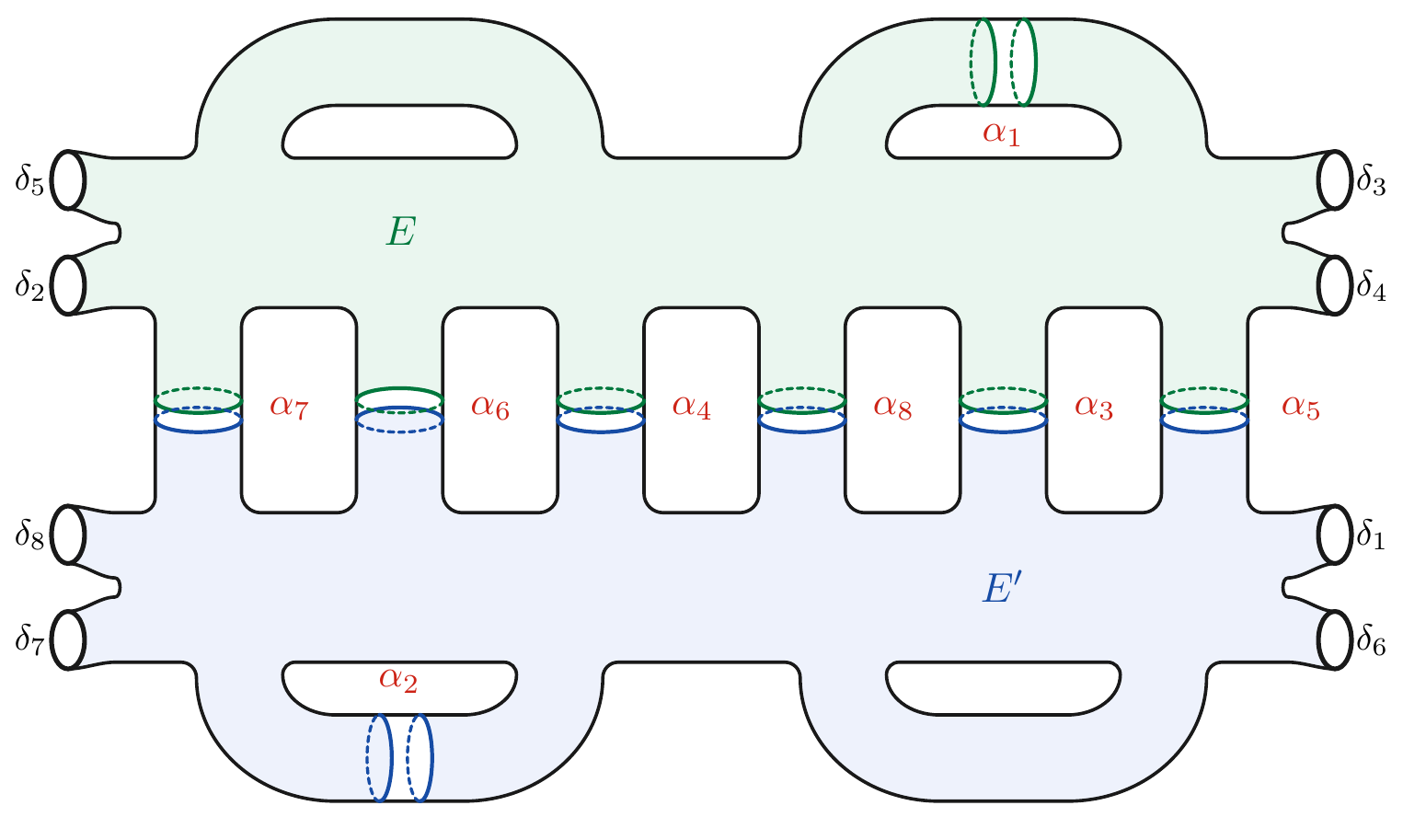}\par\medskip
\includegraphics[page=2,width=1.0\linewidth]{figures.pdf}
\caption{A schematic picture of the even (top) and odd (bottom) gluings. The $\alpha_i$ are the cores of the annuli joining the pairs in \eqref{matching}. Table~\ref{marking} gives the two markings. Dotted arcs run on the back of the surface, as in~\cite[Figure~3]{BMV}.}\label{gluing}
\end{figure}

The exponent of $t_{\alpha_i}$ is the sum of the two multiplicities in column $i$ of \eqref{matching}. For instance, $v_1,v_2$ give six twists about $\alpha_1$ in the even case and $h_2,h_3$ give eight in the odd case. Multiplying the two copies of \eqref{eqell} in $\Mod(\Sigma_9^8)$ gives
\begin{equation}\label{starting}
 B_\eps^{-1} W'W=t_{\delta_1}\cdots t_{\delta_8},
\end{equation}
where
\[
\begin{aligned}
 B_0&=(t_{\alpha_1}t_{\alpha_2}t_{\alpha_3}t_{\alpha_4})^6
                 (t_{\alpha_5}t_{\alpha_6}t_{\alpha_7}t_{\alpha_8})^8,\\
 B_1&=t_{\alpha_1}^8 t_{\alpha_2}^6
                 (t_{\alpha_3}t_{\alpha_4}t_{\alpha_5}t_{\alpha_6}t_{\alpha_7}t_{\alpha_8})^7 .
\end{aligned}
\]

\subsection{Hurwitz moves}
We now collect the twists we will cancel against the boundary twists of the pencils we breed in. The six subfactorizations we need are given in Table~\ref{old}. Throughout the construction, we suppress the dependence on $\eps$ in the notation for $Q_i,U_i,U'_i,T_i$ and, later, $K_i,P_i$, whenever the gluing is clear. Write $Q_i=U'_iU_i$, where $U'_i$ and $U_i$ consist of the twists supported on $E'$ and $E$, respectively. For instance, in the even gluing $U'_1=t_{a'_{1}}$ and $U_1=t_{a_{21}}t_{a_{20}}t_{a_{19}}$. For $i>0$ the curves of $Q_i$ bound a torus $T_i$ with three or four holes, as we will see in Section~\ref{torsec}. We reserve $t_i,t'_i$ for the twists about the \emph{original} $a_i,a'_i$ of Figure~\ref{toruscurves}, even when $t_{a_i},t_{a'_i}$ denote the twists after the moves.

\begin{table}[!htb]
\centering
\caption{The subfactorizations $Q_i=U'_iU_i$ of $W'W$ after Hurwitz moves.}\label{old}
\renewcommand{\arraystretch}{1.34}
\begin{tabular}{@{}cll@{}}
\toprule
&Even gluing&Odd gluing\\\midrule
$Q_0$ & $t_{a'_{15}}t_{a'_{13}}t_{a'_{12}}t_{a'_{9}}\,t_{a_{15}}t_{a_{13}}t_{a_{12}}t_{a_{9}}$ & $t_{a'_{13}}t_{a'_{5}}t_{a'_{12}}t_{a'_{1}}\,t_{a_{20}}t_{a_{19}}t_{a_{9}}t_{a_{3}}t_{a_{2}}t_{a_{21}}$\\
$Q_1$ & $t_{a'_{1}}\,t_{a_{21}}t_{a_{20}}t_{a_{19}}$ & $t_{a'_{15}}\,t_{a_{12}}t_{a_{6}}$\\
$Q_2$ & $t_{a'_{8}}\,t_{a_{4}}t_{a_{3}}t_{a_{2}}$ & $t_{a'_{21}}\,t_{a_{15}}t_{a_{13}}$\\
$Q_3$ & $t_{a'_{21}}t_{a'_{20}}t_{a'_{19}}\,t_{a_{1}}$ & $t_{a'_{20}}t_{a'_{19}}t_{a'_{8}}\,t_{a_{5}}$\\
$Q_4$ & $t_{a'_{4}}t_{a'_{3}}t_{a'_{2}}\,t_{a_{8}}$ & $t_{a'_{6}}t_{a'_{3}}t_{a'_{2}}\,t_{a_{4}}$\\
$Q_5$ & $t_{a'_{6}}t_{a'_{5}}\,t_{a_{6}}t_{a_{5}}$ & $t_{a'_{9}}t_{a'_{4}}\,t_{a_{8}}t_{a_{1}}$\\
\bottomrule
\end{tabular}
\end{table}

For the twists we keep, set
\[
 M=t_{a_{18}}t_{a_{17}}t_{a_{16}}t_{a_{14}}t_{a_{11}}t_{a_{10}},\qquad N=t_{a_{22}} M t_{a_{7}},
\]
and similarly for $M',N'$. We claim that $W'W$ is Hurwitz equivalent to
\begin{equation}\label{arrange}
\begin{aligned}
 \eps=0\qquad &t_{a'_{7}} Q_4 t_{a_{7}} Q_5 Q_2 t_{a'_{22}} Q_3 t_{a_{22}} Q_1 M'M Q_0,\\
 \eps=1\qquad &N'N Q_3 Q_2 Q_1 Q_4 Q_5 Q_0 .
\end{aligned}
\end{equation}
Since twists supported on $E$ commute with those supported on $E'$, we can work on the two tori separately.

\smallskip\noindent\emph{Even gluing:}\quad On $E$ we first move the underlined twists to the right by positive Hurwitz moves, keeping their order. We get
\[
 t_{a_{18}}t_{a_{17}}t_{a_{16}}\underline{t_{a_{15}}}\,t_{a_{14}}\underline{t_{a_{13}}t_{a_{12}}}\,t_{a_{11}}t_{a_{10}}t_{a_{9}}
 \ \sim\ M U_0 .
\]
Here, for example, the new $a_{10}$ is the image of the old one under $t_{a_{15}}t_{a_{13}}t_{a_{12}}$. A cyclic permutation now gives
\[
 W\sim t_{a_{8}}\cdots t_{a_{1}}\,t_{a_{22}}t_{a_{21}}t_{a_{20}}t_{a_{19}}\,M U_0 .
\]
On $E'$ we do the same and then perform the following positive Hurwitz moves, omitting $M'U'_0$ on the right.
\[
\begin{aligned}
 &t_{a'_{8}}\cdots t_{a'_{2}}\underline{t_{a'_{1}}}\,t_{a'_{22}}t_{a'_{21}}t_{a'_{20}}t_{a'_{19}}\\
 &\quad\sim\underline{t_{a'_{8}}}\,t_{a'_{7}}\cdots t_{a'_{2}}t_{a'_{22}}t_{a'_{21}}t_{a'_{20}}t_{a'_{19}}t_{a'_{1}}\\
 &\quad\sim t_{a'_{7}}\underline{t_{a'_{6}}t_{a'_{5}}}\,t_{a'_{4}}t_{a'_{3}}t_{a'_{2}}t_{a'_{8}}t_{a'_{22}}t_{a'_{21}}t_{a'_{20}}t_{a'_{19}}t_{a'_{1}}\\
 &\quad\sim t_{a'_{7}}t_{a'_{4}}t_{a'_{3}}t_{a'_{2}}t_{a'_{6}}t_{a'_{5}}t_{a'_{8}}t_{a'_{22}}t_{a'_{21}}t_{a'_{20}}t_{a'_{19}}t_{a'_{1}} .
\end{aligned}
\]
Thus
\[
\begin{aligned}
 W'&\sim t_{a'_{7}} U'_4 U'_5 U'_2 t_{a'_{22}} U'_3 U'_1 M'U'_0,\\
 W &\sim U_4 t_{a_{7}} U_5 U_2 U_3 t_{a_{22}} U_1 M U_0 .
\end{aligned}
\]
Commuting the primed twists past the unprimed ones to collect $U'_iU_i$ gives the first line of \eqref{arrange}.

\smallskip\noindent\emph{Odd gluing:}\quad On $E$, up to cyclic permutations, we have
\[
\begin{aligned}
 W&\sim t_{a_{18}}\cdots t_{a_{1}}\,\underline{t_{a_{22}}}\,t_{a_{21}}t_{a_{20}}t_{a_{19}}\\
  &\sim t_{a_{22}}t_{a_{18}}\cdots t_{a_{1}}\,t_{a_{21}}t_{a_{20}}t_{a_{19}} ,
\end{aligned}
\]
where we moved $t_{a_{22}}$ past the last three twists by positive Hurwitz moves. Now turn to $E'$. Move the underlined twists to the left, in their given order, by negative Hurwitz moves. The first three lines below collect $U'_0$. We then move $t_{a'_{18}}$ past $t_{a'_{20}}t_{a'_{19}}$ in the last line.
\[
\begin{aligned}
 &t_{a'_{13}}t_{a'_{12}}\,\underline{t_{a'_{11}}\cdots t_{a'_{6}}t_{a'_{5}}t_{a'_{4}}t_{a'_{3}}t_{a'_{2}}}\,t_{a'_{1}}\\
 &\quad\sim t_{a'_{13}}t_{a'_{11}}\cdots t_{a'_{6}}t_{a'_{5}}\,\underline{t_{a'_{4}}t_{a'_{3}}t_{a'_{2}}}\,t_{a'_{12}}t_{a'_{1}}\\
 &\quad\sim t_{a'_{13}}\,\underline{t_{a'_{11}}\cdots t_{a'_{6}}t_{a'_{4}}t_{a'_{3}}t_{a'_{2}}}\,t_{a'_{5}}t_{a'_{12}}t_{a'_{1}}\\
 &\quad\sim t_{a'_{11}}\cdots t_{a'_{6}}t_{a'_{4}}t_{a'_{3}}t_{a'_{2}}\,U'_0,\\[3pt]
 &t_{a'_{20}}t_{a'_{19}}\,\underline{t_{a'_{18}}}\ \sim\ t_{a'_{18}}t_{a'_{20}}t_{a'_{19}} .
\end{aligned}
\]
From here on we use positive Hurwitz moves. To obtain $U_0$, for instance, we have
\[
\begin{aligned}
 &t_{a_{22}}t_{a_{18}}\cdots t_{a_{10}}\underline{t_{a_{9}}}\,t_{a_{8}}\cdots t_{a_{4}}\underline{t_{a_{3}}t_{a_{2}}}\,t_{a_{1}}\underline{t_{a_{21}}}\,t_{a_{20}}t_{a_{19}}\\
 &\quad\sim t_{a_{22}}t_{a_{18}}\cdots t_{a_{10}}t_{a_{8}}\cdots t_{a_{4}}t_{a_{1}}\,U_0 .
\end{aligned}
\]
On each torus collect the factors in Table~\ref{old} in the order $Q_5,Q_4,Q_1,Q_2,Q_3$. As before, bring the twists up to those already collected, starting with the rightmost in each $Q_i$. This gives
\[
\begin{aligned}
 W'&\sim N' U'_3 U'_2 U'_1 U'_4 U'_5 U'_0,\\
 W &\sim N U_3 U_2 U_1 U_4 U_5 U_0 .
\end{aligned}
\]
Again commuting twists on the two tori gives the second line of \eqref{arrange}.

\subsection{The cancellations}
For $1\le i\le5$ we will embed a genus--$1$ pencil along $T_i$ so that most of its vanishing cycles are among the $\alpha_j$. For $Q_0$ we will use a genus--$3$ pencil and planar relations. In Sections~\ref{torsec} and~\ref{gthree} we obtain
\begin{equation}\label{local}
                      Q_i=K_iP_i,\qquad i=0,\ldots,5,
\end{equation}
with $K_i$ as in Table~\ref{powers} and $P_i$ a positive word of the indicated length.

\begin{table}[!htb]
\caption{Canceling twists and the positions of $P_i$ in \eqref{new}.}\label{powers}
\centering
\renewcommand{\arraystretch}{1.10}
\begin{tabular}{@{}clccc@{}}
\toprule
$i$&$K_i$&Length of $P_i$&$\eps=0$&$\eps=1$\\ \midrule
0&$t_{\alpha_1}^2 t_{\alpha_2}^2 t_{\alpha_5}^{2-\eps}t_{\alpha_6}^2 t_{\alpha_7}^{8-\eps}$&$8+2\eps$&$1$--$8$&$1$--$10$\\
1&$(t_{\alpha_1} t_{\alpha_4})^{2+\eps}t_{\alpha_6}^{4-\eps}$&$4-\eps$&$19$--$22$&$23$--$25$\\
2&$(t_{\alpha_1} t_{\alpha_3})^{2+\eps}t_{\alpha_8}^{4-\eps}$&$4-\eps$&$29$--$32$&$26$--$28$\\
3&$t_{\alpha_2}^2 t_{\alpha_4}^2 t_{\alpha_5}^4$&$4$&$24$--$27$&$29$--$32$\\
4&$t_{\alpha_2}^2 t_{\alpha_3}^2 t_{\alpha_8}^4$&$4$&$38$--$41$&$15$--$18$\\
5&$t_{\alpha_3}^2 t_{\alpha_4}^2 t_{\alpha_5}^2 t_{\alpha_6}^2$&$4$&$33$--$36$&$11$--$14$\\
\bottomrule
\end{tabular}
\end{table}

Let us see how the cancellations work. In~\eqref{arrange} we insert the relator $K_0P_0Q_0^{-1}$ just to the left of $Q_0$, cancel $Q_0^{-1}Q_0$ and commute $K_0$ to the left to cancel part of $B_\eps^{-1}$. For instance, in the even case we next replace $Q_1$ by $K_1P_1$ to get
\[
 \cdots\, t_{a_{22}}Q_1 M'M P_0
   \ =\ \cdots\,t_{a_{22}}K_1P_1M'M P_0 .
\]
Again we can move $K_1$ to the left. We proceed from right to left since the curves of $K_i$ are disjoint from the original vanishing cycles but may meet the new ones.

By Table~\ref{powers}, $K_0\cdots K_5=B_\eps$ and both the $P_i$ and the $Q_i$ have total length $28$. Canceling all $56$ negative twists gives the following factorizations of $t_{\delta_1}\cdots t_{\delta_8}$,
\[
\begin{aligned}
 \eps=0\qquad &t_{a'_7}P_4t_{a_7}P_5P_2t_{a'_{22}}P_3t_{a_{22}}P_1M'M P_0,\\
 \eps=1\qquad &N'N P_3P_2P_1P_4P_5P_0 .
\end{aligned}
\]
\noindent We now undo a few of the earlier Hurwitz moves to simplify the retained curves. This restores $a_{10},a'_{10}$ in the even case and $a'_{14},a'_{10},a'_7$ in the odd case to the original curves of Figure~\ref{toruscurves}.

For the even case, let us write $M=M_*t_{a_{10}}$ and likewise for $M'$. Commute $t_{a'_{10}}$ past $M_*$ and put $D=t_{a'_{10}}t_{a_{10}}$. Then
\[
 D\underline{P_0}\ \sim\ P_0 D^{P_0^{-1}}=P_0 Z_0,\qquad Z_0=t'_{10}t_{10}.
\]
Here we have $P_0=K_0^{-1}Q_0$, and $K_0$ fixes both curves. On $E$ this undoes the move across $t_{15}t_{13}t_{12}$: the original $a_{10}$ misses $a_9$. Note that the same holds on $E'$. We then move $Z_0$ cyclically to the far left.

In the odd case write $N'=N'_*D'$ with $D'=t_{a'_{14}}t_{a'_{11}}t_{a'_{10}}t_{a'_7}$, and put $C=P_3P_2P_1$. We have
\[
 D'N C=N D'\underline C\ \sim\ N C Z_1,\qquad
 Z_1=(D')^{C^{-1}}=t'_{14}(t'_{11})^{(t'_8)^{-1}}t'_{10}t'_7 .
\]
To check the last equality, we write $P_i=K_i^{-1}Q_i$. Only $U'_i$ acts on the curves in $E'$. Recall how we collected $U'_1,U'_2,U'_3$: each selected twist crossed all four factors, except for $t'_8$, which crossed only $t'_7$.

Now undo these three subwords. We are left with $(t'_8)^{-1}$ acting on $a'_{14},a'_{11},a'_{10}$. Only $a'_{11}$ meets $a'_8$, giving the claimed expression.

Numbering the curves in the order in which their twists act, we obtain
\begin{equation}\label{new}
\begin{aligned}
 t_{c_{44}^0}\cdots t_{c_1^0}
   &=Z_0t_{a'_7}P_4t_{a_7}P_5P_2t_{a'_{22}}P_3t_{a_{22}}P_1 M'_* M_* P_0,\\
 t_{c_{44}^1}\cdots t_{c_1^1}
   &=N'_*N P_3P_2P_1 Z_1P_4P_5P_0 .
\end{aligned}
\end{equation}

\endgroup

\clearpage
\section{Breeding in the genus--1 pencils}\label{torsec}
\enlargethispage{2\baselineskip}
In this section we prove \eqref{local} for $i=1,\ldots,5$. We first show how to modify the 4-holed torus relation so that $\mu_1$ occurs four times as a vanishing cycle and $\mu_3$ drops out.

\subsection{Two torus relations}
For the meridians and longitude on $\Sigma_1^4$ in \eqref{ko}, set
\[
 T=t_{\mu_0}t_{\mu_2},\quad L=t_{\mu_1}t_{\mu_3},\quad
 J=t_{\mu_1}t_{\mu_3}^{-1},\quad U=TJ^m.
\]
Denote the product of the boundary twists on $\Sigma_1^b$ by $\Delta_b$.
\begin{lemma}\label{torlemma}
For $m\in\Z$ we have the following relation in $\Mod(\Sigma_1^4)$, which gives a positive factorization for $m=0,\pm1$.
\begin{equation}\label{four}
\begin{aligned}
 \Delta_4&=t_{\mu_0}^2 t_{\mu_1}^{2+2m} t_{\mu_2}^2 t_{\mu_3}^{2-2m}\,P,\\
 P&=t_{(U^2L)^{-1}(\lambda)}t_{(UL)^{-1}(\lambda)}t_{U^{-1}(\lambda)}t_\lambda .
\end{aligned}
\end{equation}
On $\Sigma_1^3$, with three meridians $\mu_0,\mu_1,\mu_2$ and $T=t_{\mu_0}t_{\mu_1}t_{\mu_2}$, we have
\begin{equation}\label{star}
 \Delta_3=T^3 t_{T^{-2}(\lambda)}t_{T^{-1}(\lambda)}t_\lambda .
\end{equation}
\end{lemma}
\begin{proof}
For a 3-chain $a,b,c$, the mapping class $(t_a t_c t_b)^2$ interchanges $a$ and $c$. Indeed, this is the lift of the half-twist on four strands under the double branched cover. Applying this observation to $\mu_1,\lambda,\mu_3$, we see that
\[
 Tt_\lambda Lt_\lambda=TL^{-1}(Lt_\lambda)^2
\]
interchanges $\mu_1$ and $\mu_3$, so it conjugates $J$ to $J^{-1}$. Thus, by \eqref{ko},
\[
 (Ut_\lambda Lt_\lambda)^2=(J^m Tt_\lambda Lt_\lambda)^2=\Delta_4 .
\]
Cyclically permute and move the meridian twists to the left, using $t_c f=f t_{f^{-1}(c)}$. Thus
\[
\begin{aligned}
 \Delta_4
 &=L t_\lambda \underline{U}\,t_\lambda L t_\lambda U t_\lambda\\
 &=LU\,t_{U^{-1}(\lambda)}t_\lambda \underline{L}\,t_\lambda U t_\lambda\\
 &=LUL\,t_{(UL)^{-1}(\lambda)}t_{L^{-1}(\lambda)}t_\lambda \underline{U}\,t_\lambda
 = U^2 L^2 P .
\end{aligned}
\]
Doing the same with the star relation $(Tt_\lambda)^3=\Delta_3$ (see e.g.~\cite[Section~3.3]{KorkmazOzbagci}) gives \eqref{star}.
\end{proof}

\subsection{Embedding the tori}\label{locating}\label{longitudes}
We now embed the 3- and 4-holed tori $T_i$ in $\Sigma_9^8$ as in Figures~\ref{cutfirst}--\ref{Tfive}. In each figure the tori on the upper left and right embed in the middle and bottom pictures, respectively. We have drawn the meridians in blue, red, green and purple and a longitude $\lambda_i$ in brown. A regular neighborhood of these curves gives the shaded torus.

Let $V$ be the 4-holed sphere bounded by $a_{19},a_{20},v_2,v_4$ and $H$ the one bounded by $a_2,a_3,v_1,v_3$ in $E$. We denote the purple meridians in them by $\eta_1,\eta_2$ in Figures~\ref{cutfirst} and~\ref{Ttwo} for the even gluing. Each cuts the corresponding sphere into two pairs of pants. As before, primes refer to $E'$.

\smallskip\noindent\emph{Even case:}\quad To see the first embedding, join $D_{21}$ and $D'_1$ along $\alpha_6$, and attach $V$ along $\alpha_1$ and $\alpha_4$ (Figure~\ref{startone}). This is $T_1$. We get $T_2$ in the same way from $D_4,D'_8$ and $H$.

For $T_5$, join $D_5,D_6$ to their primed copies along $\alpha_3,\ldots,\alpha_6$, as in Figure~\ref{Tfive}. We then twist once about $a'_8$.

For the other two tori we first interchange the copies of $E$. The matching~\eqref{matching} gives an involution $\iota$ of $\Sigma_9^8$ exchanging $E,E'$. It exchanges $\alpha_1,\alpha_2$ and $\alpha_5,\alpha_6$ in pairs and fixes each of the other four $\alpha_j$ setwise. Here we allow $\iota$ to permute the boundary components.

We then apply the Hurwitz moves of Section~\ref{global}, obtaining
\[
 T_3=t'_1\iota(T_1),\qquad T_4=t'_8t'_5\iota(T_2).
\]
Indeed, for $T_3$ we moved $t'_1$ past the twists along $a'_{21},a'_{20},a'_{19}$. For $T_4$ the moves give $t'_8t'_6t'_5$ on $H'\cup D'_4$, where we can drop $t'_6$ since $a'_6$ misses both subsurfaces and $a'_5$. Since $a'_5$ is a boundary component of the untwisted $T_5$, we may use the same $t'_8t'_5$ for $T_5$ as well.

\smallskip\noindent\emph{Odd case:}\quad For $T_1$ join $D_6,D_{12}$ along $\alpha_1$ and attach $D'_{15}$ along $\alpha_4,\alpha_6$. Similarly, $D_{13},D_{15},D'_{21}$ give $T_2$. For $T_5$ take $D_8,D_1$ and $D'_9,D'_4$. For the remaining two, take
\[
 T_3^*=D_5\cup V'\cup t'_{18}(D'_8),\qquad
 T_4^*=D_4\cup H'\cup D'_6,
\]
where we join the pieces along the corresponding annuli. Here the twist about $a'_{18}$ takes $D'_8$ off $V'$. Undoing it on the whole torus restores $D'_8$ and takes $a'_{19},a'_{20}$ to $\widetilde a'_{19},\widetilde a'_{20}$. Therefore, by the moves in Section~\ref{global},
\[
 T_3=t_{13}t_8t_{12}(t'_{18})^{-1}(T_3^*),\qquad T_4=t_8t'_9(T_4^*).
\]
Here $t'_9$ fixes $D'_6$, and $a_8$ and $a_{12}$ are disjoint.

Write $\eta_3,\eta_4$ for the new purple meridians on $T_3,T_4$. For both gluings, take $\lambda_i$ to be the first curve of $P_i$ in Table~\ref{powers}. The turns about the meridians are given in Appendix~\ref{paths}. In the even case we then get
\[
 P_3=(P_1)^{\,t_{\alpha_5}^2t'_1\iota},\qquad
 P_4=(P_2)^{\,t'_8t'_5\iota}.
\]
The two extra twists about $\alpha_5$ change only the longitude on $T_3$.

\enlargethispage{2\baselineskip}
\subsection{The substitutions}
\begin{figure}[!htp]
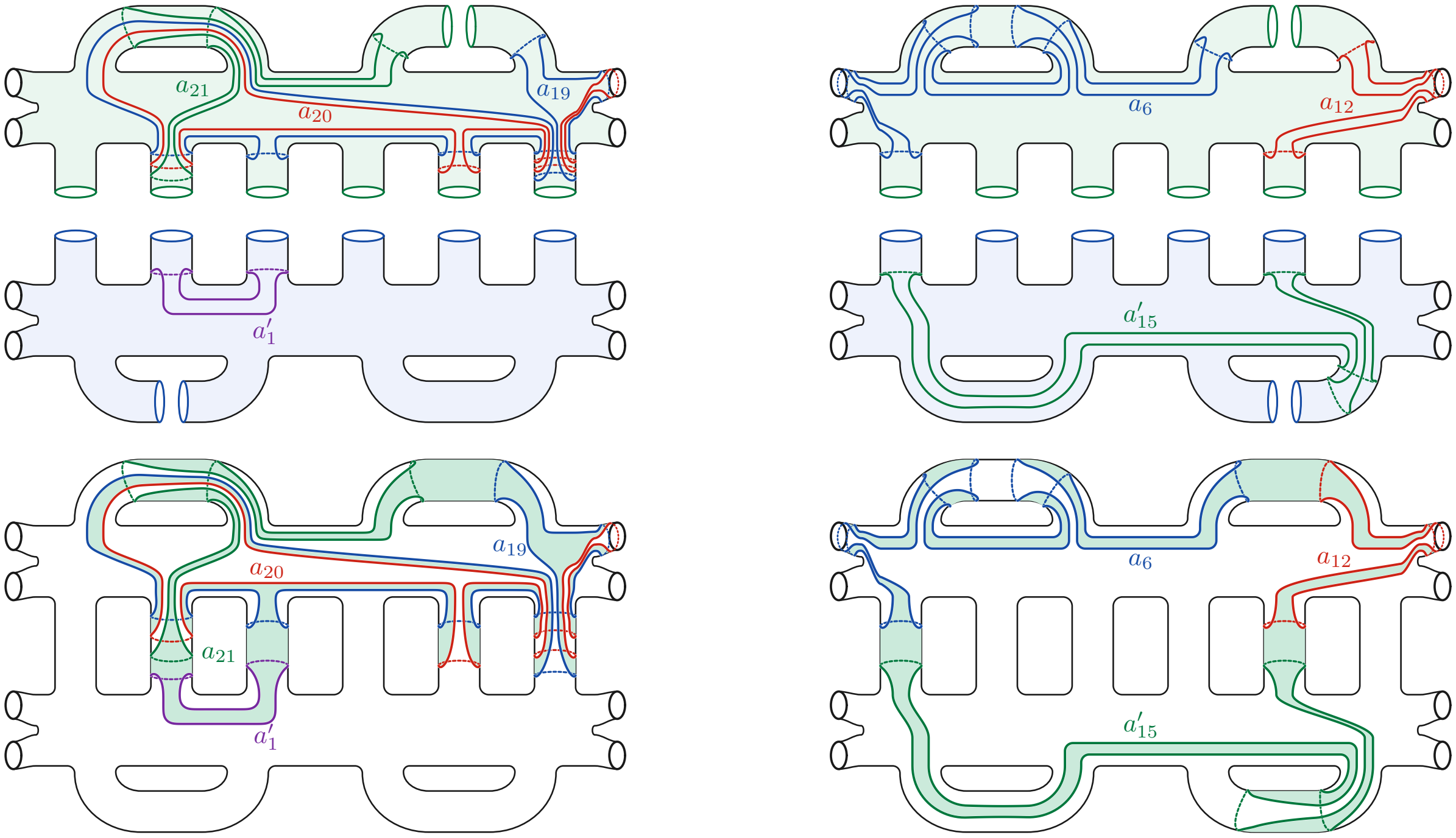

\centering
\includegraphics[page=35,width=.440\linewidth]{figures.pdf}\hfill\includegraphics[page=36,width=.440\linewidth]{figures.pdf}\par\smallskip
\includegraphics[page=37,width=.440\linewidth]{figures.pdf}\hfill\includegraphics[page=38,width=.440\linewidth]{figures.pdf}
\caption{Finding $T_1$ in $\Sigma_9^8$. The curves above bound the shaded tori below after the even and odd gluings of Figure~\ref{gluing}.}\label{startone}
\end{figure}

\begin{figure}[!p]
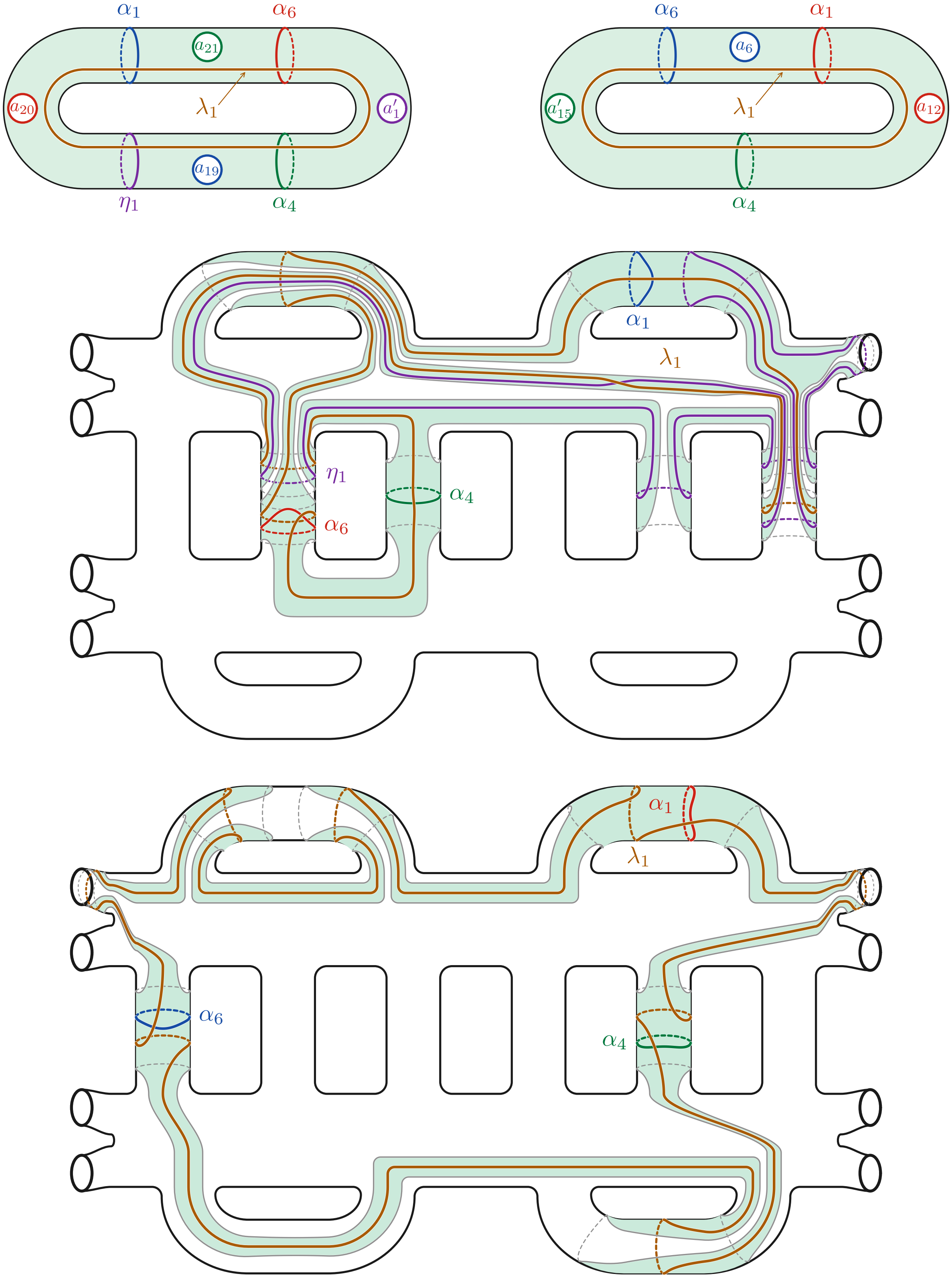

\centering
\includegraphics[page=39,width=.446\linewidth]{figures.pdf}\hfill\includegraphics[page=40,width=.446\linewidth]{figures.pdf}\par\medskip
\includegraphics[page=41,width=.873\linewidth]{figures.pdf}\par\medskip
\includegraphics[page=42,width=.873\linewidth]{figures.pdf}
\caption{The two embeddings of $T_1$. In the odd case we breed in the star relation.}\label{cutfirst}
\end{figure}

\begin{figure}[!p]
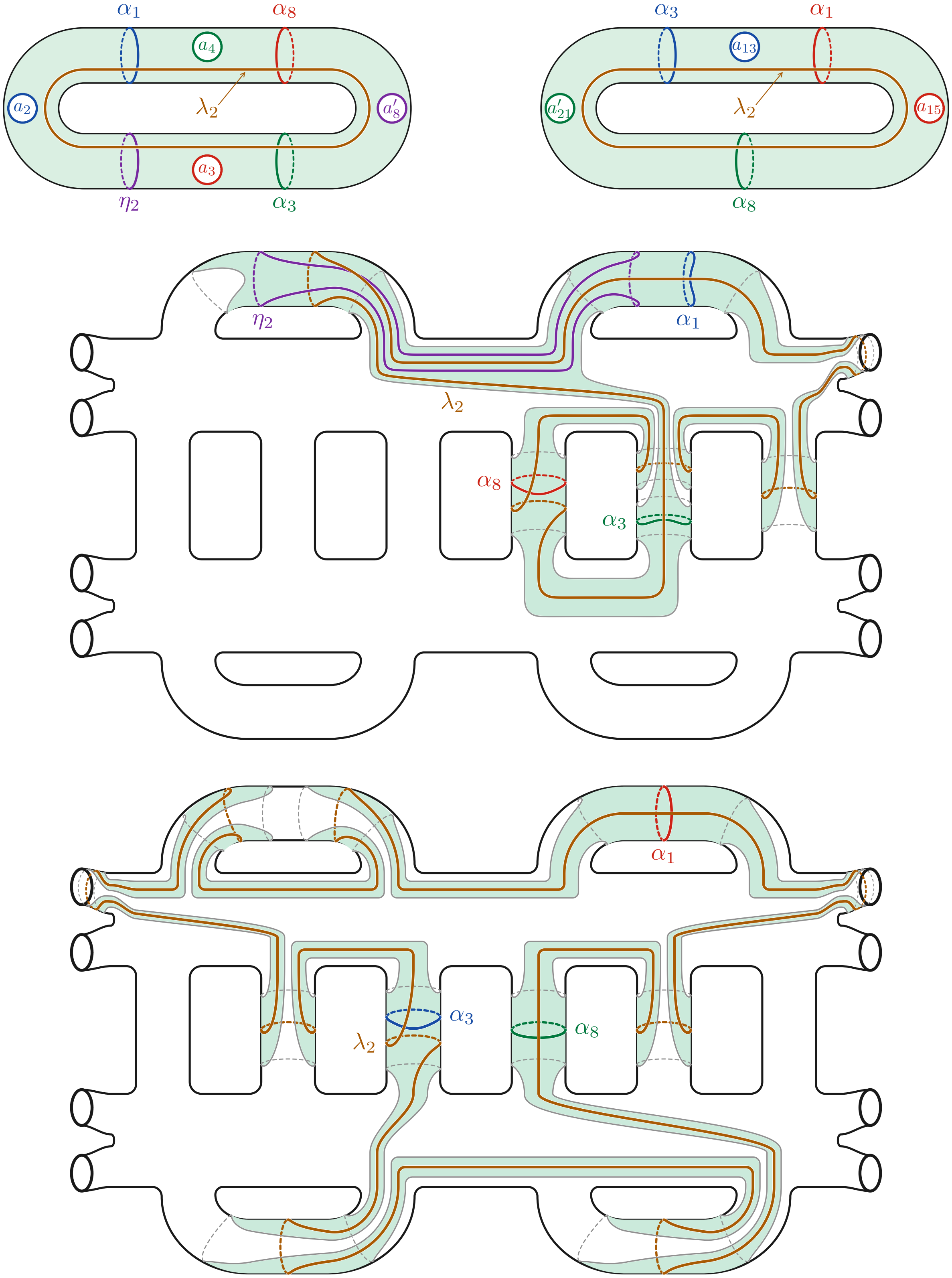

\centering
\includegraphics[page=43,width=.446\linewidth]{figures.pdf}\hfill\includegraphics[page=44,width=.446\linewidth]{figures.pdf}\par\medskip
\includegraphics[page=45,width=.873\linewidth]{figures.pdf}\par\medskip
\includegraphics[page=46,width=.873\linewidth]{figures.pdf}
\caption{The two embeddings of $T_2$. In the odd case $\lambda_2$ includes one twist about $\alpha_3$.}\label{Ttwo}
\end{figure}

\begin{figure}[!p]
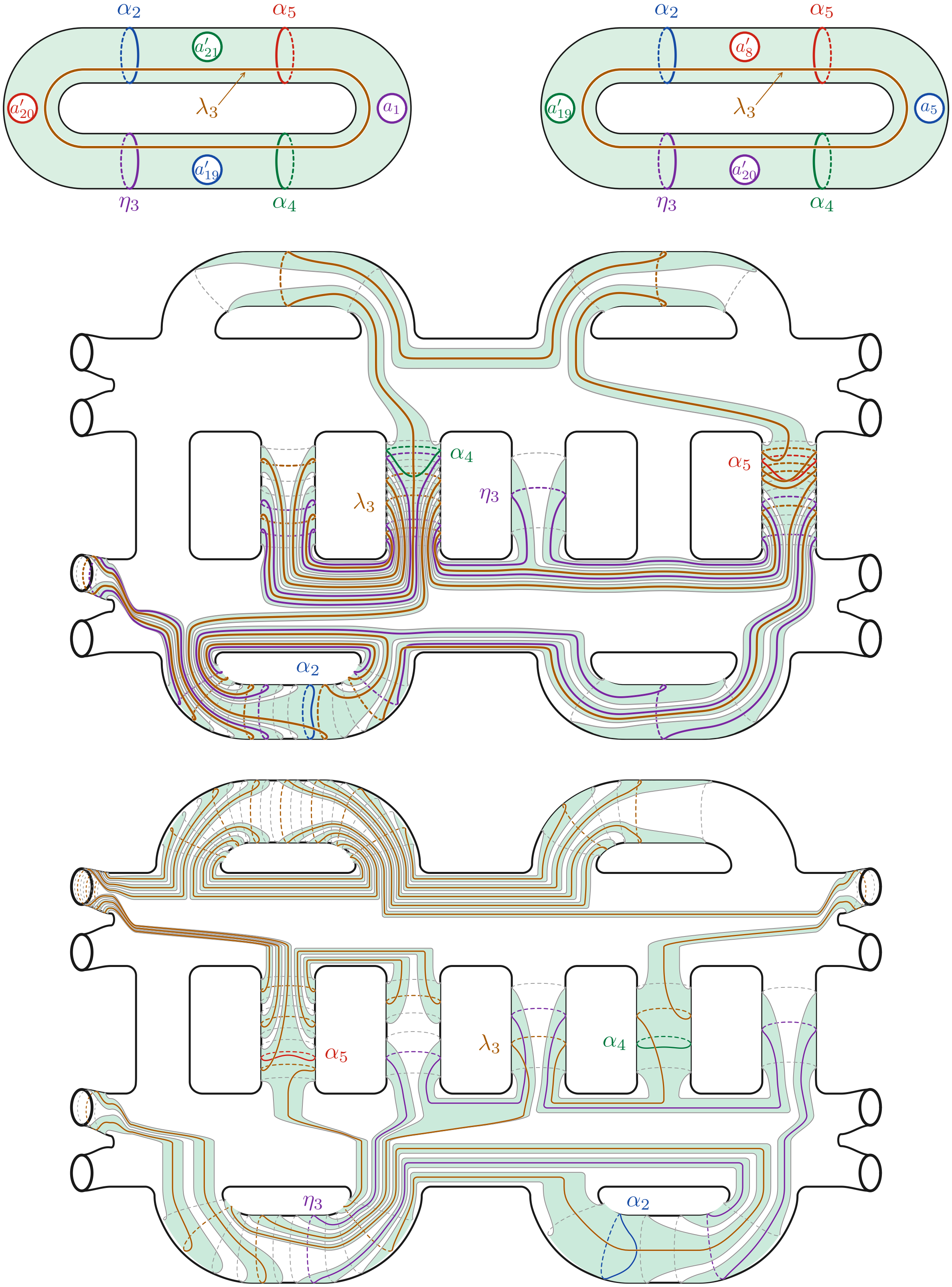

\centering
\includegraphics[page=47,width=.446\linewidth]{figures.pdf}\hfill\includegraphics[page=48,width=.446\linewidth]{figures.pdf}\par\medskip
\includegraphics[page=49,width=.873\linewidth]{figures.pdf}\par\medskip
\includegraphics[page=50,width=.873\linewidth]{figures.pdf}
\caption{The two embeddings of $T_3$. In the even case interchange $E$ and $E'$ in Figure~\ref{cutfirst} and twist about $a'_1$. The two twists about $\alpha_5$ give $\lambda_3$.}\label{Tthree}
\end{figure}

\begin{figure}[!p]
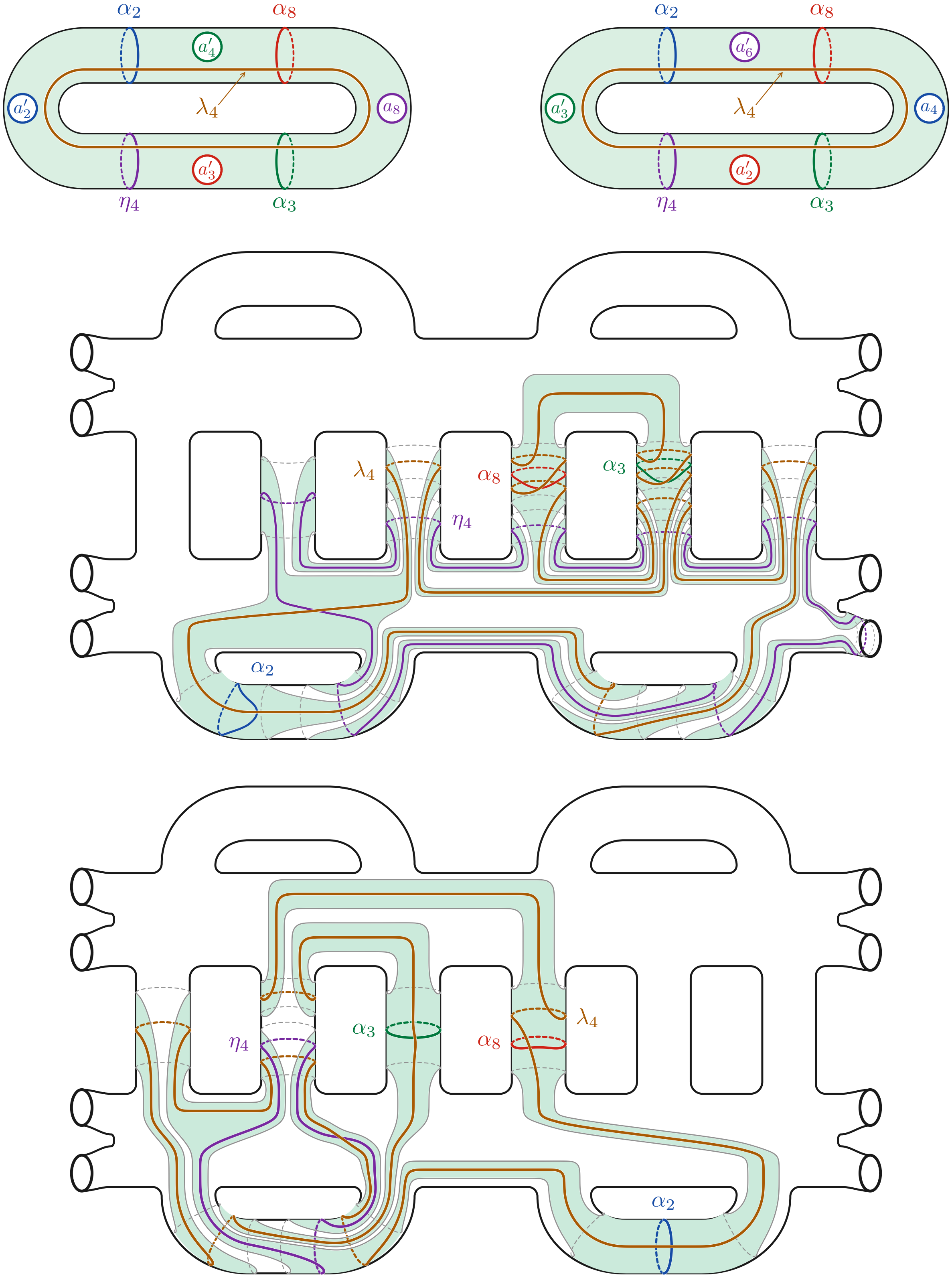

\centering
\includegraphics[page=51,width=.446\linewidth]{figures.pdf}\hfill\includegraphics[page=52,width=.446\linewidth]{figures.pdf}\par\medskip
\includegraphics[page=53,width=.873\linewidth]{figures.pdf}\par\medskip
\includegraphics[page=54,width=.873\linewidth]{figures.pdf}
\caption{The two embeddings of $T_4$. In the even case interchange $E$ and $E'$ in Figure~\ref{Ttwo} and apply $t'_8t'_5$.}\label{Tfour}
\end{figure}

\begin{figure}[!p]
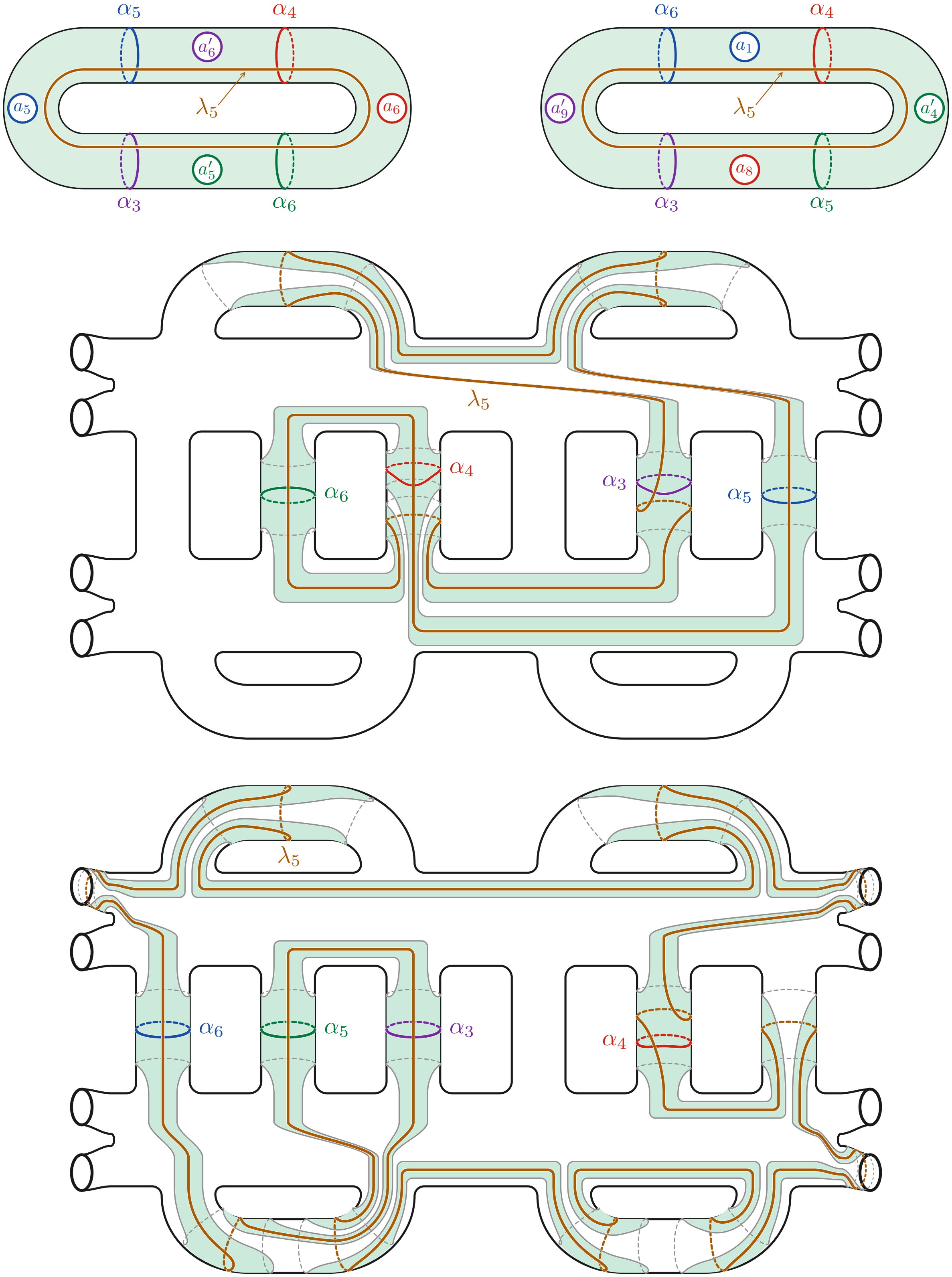

\centering
\includegraphics[page=55,width=.446\linewidth]{figures.pdf}\hfill\includegraphics[page=56,width=.446\linewidth]{figures.pdf}\par\medskip
\includegraphics[page=57,width=.873\linewidth]{figures.pdf}\par\medskip
\includegraphics[page=58,width=.873\linewidth]{figures.pdf}
\caption{The two embeddings of $T_5$. All four meridians are circles of identification and each contributes two twists.}\label{Tfive}
\end{figure}

Let us start with the even $T_1$ in Figure~\ref{startone}. Its boundary curves are $a_{19},a_{20},a_{21},a'_1$; its meridians, in cyclic order, are $\alpha_1,\alpha_6,\alpha_4,\eta_1$. We apply Lemma~\ref{torlemma} with $m=1$ and $\lambda=\lambda_1$ to get
\[
  t_{a'_1}t_{a_{21}}t_{a_{20}}t_{a_{19}}
   =t_{\alpha_1}^2 t_{\alpha_6}^4 t_{\alpha_4}^2\,
     t_{c_{22}^0}t_{c_{21}^0}t_{c_{20}^0}t_{c_{19}^0}.
\]
The four boundary twists cancel four twists of $W'W$, and the eight meridian twists cancel against $B_0^{-1}$. The four twists we keep are given by \eqref{four} with $U=t_{\alpha_1} t_{\alpha_4} t_{\alpha_6} t_{\eta_1}^{-1}$ and $L=t_{\alpha_6}t_{\eta_1}$.

In the odd gluing $a_6,a_{12},a'_{15}$ bound a 3-holed torus with meridians $\alpha_6,\alpha_1,\alpha_4$. The star relation \eqref{star} gives
\[
  t_{a'_{15}}t_{a_{12}}t_{a_6}=t_{\alpha_6}^3 t_{\alpha_1}^3 t_{\alpha_4}^3\, t_{c_{25}^1}t_{c_{24}^1}t_{c_{23}^1}.
\]
The nine meridian twists cancel, leaving $\lambda_1,T^{-1}(\lambda_1),T^{-2}(\lambda_1)$ for $T=t_{\alpha_6}t_{\alpha_1}t_{\alpha_4}$.

We use the star relation also for the odd $T_2$, with meridians $\alpha_3,\alpha_1,\alpha_8$. For the even $T_2$ and both $T_3,T_4$, take $m=1$ and use, respectively,
\[
 (\alpha_1,\alpha_8,\alpha_3,\eta_2),\quad
 (\alpha_2,\alpha_5,\alpha_4,\eta_3),\quad
 (\alpha_2,\alpha_8,\alpha_3,\eta_4)
\]
for $(\mu_0,\mu_1,\mu_2,\mu_3)$. Thus the second meridian occurs four times and $\eta_i$ drops out. On either $T_5$ take $m=0$, $U=t_{\alpha_5}t_{\alpha_6}$ and $L=t_{\alpha_3}t_{\alpha_4}$. This proves~\eqref{local} for $i=1,\ldots,5$.

\setlength{\intextsep}{3pt}
\setlength{\intextsep}{12pt plus 6pt minus 4pt}
\FloatBarrier


\FloatBarrier

\clearpage
\section{Breeding in the genus--3 pencil}\label{gthree}
It remains to replace the twists in $Q_0$. For both breedings we will use the same lift of the Matsumoto--Cadavid--Korkmaz relation to $\Mod(\Sigma_3^4)$, together with two 5-holed sphere relations. In the odd case we will also need two lantern relations.

\subsection{A 4-holed genus--3 pencil}
\begin{figure}[!htbp]
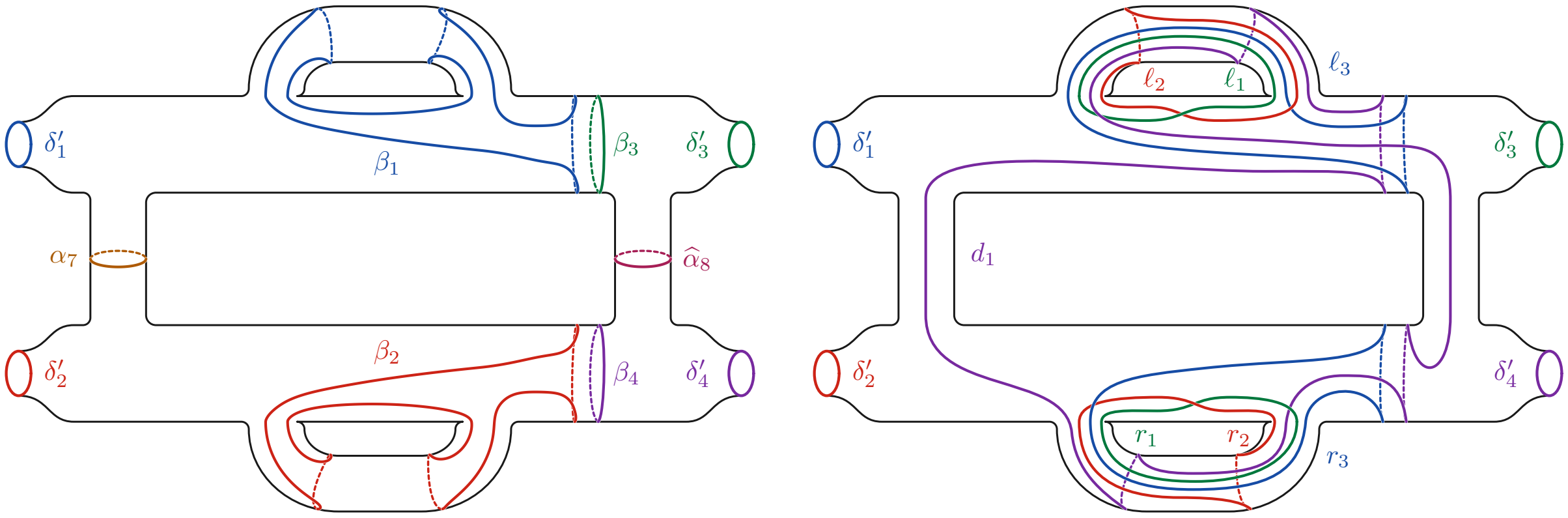
\centering
\includegraphics[page=6,width=.487\linewidth]{figures.pdf}\hfill\includegraphics[page=7,width=.487\linewidth]{figures.pdf}
\caption{The decomposition of $\Sigma_3^4$ and the 7-chain. The two 3-chains $\ell_3,\ell_2,\ell_1$ and $r_1,r_2,r_3$ are joined by $d_1$ in purple. Dashed arcs run on the back of the surface.}\label{chain}
\end{figure}

We draw $\Sigma_3^4$ as in Figure~\ref{chain} to make it easier to see the two embeddings in Figures~\ref{eg3} and~\ref{og3}. The upper and lower handles belong to two copies of $\Sigma_1^2$, with boundary pairs $(\beta_1,\beta_3)$ and $(\beta_2,\beta_4)$, respectively. These are the regular neighborhoods of the two 3-chains in the picture on the right. The two tori are joined at either end by a 4-holed sphere. Cutting the one on the left along $\alpha_7$ and the one on the right along $\widehat{\alpha}_8$, we get the four pairs of pants
\[
 (\delta'_1,\alpha_7,\beta_1),\quad
 (\delta'_2,\alpha_7,\beta_2),\quad
 (\delta'_3,\widehat{\alpha}_8,\beta_3),\quad
 (\delta'_4,\widehat{\alpha}_8,\beta_4).
\]
In particular, the boundary component $\delta'_i$ and the curve $\beta_i$ of the same color cobound a pair of pants. We keep these colors in both embeddings. The image of $\widehat{\alpha}_8$ will agree with $\alpha_8$ for only one of them. For this section put
\[
 R=t_{\beta_1}t_{\beta_2}t_{\beta_3}t_{\beta_4},\quad S=t_{\alpha_7}t_{\widehat{\alpha}_8},\quad \Delta={\textstyle\prod_{i=1}^4} t_{\delta'_i}.
\]
Consider the 7-chain $\ell_3,\ell_2,\ell_1,d_1,r_1,r_2,r_3$, where the $\ell_i$ are on the upper torus. Put
\[
 \Gamma=t_{r_3}t_{r_2}t_{r_1}t_{\ell_3}t_{\ell_2}t_{\ell_1},\qquad
 d_i=\Gamma^{-(i-1)}(d_1),\qquad D=t_{d_4}t_{d_3}t_{d_2}t_{d_1} .
\]
Let us recall the chain and lantern calculation in~\cite[Section~3.1]{H} with this marking. Denote the two boundary curves of a regular neighborhood of the 7-chain by $\zeta_1,\zeta_2$, with $\zeta_1$ on the $\alpha_7$ side. The two 3-chain relations and the 7-chain relation give
\begin{equation}\label{chains}
 \Gamma^4=R,\qquad H:=(\Gamma t_{d_1})^4=R D,\qquad
 H^2=t_{\zeta_1}t_{\zeta_2}.
\end{equation}
In the middle equality above we moved all four copies of $\Gamma$ to the left.

Let us now consider $H$ and number the braid generators along the 7-chain. Then $\Gamma t_{d_1}$ corresponds to the braid
\[
 \sigma_7\sigma_6\sigma_5\,\sigma_1\sigma_2\sigma_3\,\sigma_4,
\]
with permutation $(1\,2\,3\,4\,8\,7\,6\,5)$. Now take its fourth power. The strands are reversed and we have $\binom{8}{2}$ positive crossings. Each pair therefore crosses once, so this is the positive half-twist.

Its lift $H$ exchanges $\beta_1,\beta_2$ and $\beta_3,\beta_4$ in pairs. Hence $R$ commutes with $H$, and therefore also with $D$.

On the 4-holed sphere with boundaries $\delta'_1,\delta'_2,\beta_1,\beta_2$ we have the lantern relation
\[
 t_{\alpha_7}\,t_{H(\alpha_7)}t_{\zeta_1}=t_{\delta'_1}t_{\delta'_2} t_{\beta_1}t_{\beta_2}.
\]
Indeed, $\zeta_1$ cuts off $\beta_1,\beta_2$, and $\alpha_7$ cuts off $\delta'_1,\beta_1$. Shrink $\beta_1,\beta_2$ to marked points in the disk bounded by $\zeta_1$. By \eqref{chains}, the square of the induced braid is the positive full twist. Since the 2-strand braid group is infinite cyclic, $H$ induces the positive half-twist, giving the third lantern curve $H(\alpha_7)$. At the other end we likewise have
$t_{\widehat{\alpha}_8}\,t_{H(\widehat{\alpha}_8)}t_{\zeta_2}=t_{\delta'_3}t_{\delta'_4} t_{\beta_3}t_{\beta_4}$.
Multiplying the two relations and using \eqref{chains} gives
\[
 \Delta R=S(H SH^{-1})H^2=(SH)^2=R^2(SD)^2 .
\]
We thus obtain the lift
\begin{equation}\label{mck}
                         \Delta=R(SD)^2 .
\end{equation}

\begin{figure}[!htbp]
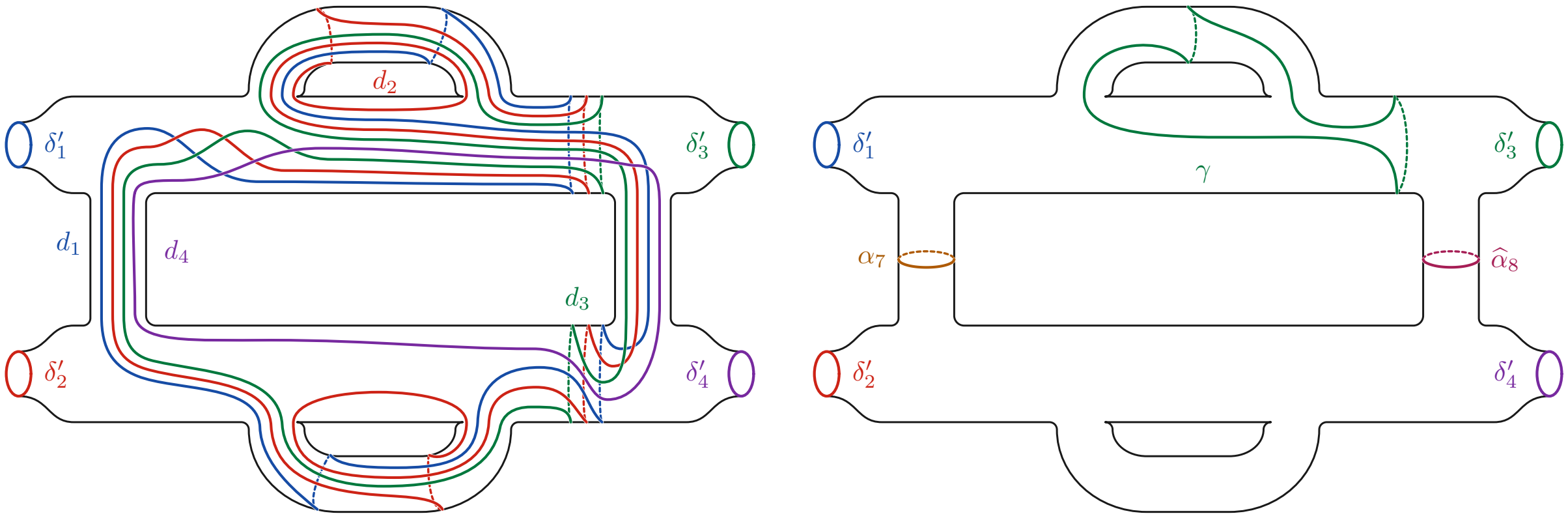
\centering
\includegraphics[page=8,width=.487\linewidth]{figures.pdf}\hfill\includegraphics[page=9,width=.487\linewidth]{figures.pdf}
\caption{The curves $d_1,d_2,d_3,d_4$ in blue, red, green and purple, on the left, and $\gamma$ in green on the right.}\label{dcurves}
\end{figure}

\subsection{Changing the multiplicities}
Of the sixteen positive twists in \eqref{mck}, we will keep eight and use the other eight for cancellations. The next lemma allows us to choose the multiplicities of $\alpha_7,\widehat{\alpha}_8$ among the latter to be $(4,0)$ or $(3,1)$.

\begin{lemma}\label{wind}
For $k=1,2$ let $d'_1=t_{\alpha_7}^k t_\gamma(d_1)$ and $d'_i=t_\gamma(d_i)$ for $i=2,3,4$, where $\gamma$ is the curve in Figure~\ref{dcurves}. Set
\[
 V_k=t_{S^{-1}(d'_4)}t_{d'_4}\,t_{S^{-1}(d'_3)}t_{d'_3}\,
     t_{S^{-1}(d'_2)}t_{d'_2}\,t_{S^{-1}(d'_1)}t_{d'_1}.
\]
In $\Mod(\Sigma_3^4)$ we have
\begin{equation}\label{windrel}
              \Delta=R\,t_{\alpha_7}^{2+k}t_{\widehat{\alpha}_8}^{2-k}V_k .
\end{equation}
\end{lemma}
\begin{proof}
We first leave out the twist along $\gamma$. Moving the second copy of $S$ to the left in \eqref{mck} gives
\[
 SD\underline{S}D=S^2(S^{-1}D S)D=S^2 I_4 I_3 I_2 I_1,
 \qquad I_i=(S^{-1}t_{d_i} S)t_{d_i} .
\]
Here we used that $S^{-1}(d_i)$ misses $d_j$ whenever $i<j$. Now $\Gamma$ commutes with $S$, so we only need to check $i=1$. Undo one twist at each end of $d_1$ in Figure~\ref{dcurves}. The curve we get is disjoint from all three of $d_2,d_3,d_4$. We can also check this in Table~\ref{marking}: draw $S^{-1}(d_1)$ with word $x_{10}x_{13}\bar x_2 x_{15}\bar x_8 x_7$ alongside each $d_j$ in the even polygon of Appendix~\ref{polygon}.

As in Lemma~\ref{torlemma}, $S^2 I_1=(St_{d_1})^2$ interchanges the ends of the 3-chain $\alpha_7,d_1,\widehat{\alpha}_8$, so $I_1$ does as well. Put $I=I_4 I_3 I_2 I_1=S^{-2}R^{-1}\Delta$. Since $\gamma$ is disjoint from the curves of $R$ and $S$, conjugating the four pairs by $t_\gamma$ preserves both $I$ and this exchange. Keeping the same notation for the conjugated pairs, we get
\[
 V_k=I\,\big(I_1^{-1}t_{\alpha_7}^k I_1\big)t_{\alpha_7}^{-k}
    = I\,t_{\widehat{\alpha}_8}^k t_{\alpha_7}^{-k}.
\]
Since $\Delta$ is central and the curves of $R$ and $S$ are disjoint, $I=S^{-2}R^{-1}\Delta$ commutes with $t_{\alpha_7}$ and $t_{\widehat{\alpha}_8}$. This gives \eqref{windrel}.
\end{proof}

\begin{figure}[!htbp]
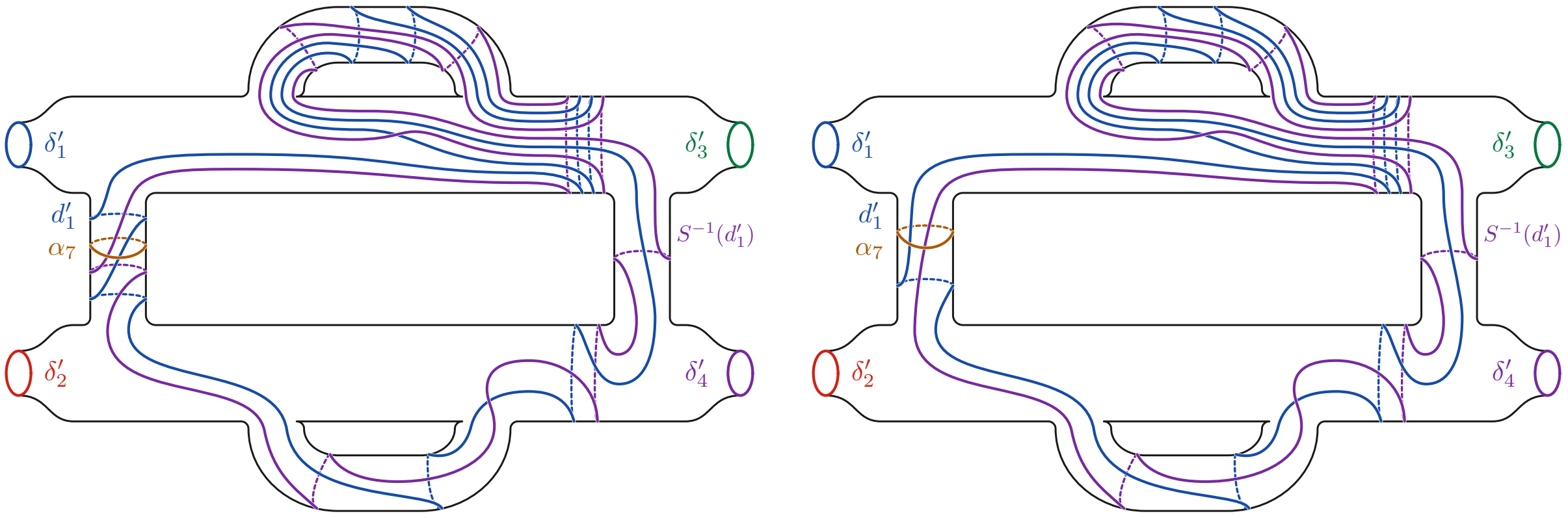
\centering
\includegraphics[page=10,width=.487\linewidth]{figures.pdf}\hfill\includegraphics[page=11,width=.487\linewidth]{figures.pdf}
\caption{The first pair $d'_1,S^{-1}(d'_1)$ for $k=2$ on the left and $k=1$ on the right. A positive twist about the ochre curve $\alpha_7$ takes the right pair to the left one. The other six vanishing cycles agree on this surface.}\label{pairs}
\end{figure}

\subsection{The two embeddings}
\begin{figure}[!p]
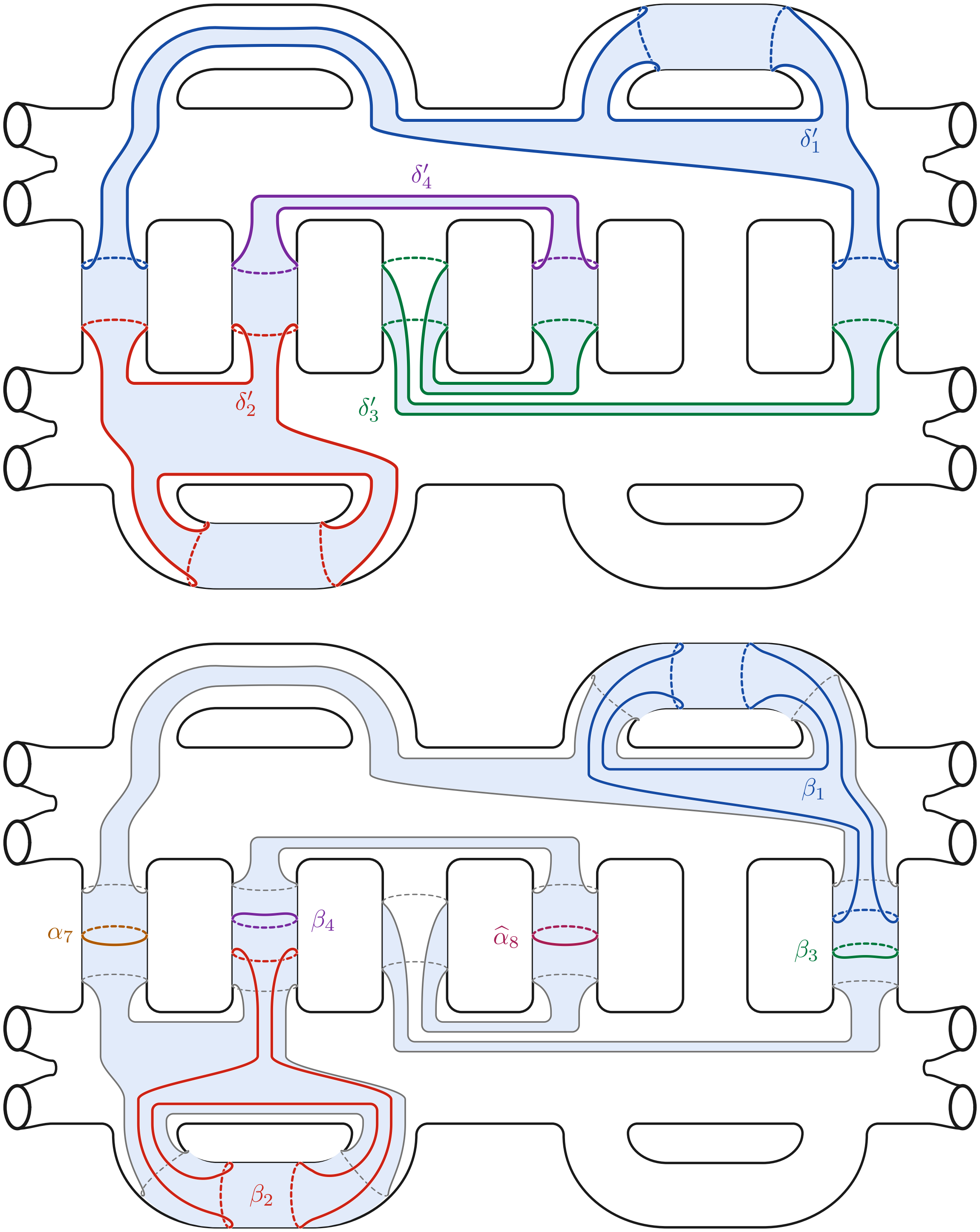

\centering
\includegraphics[page=12,width=.985\linewidth]{figures.pdf}\par\medskip
\includegraphics[page=13,width=.985\linewidth]{figures.pdf}
\caption{The even embedding of $\Sigma_3^4$. The four boundary components above are $\delta'_1,\delta'_2,\delta'_3,\delta'_4$ in blue, red, green and purple. Below are the images of $\beta_1,\ldots,\beta_4,\alpha_7,\widehat{\alpha}_8$ of Figure~\ref{chain}.}\label{eg3}
\end{figure}

Set $k=2-\eps$. Let us now locate the genus--$3$ pencil in $\Sigma_9^8$. Cut along the four curves $\delta'_1,\ldots,\delta'_4$ in the top pictures of Figures~\ref{eg3} and~\ref{og3}. In either case we get a copy of $\Sigma_3^{12}$ containing all eight boundary components of $\Sigma_9^8$, and a copy of $\Sigma_3^4$ on which we embed our pencil. To see the embedding, match each $\delta'_i$ above with the $\beta_i$ of the same color below. For $i=1,2$ the pair of pants they cobound has third boundary $\alpha_7$, on the far left in Figure~\ref{eg3} and the far right in Figure~\ref{og3}. For $i=3,4$ the third boundary is $\widehat{\alpha}_8$. Removing the four pairs of pants leaves the two tori of Figure~\ref{chain}.

We keep the same names for the images of the curves. In both embeddings $\beta_4=\alpha_6$ and $\alpha_7$ is the core of the seventh annulus in \eqref{matching}. In the even case $(\beta_3,\widehat{\alpha}_8)=(\alpha_5,\alpha_8)$, whereas both $\beta_3$ and $\widehat{\alpha}_8$ are auxiliary curves in the odd case.

Observe that $\alpha_1$ and $\alpha_2$ are meridians of the two tori bounded by $\beta_1,\beta_3$ and $\beta_2,\beta_4$, respectively. In terms of the 7-chain of Figure~\ref{chain}, for both embeddings we have
\[
 \alpha_1=t_{\ell_1}(\ell_2),\qquad
 \alpha_2=t_{r_1}(r_2),\qquad
 \gamma=t_{\ell_3}^{-1}(\alpha_1).
\]
These identifications can also be checked directly from Table~\ref{marking} using \eqref{action}. Figures~\ref{marks} and~\ref{firstpairs} show the images of $\gamma$ and the first pair of vanishing cycles of $V_{2-\eps}$.

To see where the four boundary twists of this pencil come from, let us single out $t_{\delta'_4}$ and group the remaining twists of $Q_0$ into three subwords $Y_1,Y_2,Y_3$ as follows.
\[
\begin{array}{c|cccc}
 & \delta'_4 & Y_1 & Y_2 & Y_3\\ \hline
 \text{even}& a_{13}&t_{a_{15}}t_{a_{12}}t_{a_9}&t_{a'_{15}}t_{a'_{12}}t_{a'_9}&t_{a'_{13}}=t_{\delta'_3}\\
 \text{odd}& a_{20}&t_{a_9}t_{a_2}t_{a_{21}}&t_{a'_5}t_{a'_{12}}t_{a'_1}&t_{a'_{13}}t_{a_{19}}t_{a_3}
\end{array}
\]
By commutativity of twists along disjoint curves, the $Q_0$ row of Table~\ref{old} gives
\begin{equation}\label{split}
                         Q_0=Y_3 t_{\delta'_4} Y_2Y_1 .
\end{equation}

\begin{figure}[!p]
\centering
\includegraphics[page=14,width=.985\linewidth]{figures.pdf}\par\medskip
\includegraphics[page=15,width=.985\linewidth]{figures.pdf}
\caption{The odd embedding of $\Sigma_3^4$. The four boundary components above are $\delta'_1,\delta'_2,\delta'_3,\delta'_4$ in blue, red, green and purple. Below are the images of $\beta_1,\ldots,\beta_4,\alpha_7,\widehat{\alpha}_8$ of Figure~\ref{chain}.}\label{og3}
\end{figure}
\FloatBarrier
\begin{figure}[!htbp]
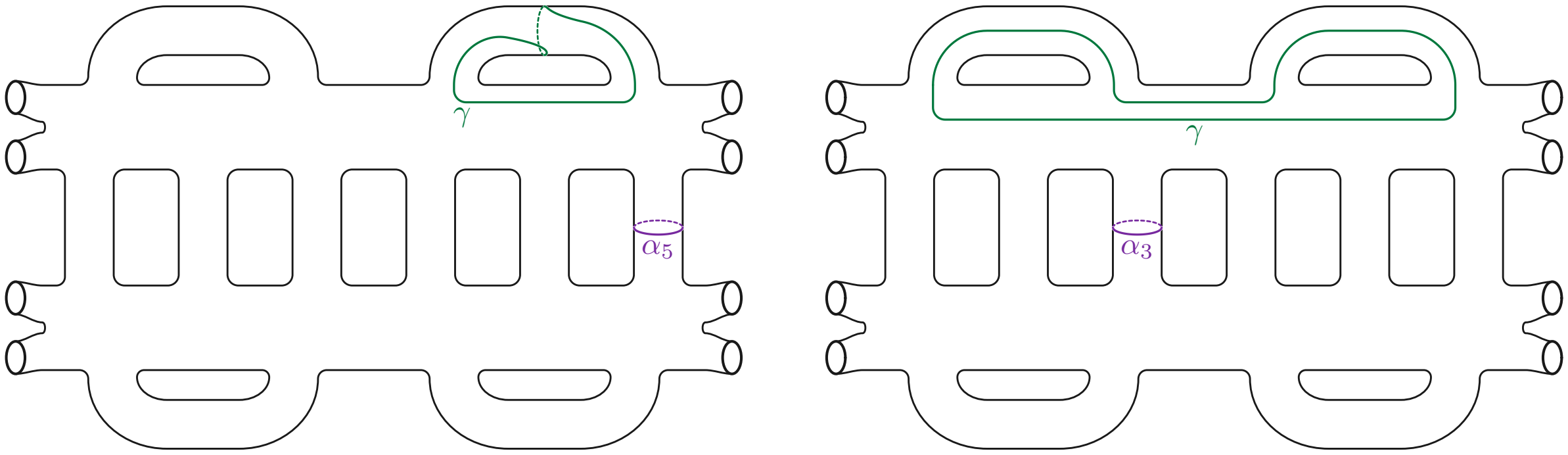

\centering
\includegraphics[page=16,width=.484\linewidth]{figures.pdf}\hfill\includegraphics[page=17,width=.484\linewidth]{figures.pdf}
\caption{The curve $\gamma$ in green, curves $\alpha_5$ and $\alpha_3$ in purple.}\label{marks}
\end{figure}
\begin{figure}[!p]
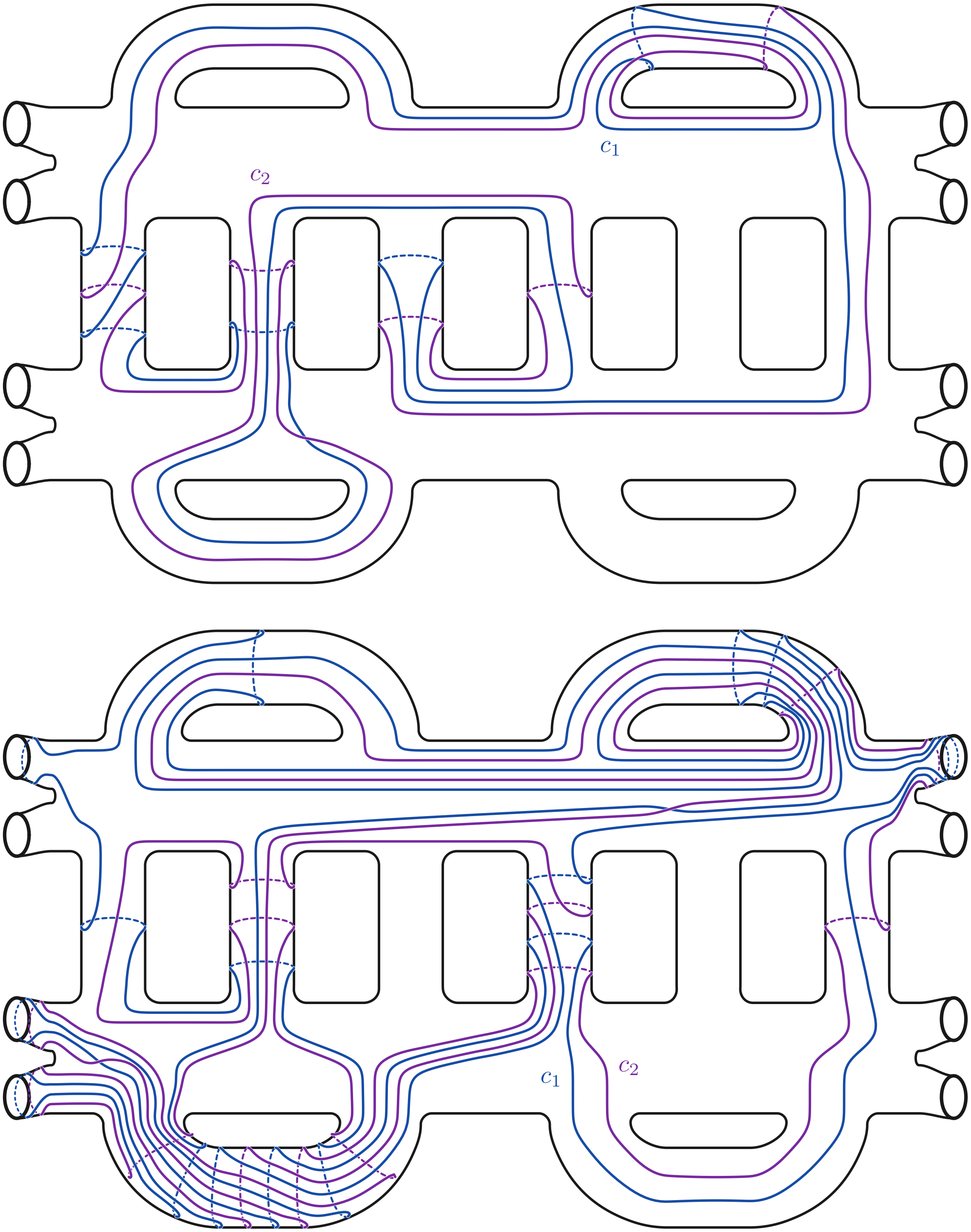

\centering
\includegraphics[page=18,width=.978\linewidth]{figures.pdf}\par\medskip
\includegraphics[page=19,width=.978\linewidth]{figures.pdf}
\caption{The first two vanishing cycles $c_1^\eps,c_2^\eps$ in blue and purple. These are the images of the two pairs in Figure~\ref{pairs} under the even and odd embeddings, respectively.}\label{firstpairs}
\end{figure}

In the even case thicken the three arcs in $D_9,D_{12},D_{15}$ from $h_3$ to $v_1,h_1,v_2$, together with the four holes. Do the same on $E'$. Join the resulting 5-holed spheres along $\alpha_7$ and identify the two copies of $\alpha_1$ and of $\alpha_2$ on the respective spheres. Attach $D_{13},D'_{13}$ along $\alpha_6,\alpha_5$ and join them along $\alpha_8$ (Figure~\ref{eg3}).

In the odd case the two 5-holed spheres for $Y_1,Y_2$ similarly give a genus--$2$ surface with boundary $\delta'_1,\delta'_2,\beta_3,\alpha_6$. Attach the pair of pants bounded by $\alpha_6,\widehat{\alpha}_8,\delta'_4$ along $\alpha_6$. The last handle is given by a band joining $\beta_3$ to $\widehat{\alpha}_8$ through $\alpha_5$ and back through $\alpha_8$. The band sum is $\delta'_3$ (Figures~\ref{og3} and~\ref{lanterns}).

We can now cancel the twist about $\delta'_4$ in both cases, and the one about $\delta'_3$ in the even case. We will get the twists about $\delta'_1,\delta'_2$ from $Y_1,Y_2$, respectively. In the odd case we will also need to recover the twist about $\delta'_3$ from $Y_3$.

\subsection{Two 5-holed sphere relations}
For $j=1,2$, cut the torus bounded by $\beta_j,\beta_{j+2}$ along $\alpha_j$ and attach the pair of pants bounded by $\beta_j,\alpha_7,\delta'_j$ along $\beta_j$. On the resulting 5-holed sphere in Figure~\ref{dais1} or~\ref{dais2}, apply \eqref{daisy} with
\[
 (z,s,q_1,q_2,q_3)=(\delta'_j,\alpha_7,\alpha_j,\beta_{j+2},\alpha_j).
\]
Here $q_1,q_3$ are the two copies of $\alpha_j$ obtained by cutting, and $\rho$ is $\beta_j$. The curves $b_1,b_2,b_3$ give the three twists of $Y_j$ in the order in which they act. Hence
\begin{equation}\label{daisies}
 t_{\beta_j}Y_j=t_{\delta'_j}t_{\alpha_7}^2t_{\alpha_j}^2t_{\beta_{j+2}},
 \qquad j=1,2.
\end{equation}

\begin{figure}[!p]
\centering
\includegraphics[page=20,width=.937\linewidth]{figures.pdf}\par\medskip
\includegraphics[page=21,width=.937\linewidth]{figures.pdf}
\par\medskip
\begin{minipage}[c]{.19\linewidth}
\includegraphics[page=32,width=1\linewidth]{figures.pdf}
\end{minipage}\hspace{.017\linewidth}%
\begin{minipage}[c]{.72\linewidth}
\centering
$\begin{aligned}
 \eps=0\qquad & t_{\beta_1}t_{a_{15}}t_{a_{12}}t_{a_{9}}=t_{\delta^\prime_1}t_{\alpha_7}^2t_{\alpha_1}^2t_{\alpha_5},\\[6pt]
 \eps=1\qquad & t_{\beta_1}t_{a_{9}}t_{a_{2}}t_{a_{21}}=t_{\delta^\prime_1}t_{\alpha_7}^2t_{\alpha_1}^2t_{\beta_3}.
\end{aligned}$
\end{minipage}
\caption{The two embeddings of $\Sigma_0^5$ for $Y_1$. In each row the twists on the left are read from right to left in blue, red, green and purple.}\label{dais1}
\end{figure}
\begin{figure}[!p]
\centering
\includegraphics[page=22,width=.937\linewidth]{figures.pdf}\par\medskip
\includegraphics[page=23,width=.937\linewidth]{figures.pdf}
\par\medskip
\begin{minipage}[c]{.19\linewidth}
\includegraphics[page=33,width=1\linewidth]{figures.pdf}
\end{minipage}\hspace{.017\linewidth}%
\begin{minipage}[c]{.72\linewidth}
\centering
$\begin{aligned}
 \eps=0\qquad & t_{\beta_2}t_{a'_{15}}t_{a'_{12}}t_{a'_{9}}=t_{\delta^\prime_2}t_{\alpha_7}^2t_{\alpha_2}^2t_{\alpha_6},\\[6pt]
 \eps=1\qquad & t_{\beta_2}t_{a'_{5}}t_{a'_{12}}t_{a'_{1}}=t_{\delta^\prime_2}t_{\alpha_7}^2t_{\alpha_2}^2t_{\alpha_6}.
\end{aligned}$
\end{minipage}
\caption{The two embeddings of $\Sigma_0^5$ for $Y_2$. In each row the twists on the left are read from right to left in blue, red, green and purple.}\label{dais2}
\end{figure}

\subsection{Two more lanterns in the odd case}
\begin{figure}[!p]
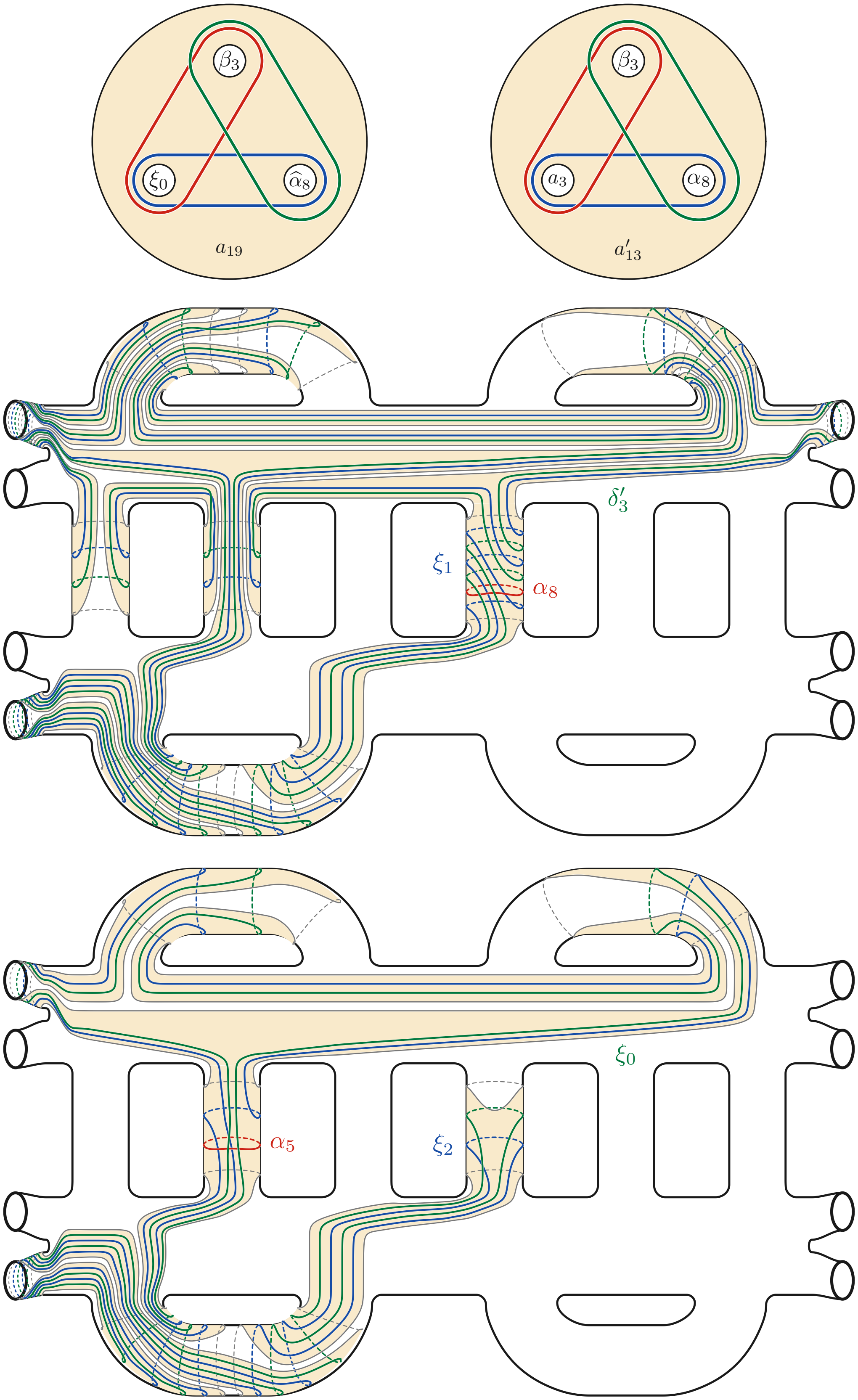

\centering
\includegraphics[page=24,width=.282\linewidth]{figures.pdf}\hspace{.11\linewidth}\includegraphics[page=25,width=.282\linewidth]{figures.pdf}\par\smallskip\includegraphics[page=26,width=.873\linewidth]{figures.pdf}\par\medskip
\includegraphics[page=27,width=.873\linewidth]{figures.pdf}
\caption{The two lanterns for the odd pencil. The blue curves are $\xi_1,\xi_2$. The red and green curves are $\alpha_8,\delta^\prime_3$ in the first lantern and $\alpha_5,\xi_0$ in the second.}\label{lanterns}
\end{figure}

In the odd case we still need the twist about $\delta'_3$. Put $J_0=1$ and $J_1=t_{\xi_2}t_{\xi_1}$ for the curves of Figure~\ref{lanterns}. We claim that
\begin{equation}\label{fork}
             t_{\delta'_3} t_{\alpha_5}^{2-\eps}J_\eps=t_{\beta_3}^2t_{\widehat{\alpha}_8}^\eps Y_3 .
\end{equation}
For $\eps=0$ both sides are $t_{\delta'_3} t_{\alpha_5}^2$. For $\eps=1$ take the two lanterns shown there, where $\xi_0$ is a boundary curve of the first lantern and an interior curve of the second. They give
\begin{equation}\label{lanternrels}
 t_{\delta'_3} t_{\alpha_8} t_{\xi_1}=t_{\beta_3}t_{\widehat{\alpha}_8}\, t_{\xi_0}t_{a_{19}},\qquad
 t_{\xi_0} t_{\alpha_5} t_{\xi_2}=t_{\beta_3} t_{\alpha_8} t_{a_3}t_{a'_{13}} .
\end{equation}
Substitute for $t_{\alpha_5}t_{\xi_2}$ using the second relation. Since $\xi_1$ is disjoint from $a_3$ and $a'_{13}$, we can now apply the first relation and cancel the twists about $\xi_0$. We get
\begin{align*}
 t_{\delta'_3} t_{\alpha_5} t_{\xi_2}t_{\xi_1}
   &=t_{\delta'_3} t_{\xi_0}^{-1} t_{\beta_3} t_{\alpha_8} t_{a_3}t_{a'_{13}}\underline{t_{\xi_1}}\\
   &=t_{\beta_3} t_{\xi_0}^{-1}(t_{\delta'_3} t_{\alpha_8} t_{\xi_1})t_{a_3}t_{a'_{13}}
    = t_{\beta_3}^2t_{\widehat{\alpha}_8}\,Y_3.
\end{align*}
Thus $c_9^1=\xi_1$ and $c_{10}^1=\xi_2$.

\FloatBarrier
\subsection{Completing the breeding}\label{completion}
\begin{prop}\label{monodromy}
The factorizations in \eqref{mainword} hold in $\Mod(\Sigma_9^8)$ and all the vanishing cycles are nonseparating.
\end{prop}
\begin{proof}
Substituting~\eqref{daisies} in~\eqref{split} gives the three boundary twists $t_{\delta'_3}^{-1}\Delta$. Now apply Lemma~\ref{wind} with $k=2-\eps$. Since $Y_3$ commutes with $R$ and $S$, we get
\begin{align*}
 Q_0
 &= t_{\alpha_1}^2 t_{\alpha_2}^2 t_{\alpha_7}^4\,Y_3 t_{\beta_3} t_{\beta_4} (t_{\beta_1}t_{\beta_2})^{-1}t_{\delta'_3}^{-1}\Delta\\
 &= t_{\alpha_1}^2 t_{\alpha_2}^2 t_{\beta_4}^2 t_{\alpha_7}^{8-\eps}
          \big(t_{\delta'_3}^{-1} t_{\beta_3}^2t_{\widehat{\alpha}_8}^\eps Y_3\big)V_{2-\eps}\\
 &= t_{\alpha_1}^2 t_{\alpha_2}^2 t_{\alpha_6}^2 t_{\alpha_7}^{8-\eps}t_{\alpha_5}^{2-\eps}\,J_\eps V_{2-\eps}.
\end{align*}
For the last equality, use~\eqref{fork} and $\beta_4=\alpha_6$. We now have the last row of Table~\ref{powers}, where $P_0=J_\eps V_{2-\eps}$. Putting this into~\eqref{new} gives~\eqref{mainword}.

It remains to check nonseparation. The eight curves we retain on each of $E,E'$ are nonseparating by Table~\ref{input}, and remain so after the Hurwitz moves. Each new curve on $T_i$, $i>0$, meets a meridian once, as we see from \eqref{four} and \eqref{star}. Each $d_i$ also meets $\alpha_7$ once; the twists defining $V_{2-\eps}$ preserve this curve. We are left with $\xi_1,\xi_2$ in the odd case. Both have algebraic intersection $\pm1$ with $x_1$ in the polygon of Appendix~\ref{polygon}.
\end{proof}

\subsection{On the choices in the breeding}
How did we choose the pairings in~\eqref{matching}? Euler characteristic $4$ requires $44$ positive twists in the interior of $\Sigma_9^8$ after cancellation. Consider, for instance, $\alpha_1$. The tori $T_1,T_2$ and the first daisy supply $2(2+\eps)+2$ twists about it. We therefore pair two $v_i$ in the even case and two $h_i$ in the odd case.

We take $m=1$ in~\eqref{four} to eliminate $t_{\eta_i}$. On $T_5$ we instead need two twists about each meridian. As for $\alpha_7$, the daisies supply four of its $8-\eps$ twists. The remaining $2+k=4-\eps$ come from~\eqref{windrel}.

\begin{remark}\label{twisted}
The pairs in Figure~\ref{pairs} differ by a single twist. Could a sequence of fibered Luttinger surgeries~\cite[Section~4]{BL} relate our pencils? It would have to pass through a $4$--manifold with $b_1>0$. Indeed, $\mathrm e=4$ and $\sigma=0$ are preserved, so $b^+=1+b_1$. For $b_1=0$ the surgery torus, of square zero and disjoint from a regular fiber $F$, is torsion in homology since $F^\perp$ is negative definite. Thus $H_2(M;\Z)\to H_2(X;\Z)$ is onto for its exterior $M$, as the next map pairs with the torus. If $b_1=0$ on both sides, the intersection forms have the same parity, since the square of any class coming from $M$ can be calculated in $M$. This also rules out simultaneous surgeries on disjoint tori.

For a fibered Klein bottle surgery, $H_2(X,M;\Z)=\Z_2$ and the argument breaks down. A single such surgery would require $[K]=[F]$ in $H_2(X_1;\Z_2)$. Indeed, $w_2(X_1)=\PD[F]\bmod 2$ restricts to $w_2(M)=0$ since $M$ also embeds in $X_0$. By the Thom isomorphism the kernel of restriction is generated by the dual of $K$.
\end{remark}

\begin{remark}\label{count}
Our breedings can be broken down into the genus--$1$ pencil of cubics on $\CP\#8\CPb$ and the genus--$0$ pencil of conics on $\CP$, with smallest supports $\Sigma_1^1$ and $\Sigma_0^4$, respectively. Indeed, up to braid relations either relator in~\eqref{mainword} is a product of conjugates of 2-chain and lantern relators and their inverses~\cite{Luo,Wand}. Here we allow a boundary of a lantern to bound a disk. For the respective signed counts $m,n$, the exponent sum and the signature of Endo--Nagami~\cite{EN,Wand} give
\[
 11m-n=44-8,\qquad -7m+n=-8+8 .
\]
Indeed, upon capping we get a fibration of signature $-8$ and each inverse boundary twist contributes $1$. Thus $m=9$ and $n=63$. In the odd case we save a lantern on each of $T_1,T_2$ by using the 3-holed torus relation~\cite[Sections~3.3--3.4]{KorkmazOzbagci}, only to use two more in~\eqref{lanternrels}.
\end{remark}

\begin{remark}\label{choices}
We still have the freedom to twist the longitudes about the meridians and to conjugate by $t_\gamma$ in Lemma~\ref{wind}. We used this freedom to kill the fundamental groups. Omitting $t_\gamma$ gives $H_1=\Z$ in both cases. Omitting $t_{\alpha_3}$ on $T_2$ gives $H_1=\Z_2$ in the odd case, whereas omitting $t_{\alpha_5}^2$ on $T_3$ still gives $H_1=0$ in the even case, by~\eqref{action} and Tables~\ref{marking}--\ref{oddwords}.
\end{remark}

\begin{figure}[p]
\centering\setlength{\abovecaptionskip}{7pt}
\includegraphics[page=60,trim=3bp 3bp 3bp 3bp,clip,height=\dimexpr\textheight-24pt\relax]{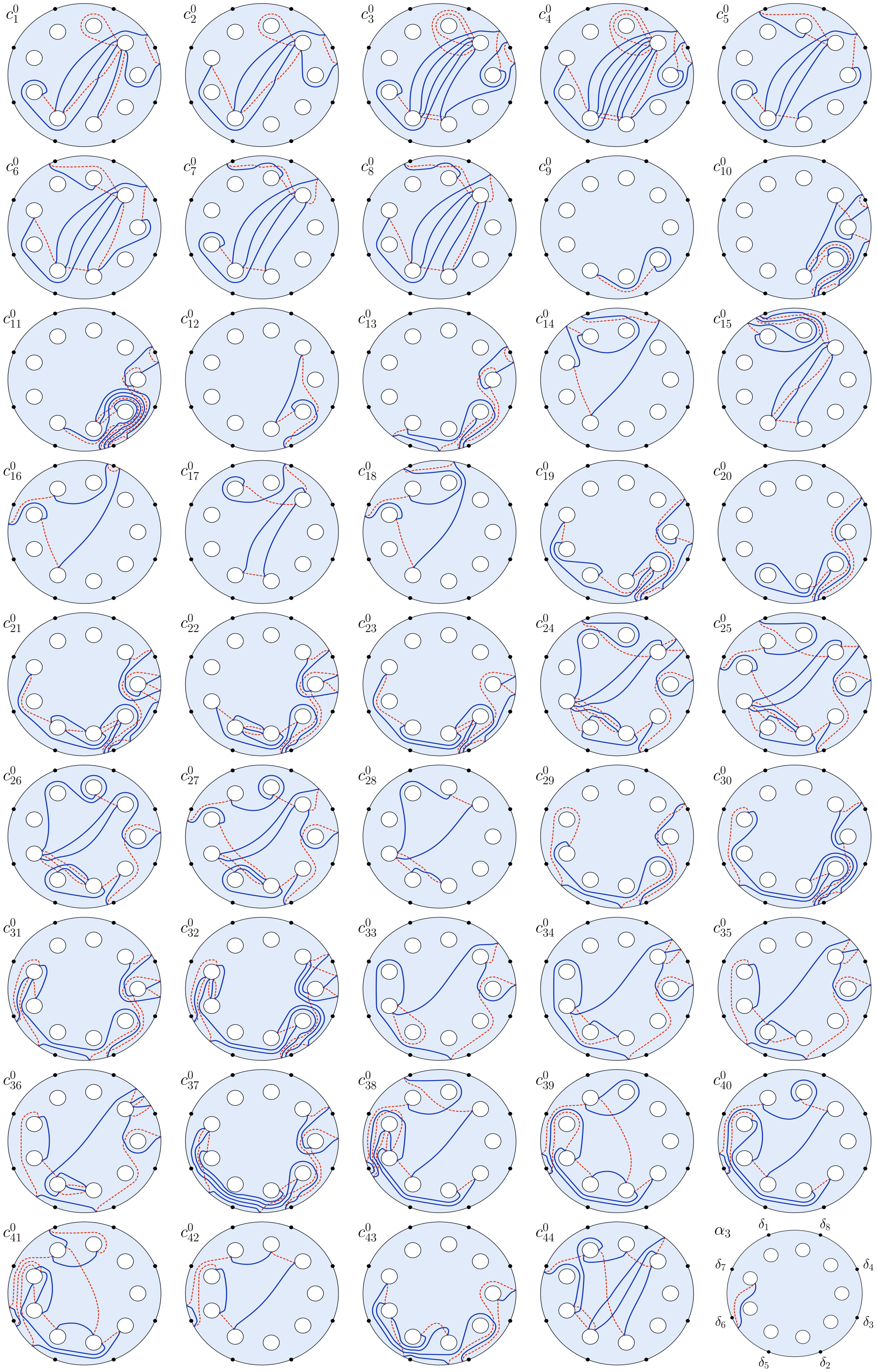}
\caption{The vanishing cycles $c_1^0,\ldots,c_{44}^0$ of $(X_0,f_0)$ and the curve $\alpha_3$.}\label{cycles0}
\end{figure}
\begin{figure}[p]
\centering\setlength{\abovecaptionskip}{7pt}
\includegraphics[page=61,trim=3bp 3bp 3bp 3bp,clip,height=\dimexpr\textheight-24pt\relax]{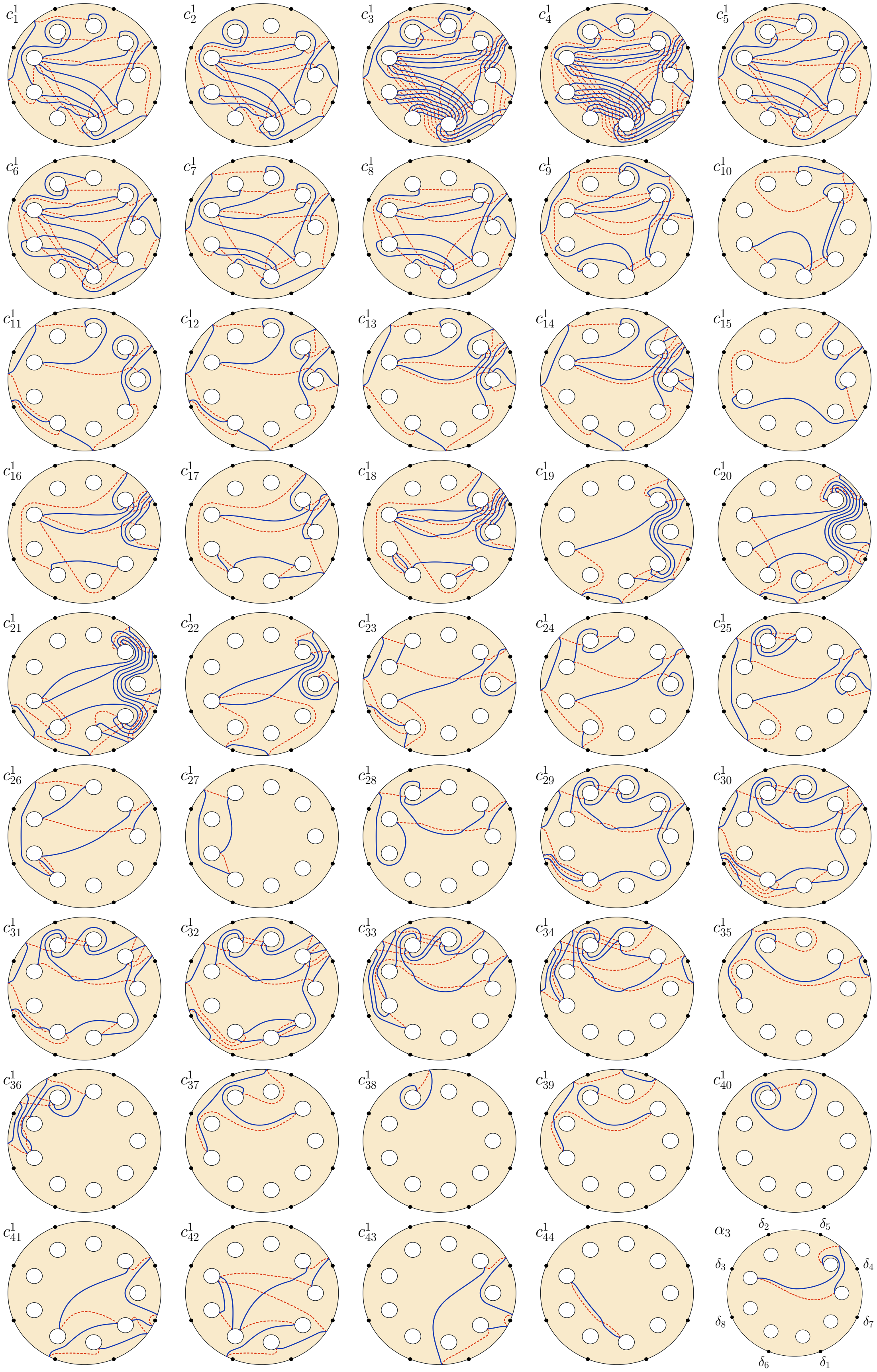}
\caption{The vanishing cycles $c_1^1,\ldots,c_{44}^1$ of $(X_1,f_1)$ and the curve $\alpha_3$.}\label{cycles1}
\end{figure}
\clearpage

\appendix
\section{Fundamental group calculations}\label{polygon}
We now prove the following proposition, which we used in Section~\ref{topology}.

\begin{prop}\label{groups}
For each $\eps=0,1$ the $c_i^\eps$ normally generate $\pi_1(\Sigma_9)$ after capping off the boundary components. In $H_1(\Sigma_9^8;\Z_2)$ their span contains the class of a boundary component if and only if $\eps=1$.
\end{prop}

\subsection{The polygons}
We first explain how to draw the $c_i^\eps$ from Tables~\ref{evenwords} and~\ref{oddwords}. As in~\cite[Appendix~A]{BHS}, we cut $\Sigma_9^8$ along $25$ disjoint properly embedded arcs into a disk. The dual loops $x_1,\ldots,x_{25}$ give a geometric basis of $\pi_1(\Sigma_9^8)$. From a common base point we go out at $x_i$ and return at $\bar x_i$, keeping the loops otherwise disjoint.

Starting at the top of each polygon in Figure~\ref{traces}, we read counterclockwise
\begin{equation}\label{polygons}
\begin{aligned}
 \eps=0\quad &x_{1} x_{2} x_{21} \bar x_{21} x_{3} x_{4} x_{5} x_{6} x_{7} x_{8} x_{9} \bar x_{7} x_{10} x_{11} x_{12} x_{13} \bar x_{12} \bar x_{3} x_{20} \bar x_{20} \bar x_{10} \bar x_{11} x_{14} x_{15} x_{16}\\
 &\bar x_{15} x_{17} \bar x_{13} x_{18} \bar x_{4} x_{22} \bar x_{22} \bar x_{1} \bar x_{18} \bar x_{9} x_{25} \bar x_{25} x_{19} \bar x_{2} \bar x_{19} x_{24} \bar x_{24} \bar x_{5} \bar x_{6} x_{23} \bar x_{23} \bar x_{17} \bar x_{16} \bar x_{8} \bar x_{14}\\[3pt]
 \eps=1\quad &\bar x_{5} x_{12} x_{2} x_{22} \bar x_{23} x_{17} \bar x_{22} \bar x_{17} x_{11} \bar x_{10} \bar x_{11} x_{24} \bar x_{9} \bar x_{8} \bar x_{12} \bar x_{16} \bar x_{20} \bar x_{1} x_{16} x_{8} x_{18} \bar x_{19} x_{9} \bar x_{6} x_{10}\\
 &x_{7} \bar x_{25} \bar x_{24} x_{14} x_{25} x_{23} x_{1} \bar x_{15} \bar x_{7} x_{6} \bar x_{14} x_{15} x_{13} \bar x_{4} x_{21} \bar x_{3} x_{5} \bar x_{13} \bar x_{18} x_{19} x_{20} \bar x_{2} x_{3} x_{4} \bar x_{21}
\end{aligned}
\end{equation}
To draw a vanishing cycle, join $\bar y$ to $z$ for every consecutive pair $y,z$ in its cyclic word. Whenever two strands share bands, we follow them until they leave the disk at different ends $v,w$. Suppose that, starting at their last common entrance, we meet $v$ before $w$ counterclockwise. We place the strand going to $v$ first at each shared exit and second at each shared entrance, again counterclockwise. The resulting arcs for each curve are pairwise disjoint.

Now let $\sigma(y)$ be the next letter after $y$ counterclockwise. Following the orbits of $y\mapsto\sigma(\bar y)$ we get the eight boundary words.

To find $x_1\cdot c$, look at the open counterclockwise interval from $x_1$ to $\bar x_1$. Count the letters of $c$ lying there, and subtract the count of their inverses. For example, tracing $\xi_1,\xi_2$ from Figure~\ref{lanterns} on the odd polygon gives
\[
 x_{13} x_{4} \bar x_{7} \bar x_{1} x_{22} x_{17} \bar x_{22} \bar x_{4} \bar x_{18} \bar x_{19} x_{20} \bar x_{16} x_{7} \qquad\text{and}\qquad x_{13} x_{4} \bar x_{7} x_{16} x_{7} \bar x_{15}.
\]
We get $x_1\cdot\xi_1=1$ and $x_1\cdot\xi_2=-1$.

Write $s_j$ for the word of $\delta_j$. To cap off the boundaries, we impose the eight relations $s_j=1$.

\subsection{Following the twists}
Let us now follow a Dehn twist on a curve or an arc. In each disk of Figures~\ref{ellchart} and~\ref{traces}, choose a point just before each band end $y$ counterclockwise. Starting at the first chosen point, run a path $p_y$ just inside the boundary to the point before $y$.

To apply $t_c$, follow $p_y$ counterclockwise. At each crossing with $c$, read its word starting there and heading out of the disk. Multiply these words in the order encountered, and call the result $F_y$. For $t_c^{-1}$, first invert each word.

We then get the following images of $y$ and of a path $u$ from the point before $v$ to the one before $w$:
\begin{equation}\label{action}
 \Phi(y)=F_y\,y\,F_{\sigma(\bar y)}^{-1},\qquad
 u\longmapsto F_v^{-1}\Phi(u)F_w .
\end{equation}
For the first formula, we insert a copy of $c$ at each crossing with $p_y$. The band at $y$ takes us to the point before $\sigma(\bar y)$, which accounts for the factor at the other end.

For the second formula, apply $\Phi$ to the letters of $p_v u p_w^{-1}$ and remove the two end paths. For example, in the order $x_1,x_2,\bar x_1,\bar x_2$, a positive twist about $x_1$ takes $x_2$ to $x_1x_2$. We only cyclically reduce when passing to free homotopy classes.

\begin{remark}\label{directcheck}
Let $s(y)$ be the boundary word starting at $y$ and $a$ the first letter of~\eqref{polygons}. Applying~\eqref{action} to $c_1^\eps,\ldots,c_{44}^\eps$ in Tables~\ref{evenwords} and~\ref{oddwords} in turn gives
\[
 x_i\longmapsto s(a)x_i s(a)^{-1},\qquad
 p_y\longmapsto s(a)\,p_y\,s(y)^{-1}.
\]
These are the images under $t_{\delta_1}\cdots t_{\delta_8}$. The loops alone miss the twists about the other seven boundary components. Together with the $p_y$ they determine the images of the cutting arcs, so~\eqref{mainword} follows by the Alexander method.
\end{remark}

\subsection{The curves on the torus}
\begin{figure}[!htbp]
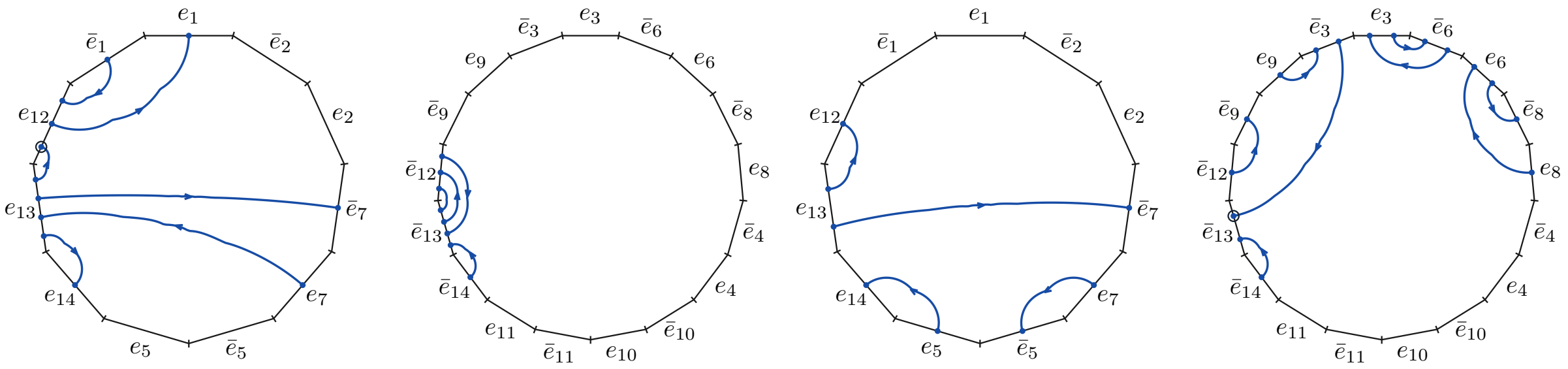

\centering
\includegraphics[page=4,width=.499\linewidth]{figures.pdf}\hfill\includegraphics[page=5,width=.499\linewidth]{figures.pdf}
\caption{The curves $a_2$ and $a_7$ on $E$. Starting at the circled point, cross the band and follow the arc at the other end. Bands $12,13,14$ join the two disks.}\label{ellchart}
\end{figure}

Let us go back to the curves $a_i$ in Figure~\ref{toruscurves}. We recover $E=\Sigma_1^{12}$ from the two disks of Figure~\ref{ellchart} by attaching fourteen bands. Orient the core $e_i$ from the end marked $e_i$ to the one marked $\bar e_i$. Starting at the top, the counterclockwise orders are
\begin{equation}\label{vertices}
\begin{gathered}
e_{1}, \bar e_{1}, e_{12}, e_{13}, e_{14}, e_{5}, \bar e_{5}, e_{7}, \bar e_{7}, e_{2}, \bar e_{2},\\
e_{3}, \bar e_{3}, e_{9}, \bar e_{9}, \bar e_{12}, \bar e_{13}, \bar e_{14}, e_{11}, \bar e_{11}, e_{10}, \bar e_{10}, e_{4}, \bar e_{4}, e_{8}, \bar e_{8}, e_{6}, \bar e_{6}.
\end{gathered}
\end{equation}
Bands $1$ through $8$ cut off $v_1,\ldots,v_4,h_1,\ldots,h_4$, in order, and bands $9,10,11$ cut off $\delta^E_2,\delta^E_3,\delta^E_4$. The remaining boundary is $\delta^E_1$. The middle column of Table~\ref{input} gives the word we read off as we trace each $a_i$ through the bands, up to cyclic permutation and inversion. For instance, starting at the circled point on $a_2$ in Figure~\ref{ellchart}, we cross $e_{12}$, return to the first disk along $\bar e_{13}$ and next cross $\bar e_7$. These are the first three letters of the word for $a_2$.

\begin{table}[ht]
\centering
\caption{The curves $a_i$ of \eqref{eqell} on $\Sigma_1^{12}$. The last column gives the two boundary components cut off by each separating curve.}\label{input}
\small\setlength{\tabcolsep}{9pt}
\renewcommand{\arraystretch}{1.04}
\begin{tabular}{@{}cll@{}}
\toprule
Curve & Word & Boundary components\\\midrule
$a_{1}$ & $e_{13} \bar e_{6} e_{4} e_{6} \bar e_{13} \bar e_{7} e_{5} e_{7}$ & $v_4,h_1$\\
$a_{2}$ & $e_{12} \bar e_{13} \bar e_{7} e_{13} \bar e_{12} e_{1} e_{12} \bar e_{13} e_{14} \bar e_{13}$ & \\
$a_{3}$ & $e_{3} \bar e_{12} e_{13} \bar e_{14} e_{7} e_{13}$ & \\
$a_{4}$ & $e_{14} \bar e_{13} e_{12} \bar e_{9} \bar e_{3} \bar e_{6} e_{8} e_{6} e_{3} e_{9} \bar e_{12} e_{13} \bar e_{14} e_{5} e_{7} e_{2} \bar e_{7} \bar e_{5}$ & $v_2,h_4$\\
$a_{5}$ & $e_{3} \bar e_{13} \bar e_{7} e_{5} e_{7} e_{13}$ & $v_3,h_1$\\
$a_{6}$ & $e_{4} e_{6}$ & $v_4,h_2$\\
$a_{7}$ & $\bar e_{13} \bar e_{7} \bar e_{5} e_{14} \bar e_{13} e_{12} \bar e_{9} \bar e_{3} \bar e_{6} \bar e_{8} e_{6} e_{3}$ & \\
$a_{8}$ & $\bar e_{6} e_{8} e_{6} e_{3}$ & $v_3,h_4$\\
$a_{9}$ & $e_{1} e_{12} \bar e_{13} e_{7} e_{13} \bar e_{12}$ & $v_1,h_3$\\
$a_{10}$ & $e_{12} \bar e_{13} \bar e_{7} e_{14} \bar e_{13} e_{12} \bar e_{9} \bar e_{3} \bar e_{6} \bar e_{8} e_{6} \bar e_{4} \bar e_{11} \bar e_{13}$ & \\
$a_{11}$ & $e_{13} \bar e_{6} \bar e_{8} e_{6} \bar e_{4} e_{10} e_{4} e_{8} e_{6} e_{3} e_{9} \bar e_{12} e_{13} \bar e_{14} e_{5} e_{7} e_{2}$ & \\
$a_{12}$ & $e_{5} e_{7}$ & $h_1,h_3$\\
$a_{13}$ & $e_{8} e_{6}$ & $h_4,h_2$\\
$a_{14}$ & $\bar e_{5} e_{14} e_{11} e_{10} e_{4} e_{8} e_{6} e_{3} e_{9} \bar e_{12} e_{13} \bar e_{14} e_{5} e_{7}$ & \\
$a_{15}$ & $e_{7} e_{2}$ & $v_2,h_3$\\
$a_{16}$ & $e_{1} e_{12} \bar e_{13} e_{14} e_{11} e_{10} e_{4} e_{8} \bar e_{13}$ & \\
$a_{17}$ & $e_{12} \bar e_{13} e_{7}$ & \\
$a_{18}$ & $e_{13} e_{11} e_{6} e_{3} e_{9} \bar e_{12} e_{13} \bar e_{14} e_{5} e_{7} e_{2}$ & \\
$a_{19}$ & $\bar e_{7} \bar e_{5} e_{14} e_{11} e_{4} e_{6} e_{3} e_{9} \bar e_{12} e_{13} \bar e_{14} e_{5} e_{7} e_{2}$ & \\
$a_{20}$ & $\bar e_{6} \bar e_{11} \bar e_{13} e_{12} \bar e_{9} \bar e_{3}$ & \\
$a_{21}$ & $e_{6} \bar e_{13} \bar e_{7} e_{13} \bar e_{12} e_{1} e_{12} \bar e_{13} e_{7} e_{13}$ & $v_1,h_2$\\
$a_{22}$ & $\bar e_{14} e_{7} e_{13} \bar e_{6} \bar e_{11}$ & \\
\bottomrule
\end{tabular}
\end{table}

\subsection{The eight planar subsurfaces}\label{diskchecks}
We next verify the eight substitutions in Table~\ref{lifts}. For each row take the base point on $z$ just before the indicated band end. The meridian of $s$ is $e_i$ for $s=v_i$ and $e_{4+i}$ for $s=h_i$. Capping $s$ deletes this letter and its inverse from the words and~\eqref{vertices}.
\begin{center}
\footnotesize\setlength{\tabcolsep}{5pt}
\renewcommand{\arraystretch}{1.22}
\begin{tabular}{@{}ccl@{}}
\toprule
$s$&Band end&Meridians of $q_1,\ldots,q_r$\\\midrule
$v_1$ & $e_{1}$ & $e_{12} \bar e_{13} e_{14} e_{11} e_{10} e_{4} e_{8} \bar e_{13},\quad e_{13} e_{6} \bar e_{13},\quad e_{13} e_{3} e_{9} \bar e_{12} e_{13} \bar e_{14} e_{5} e_{7} e_{2} \bar e_{7},\quad e_{7}$\\
$v_3$ & $\bar e_{9}$ & $\bar e_{3} \bar e_{13} \bar e_{7} e_{5} e_{7} e_{13} e_{3},\quad \bar e_{3} \bar e_{13} \bar e_{7} \bar e_{5} e_{14} \bar e_{13} e_{12} \bar e_{9} \bar e_{3} \bar e_{6} \bar e_{8} e_{6} e_{3},\quad \bar e_{3} \bar e_{6} e_{8} e_{6} e_{3},\quad e_{9} \bar e_{12} e_{13} \bar e_{14} e_{7} e_{13} \bar e_{9}$\\
$h_2$ & $\bar e_{11}$ & $\bar e_{6} \bar e_{8} \bar e_{4} \bar e_{10} \bar e_{11} \bar e_{14} e_{13} \bar e_{12} e_{13},\quad e_{11} e_{4} \bar e_{11},\quad e_{11} \bar e_{4} \bar e_{11} \bar e_{13} e_{12} \bar e_{13} e_{14} e_{11} e_{10} e_{4} \bar e_{11},\quad e_{11} e_{8} \bar e_{11}$\\
$v_4$ & $\bar e_{10}$ & $\bar e_{4} \bar e_{10} \bar e_{11} \bar e_{14} e_{13} \bar e_{12} e_{13} e_{9} \bar e_{12} e_{13} e_{11},\quad \bar e_{11} \bar e_{13} e_{12} \bar e_{9} \bar e_{13} e_{12} \bar e_{13} \bar e_{5} e_{14} e_{11},\quad \bar e_{11} \bar e_{14} e_{5} e_{14} e_{11}$\\
$h_4$ & $e_{8}$ & $e_{9} \bar e_{12} e_{13} \bar e_{14} e_{5} e_{7} e_{13},\quad \bar e_{13} e_{12} \bar e_{13} e_{14} e_{11} e_{10},\quad \bar e_{10} \bar e_{11} \bar e_{14} e_{13} \bar e_{12} e_{2} e_{12} \bar e_{13} e_{14} e_{11} e_{10}$\\
$v_2$ & $e_{2}$ & $e_{7},\quad \bar e_{7} e_{13} e_{9} \bar e_{12} e_{13} \bar e_{14} e_{5} e_{7},\quad \bar e_{7} \bar e_{5} e_{14} \bar e_{13} e_{12} \bar e_{9} \bar e_{13} e_{12} \bar e_{13} e_{14} e_{11} e_{10} e_{9} \bar e_{12} e_{13} \bar e_{14} e_{5} e_{7}$\\
$h_1$ & $e_{5}$ & $e_{7},\quad e_{14} e_{11} e_{10} e_{9} \bar e_{12} e_{13} \bar e_{14},\quad e_{14} \bar e_{13} e_{12} \bar e_{9} \bar e_{10} \bar e_{11} \bar e_{14} e_{12} \bar e_{13} e_{14} e_{11} e_{10} e_{9} \bar e_{12} e_{13} \bar e_{14}$\\
$h_3$ & $e_{7}$ & $e_{12} \bar e_{13},\quad e_{14} e_{11} e_{10} e_{9} \bar e_{12} e_{13} \bar e_{14}$\\
\bottomrule
\end{tabular}
\end{center}
Separate the ends at the base point in the order $\bar q_r,q_r,\ldots,\bar q_1,q_1,\bar s,s$ counterclockwise along the boundary of the polygon. The endpoints of any two arcs are unlinked, and the product of the meridians of $s,q_1,\ldots,q_r$, in this order, reduces to the word representing $z$ based at the chosen point. A regular neighborhood together with a collar of $z$ gives the required planar subsurface.

For instance, the first row gives the word for $\delta^E_1$ and, after the Hurwitz moves,
\[
\begin{aligned}
 b_1&\sim e_{1} e_{12} \bar e_{13} e_{14} e_{11} e_{10} e_{4} e_{8} \bar e_{13}, & b_2&\sim e_{1} e_{13} e_{6} \bar e_{13},\\
 b_3&\sim e_{1} e_{13} e_{3} e_{9} \bar e_{12} e_{13} \bar e_{14} e_{5} e_{7} e_{2} \bar e_{7}, & b_4&\sim e_{1} e_{7}.
\end{aligned}
\]
Here, for any row, we multiply the meridians of $s$ and $q_i$ to get $b_i$. The product of the meridians of $q_1,\ldots,q_r$ gives $\rho$, and in all eight rows these are the words obtained from \eqref{hurwitz} and \eqref{action}.

Now $t_\rho$ fixes every remaining curve up to isotopy. None of these curves is parallel to $s,z$ or $\rho$, so they lie off the pair of pants with these boundaries.

The final Hurwitz moves give
\[
 \mu_0\sim \bar e_{13} e_{12},\quad \mu_1\sim \bar e_{13} e_{12} \bar e_{9},\quad \mu_2\sim \bar e_{13} e_{12} \bar e_{9} \bar e_{11},\quad
 \mu_3\sim \bar e_{13} e_{12} \bar e_{9} \bar e_{10} \bar e_{11},\quad \lambda\sim \bar e_{14} e_{13} \bar e_{10} \bar e_{11}.
\]
The holes between successive meridians are $\delta^{E_0}_2,\delta^{E_0}_4,\delta^{E_0}_3,\delta^{E_0}_1$, in this order, and the longitude passes once through each meridian.

\subsection{From the embeddings to the words}\label{paths}
In Table~\ref{marking}, $\nu_i$ crosses the $i$th annulus from the first boundary in~\eqref{matching} to the second. For their respective loops $u,u'$ the word $u\nu_i u'\bar\nu_i$ freely reduces to the empty word. The remaining eight boundaries give $s_1,\ldots,s_8$ in order, up to cyclic permutation.

\begin{table}[!p]
\centering
\caption{The two embeddings in the basis $x_1,\ldots,x_{25}$. We denote the bands on $E'$ by $e'_i$. Here $\beta_4=\alpha_6$ and the $d_i$ precede the twists about $\gamma$ and $\alpha_7$.}\label{marking}
\footnotesize\setlength{\tabcolsep}{4.2pt}
\renewcommand{\arraystretch}{.85}
\begin{tabular}{@{}cllll@{}}
\toprule
 & \multicolumn{2}{l}{$\eps=0$} & \multicolumn{2}{l@{}}{$\eps=1$}\\
\midrule
$e_{1}$ & \multicolumn{2}{l}{$x_{14} x_{1} \bar x_{18} \bar x_{4} x_{5} \bar x_{6} x_{7} x_{10} \bar x_{11} \bar x_{7} x_{6} \bar x_{5} x_{4} x_{18} \bar x_{1} \bar x_{14}$} & \multicolumn{2}{l@{}}{$x_{3} x_{5} x_{12} \bar x_{16} x_{8} \bar x_{12} \bar x_{5} \bar x_{3}$}\\
$e_{2}$ & \multicolumn{2}{l}{$\bar x_{10} x_{11}$} & \multicolumn{2}{l@{}}{$x_{20} x_{16} \bar x_{20}$}\\
$e_{3}$ & \multicolumn{2}{l}{$\bar x_{14} x_{5} \bar x_{6} x_{14}$} & \multicolumn{2}{l@{}}{$\bar x_{21} \bar x_{15} x_{21}$}\\
$e_{4}$ & \multicolumn{2}{l}{$x_{1} \bar x_{18} \bar x_{1}$} & \multicolumn{2}{l@{}}{$x_{22} \bar x_{17} \bar x_{22}$}\\
$e_{5}$ & \multicolumn{2}{l}{$x_{7} x_{12} \bar x_{7}$} & \multicolumn{2}{l@{}}{$\bar x_{21} \bar x_{18} \bar x_{19} x_{21}$}\\
$e_{6}$ & \multicolumn{2}{l}{$x_{14}$} & \multicolumn{2}{l@{}}{$x_{21}$}\\
$e_{7}$ & \multicolumn{2}{l}{$x_{7}$} & \multicolumn{2}{l@{}}{$\bar x_{21}$}\\
$e_{8}$ & \multicolumn{2}{l}{$x_{2} \bar x_{19} \bar x_{2}$} & \multicolumn{2}{l@{}}{$\bar x_{23}$}\\
$e_{9}$ & \multicolumn{2}{l}{$\bar x_{14} x_{6} \bar x_{5} x_{3} x_{20} \bar x_{3} x_{5} \bar x_{6} x_{14}$} & \multicolumn{2}{l@{}}{$\bar x_{21} x_{15} x_{1} \bar x_{20} x_{19} x_{18} \bar x_{13} x_{21}$}\\
$e_{10}$ & \multicolumn{2}{l}{$x_{1} \bar x_{18} \bar x_{1} x_{2} \bar x_{19} \bar x_{2} x_{21} x_{2} x_{19} \bar x_{2} x_{1} x_{18} \bar x_{1}$} & \multicolumn{2}{l@{}}{$x_{2} x_{20} \bar x_{16} \bar x_{1} x_{23} x_{22} x_{17} \bar x_{22}$}\\
$e_{11}$ & \multicolumn{2}{l}{$x_{1} \bar x_{18} x_{22} x_{18} \bar x_{1}$} & \multicolumn{2}{l@{}}{$\bar x_{21} \bar x_{4} x_{3} x_{21} x_{4} x_{13} x_{5}$}\\
$e_{12}$ & \multicolumn{2}{l}{$x_{14} x_{1} \bar x_{18} \bar x_{4} x_{5} \bar x_{6} x_{14}$} & \multicolumn{2}{l@{}}{$x_{3} x_{21} x_{4} x_{21}$}\\
$e_{13}$ & \multicolumn{2}{l}{$x_{14}$} & \multicolumn{2}{l@{}}{$x_{4} x_{21}$}\\
$e_{14}$ & \multicolumn{2}{l}{$x_{7} x_{12} \bar x_{3} x_{4} x_{18} \bar x_{1}$} & \multicolumn{2}{l@{}}{$\bar x_{21} \bar x_{13} \bar x_{4} \bar x_{21} \bar x_{3} x_{4} x_{21}$}\\
\midrule
$e'_{1}$ & \multicolumn{2}{l}{$\bar x_{13} \bar x_{12} x_{13} x_{18} \bar x_{9} \bar x_{7} x_{8} \bar x_{14} x_{15} x_{17} \bar x_{16}$} & \multicolumn{2}{l@{}}{$x_{8} \bar x_{9} \bar x_{19} \bar x_{18} x_{10} \bar x_{11} x_{23} x_{11} \bar x_{10} x_{18} x_{19} x_{9} \bar x_{8}$}\\
 & \multicolumn{2}{l}{$\qquad \bar x_{15} x_{14} \bar x_{8} x_{7} x_{9} \bar x_{18} \bar x_{13} x_{12} x_{13}$} & \multicolumn{2}{l@{}}{}\\
$e'_{2}$ & \multicolumn{2}{l}{$x_{16} \bar x_{17}$} & \multicolumn{2}{l@{}}{$x_{8} \bar x_{9} x_{18} x_{19} x_{9} \bar x_{8}$}\\
$e'_{3}$ & \multicolumn{2}{l}{$\bar x_{13} x_{12} x_{13} \bar x_{5} x_{6} \bar x_{13} \bar x_{12} x_{13}$} & \multicolumn{2}{l@{}}{$x_{16} x_{23} x_{17} x_{11} x_{24} x_{25} \bar x_{24} \bar x_{11} \bar x_{17} \bar x_{23} \bar x_{16}$}\\
$e'_{4}$ & \multicolumn{2}{l}{$x_{18}$} & \multicolumn{2}{l@{}}{$\bar x_{25}$}\\
$e'_{5}$ & \multicolumn{2}{l}{$\bar x_{8} \bar x_{7} x_{8} \bar x_{14} \bar x_{8} x_{7} x_{8}$} & \multicolumn{2}{l@{}}{$x_{16} x_{23} x_{17} \bar x_{23} \bar x_{8} x_{16} x_{23} \bar x_{17} \bar x_{23} \bar x_{16}$}\\
$e'_{6}$ & \multicolumn{2}{l}{$\bar x_{13} \bar x_{12} x_{13}$} & \multicolumn{2}{l@{}}{$\bar x_{16}$}\\
$e'_{7}$ & \multicolumn{2}{l}{$\bar x_{8} \bar x_{7} x_{8}$} & \multicolumn{2}{l@{}}{$x_{16} x_{23} x_{17} \bar x_{23} \bar x_{16}$}\\
$e'_{8}$ & \multicolumn{2}{l}{$x_{19}$} & \multicolumn{2}{l@{}}{$x_{23} x_{17} x_{11} x_{24} x_{14} x_{15} \bar x_{14} \bar x_{24} \bar x_{11} \bar x_{17} \bar x_{23}$}\\
$e'_{9}$ & \multicolumn{2}{l}{$\bar x_{13} x_{12} x_{13} x_{23} \bar x_{13} \bar x_{12} x_{13}$} & \multicolumn{2}{l@{}}{$x_{16} x_{23} x_{17} x_{11} x_{24} \bar x_{25} x_{14} x_{6} x_{9} \bar x_{11} \bar x_{17} \bar x_{23} \bar x_{16}$}\\
$e'_{10}$ & \multicolumn{2}{l}{$x_{18} x_{19} x_{24} \bar x_{19} \bar x_{18}$} & \multicolumn{2}{l@{}}{$x_{7} \bar x_{15} \bar x_{14} \bar x_{24} \bar x_{11} \bar x_{17} \bar x_{23} x_{25}$}\\
$e'_{11}$ & \multicolumn{2}{l}{$x_{18} x_{25} \bar x_{18}$} & \multicolumn{2}{l@{}}{$x_{8} \bar x_{9} \bar x_{19} \bar x_{18}$}\\
$e'_{12}$ & \multicolumn{2}{l}{$\bar x_{13} \bar x_{12} x_{13} x_{18} \bar x_{9} x_{8} \bar x_{13} \bar x_{12} x_{13}$} & \multicolumn{2}{l@{}}{$x_{8} \bar x_{9} \bar x_{19} \bar x_{18} x_{10} \bar x_{11} \bar x_{17} \bar x_{23} \bar x_{16}$}\\
$e'_{13}$ & \multicolumn{2}{l}{$\bar x_{13} \bar x_{12} x_{13}$} & \multicolumn{2}{l@{}}{$1$}\\
$e'_{14}$ & \multicolumn{2}{l}{$\bar x_{8} \bar x_{7} x_{8} \bar x_{14} x_{16} \bar x_{8} x_{9} \bar x_{18}$} & \multicolumn{2}{l@{}}{$x_{16} x_{23} x_{17} \bar x_{23} \bar x_{10} x_{18} x_{19} x_{9} \bar x_{8}$}\\
\midrule
$i$ & $\nu_i$ & $\alpha_i$ & $\nu_i$ & $\alpha_i$\\
$1$ & $x_{14} x_{1} \bar x_{18} \bar x_{4} x_{5} \bar x_{6} x_{7} x_{10}$ & $\bar x_{11} x_{10}$ & $x_{21}$ & $x_{21}$\\
$2$ & $\bar x_{13} \bar x_{12} x_{13} x_{18} \bar x_{9} \bar x_{7} x_{8} \bar x_{14} x_{15} x_{17} \bar x_{16}$ & $x_{17} \bar x_{16}$ & $x_{16} x_{23} x_{17} x_{11} x_{24}$ & $x_{25}$\\
$3$ & $\bar x_{14} x_{6} \bar x_{13} \bar x_{12} x_{13}$ & $\bar x_{6} x_{5}$ & $x_{11} \bar x_{10} x_{18} x_{19} x_{9} \bar x_{8}$ & $\bar x_{23}$\\
$4$ & $x_{1} \bar x_{18}$ & $\bar x_{18}$ & $\bar x_{21} \bar x_{18} x_{9} \bar x_{8}$ & $\bar x_{18} \bar x_{19}$\\
$5$ & $x_{7} x_{13}$ & $x_{12}$ & $\bar x_{21} \bar x_{15} \bar x_{14} \bar x_{24} \bar x_{11} \bar x_{17} \bar x_{23}$ & $\bar x_{15}$\\
$6$ & $\bar x_{8} x_{7} x_{8}$ & $\bar x_{14}$ & $x_{22} \bar x_{17} \bar x_{17} \bar x_{23} \bar x_{16}$ & $\bar x_{17}$\\
$7$ & $x_{8}$ & $x_{7}$ & $x_{3} x_{5} x_{12} x_{23} \bar x_{17} \bar x_{23} \bar x_{16}$ & $\bar x_{16} x_{8}$\\
$8$ & $x_{2} \bar x_{19}$ & $\bar x_{19}$ & $x_{20}$ & $x_{16}$\\
\midrule
$\eta_1$ & \multicolumn{2}{l}{$\bar x_{3} x_{4} x_{22} x_{18} \bar x_{1} x_{3} x_{20} \bar x_{10} x_{11}$} & \multicolumn{2}{l@{}}{--}\\
$\eta_2$ & \multicolumn{2}{l}{$\bar x_{3} x_{5} \bar x_{6} x_{12}$} & \multicolumn{2}{l@{}}{--}\\
$\eta_3$ & \multicolumn{2}{l}{$x_{16} \bar x_{8} x_{9} x_{25} \bar x_{14} \bar x_{18} x_{14} \bar x_{5} x_{6} x_{23} \bar x_{17}$} & \multicolumn{2}{l@{}}{$\bar x_{9} \bar x_{19} \bar x_{18} x_{10}$}\\
$\eta_4$ & \multicolumn{2}{l}{$\bar x_{14} x_{16}$} & \multicolumn{2}{l@{}}{$\bar x_{11} \bar x_{17} \bar x_{23}$}\\
\addlinespace[2pt]
$\delta'_1$ & \multicolumn{2}{l}{$x_{7} x_{10} \bar x_{11} x_{12} \bar x_{10} x_{11}$} & \multicolumn{2}{l@{}}{$\bar x_{4} \bar x_{21} x_{5} x_{12} \bar x_{16} x_{8} \bar x_{12} x_{21} \bar x_{5} \bar x_{13}$}\\
$\delta'_2$ & \multicolumn{2}{l}{$\bar x_{8} \bar x_{7} x_{8} \bar x_{14} x_{15} x_{17} \bar x_{16} \bar x_{15} x_{16} \bar x_{17}$} & \multicolumn{2}{l@{}}{$x_{10} \bar x_{23} \bar x_{11} x_{17} x_{11} x_{23} \bar x_{10} x_{16} \bar x_{25} x_{24} x_{25} \bar x_{24} \bar x_{8}$}\\
$\delta'_3$ & \multicolumn{2}{l}{$x_{19} \bar x_{13} \bar x_{12} x_{13}$} & \multicolumn{2}{l@{}}{$x_{19} x_{18} x_{4} x_{22} \bar x_{17} \bar x_{22} x_{1} x_{7} x_{13} x_{4} \bar x_{7} \bar x_{20}$}\\
$\delta'_4$ & \multicolumn{2}{l}{$x_{2} \bar x_{19} \bar x_{2} x_{14}$} & \multicolumn{2}{l@{}}{$\bar x_{18} \bar x_{19} x_{20} \bar x_{1} \bar x_{4}$}\\
$\beta_1$ & \multicolumn{2}{l}{$x_{10} \bar x_{11} x_{12} \bar x_{10} x_{11}$} & \multicolumn{2}{l@{}}{$\bar x_{4} \bar x_{21} x_{5} x_{21} \bar x_{5} \bar x_{13}$}\\
$\beta_2$ & \multicolumn{2}{l}{$x_{8} \bar x_{14} x_{15} x_{17} \bar x_{16} \bar x_{15} x_{16} \bar x_{17} \bar x_{8}$} & \multicolumn{2}{l@{}}{$\bar x_{16} x_{10} \bar x_{23} \bar x_{11} x_{17} x_{11} x_{23} \bar x_{10} x_{16} \bar x_{25} x_{24} x_{25} \bar x_{24}$}\\
$\beta_3$ & \multicolumn{2}{l}{$\bar x_{13} \bar x_{12} x_{13}$} & \multicolumn{2}{l@{}}{$x_{13} x_{4}$}\\
$\widehat{\alpha}_8$ & \multicolumn{2}{l}{$\bar x_{19}$} & \multicolumn{2}{l@{}}{$x_{19} x_{18} x_{4} x_{22} \bar x_{17} \bar x_{22} x_{1} \bar x_{20}$}\\
$\gamma$ & \multicolumn{2}{l}{$x_{10}$} & \multicolumn{2}{l@{}}{$x_{5}$}\\
$\ell_3,\ell_2,\ell_1$ & \multicolumn{2}{l}{$x_{11},\enspace x_{10} \bar x_{12},\enspace \bar x_{11} x_{12}$} & \multicolumn{2}{l@{}}{$x_{5} \bar x_{21},\enspace x_{4} x_{13} x_{5},\enspace x_{21} \bar x_{5} \bar x_{13} \bar x_{4}$}\\
$r_1,r_2,r_3$ & \multicolumn{2}{l}{$\bar x_{14} x_{15},\enspace \bar x_{15} x_{14} x_{16} \bar x_{17},\enspace \bar x_{15}$} & \multicolumn{2}{l@{}}{$\bar x_{16} x_{10} \bar x_{23} \bar x_{11} x_{17} x_{11} x_{23} \bar x_{10} x_{16} \bar x_{25} x_{24},$}\\
 & \multicolumn{2}{l}{} & \multicolumn{2}{l@{}}{$\bar x_{24} x_{25} \bar x_{16} x_{10} \bar x_{23} \bar x_{11} \bar x_{17} x_{11} x_{23} \bar x_{10} x_{16} \bar x_{25},\enspace x_{25} \bar x_{24}$}\\
\addlinespace[2pt]
$d_1$ & \multicolumn{2}{l}{$x_{10} x_{13} x_{19} \bar x_{2} x_{15} \bar x_{8}$} & \multicolumn{2}{l@{}}{$\bar x_{13} \bar x_{7} \bar x_{20} x_{19} x_{18} x_{4} x_{22} \bar x_{17} x_{11} x_{23} \bar x_{10} x_{16} \bar x_{25} x_{24} \bar x_{12}$}\\
$d_2$ & \multicolumn{2}{l}{$x_{10} \bar x_{12} x_{11} x_{13} x_{19} \bar x_{2} x_{15} \bar x_{14} x_{15} \bar x_{8}$} & \multicolumn{2}{l@{}}{$x_{4} x_{13} x_{5} \bar x_{21} \bar x_{13} \bar x_{7} \bar x_{20} x_{19} x_{18} x_{4} x_{22} \bar x_{17} x_{11} x_{23} \bar x_{10} x_{16}$}\\
 & \multicolumn{2}{l}{} & \multicolumn{2}{l@{}}{$\qquad \bar x_{25} x_{24} \bar x_{16} x_{10} \bar x_{23} \bar x_{11} x_{17} x_{11} x_{23} \bar x_{10} x_{16} \bar x_{25} x_{24} \bar x_{12}$}\\
$d_3$ & \multicolumn{2}{l}{$x_{11} x_{13} x_{19} \bar x_{2} x_{15} x_{16} \bar x_{17} \bar x_{8}$} & \multicolumn{2}{l@{}}{$\bar x_{21} \bar x_{13} \bar x_{7} \bar x_{20} x_{19} x_{18} x_{4} x_{22} \bar x_{17} x_{11} x_{23} \bar x_{10} x_{16} \bar x_{25} x_{24} \bar x_{25} \bar x_{12}$}\\
$d_4$ & \multicolumn{2}{l}{$x_{13} x_{19} \bar x_{2} x_{16} \bar x_{17} \bar x_{8}$} & \multicolumn{2}{l@{}}{$\bar x_{13} \bar x_{7} \bar x_{20} x_{19} x_{18} x_{4} x_{22} \bar x_{17} x_{11} x_{23} \bar x_{10} x_{16} \bar x_{25} \bar x_{12} \bar x_{5}$}\\
\addlinespace[2pt]
$\xi_0$ & \multicolumn{2}{l}{--} & \multicolumn{2}{l@{}}{$x_{7} x_{13} x_{4} \bar x_{7} \bar x_{16}$}\\
$\xi_1$ & \multicolumn{2}{l}{--} & \multicolumn{2}{l@{}}{$x_{13} x_{4} \bar x_{7} \bar x_{1} x_{22} x_{17} \bar x_{22} \bar x_{4} \bar x_{18} \bar x_{19} x_{20} \bar x_{16} x_{7}$}\\
$\xi_2$ & \multicolumn{2}{l}{--} & \multicolumn{2}{l@{}}{$x_{13} x_{4} \bar x_{7} x_{16} x_{7} \bar x_{15}$}\\
\bottomrule
\end{tabular}
\end{table}

\begin{table}[!p]
\centering
\caption{The even gluing. The words $w_i$ of $c_i^0$ are grouped according to the factors in \eqref{new}, followed by the eight peripheral words $s_j$.}\label{evenwords}
\small\setlength{\tabcolsep}{6pt}
\renewcommand{\arraystretch}{.92}
\begin{tabular}{@{}cr@{$\,=\, $}l@{}}
\toprule
$P_0$ & $w_{1}$ & $x_{10} x_{13} x_{19} \bar x_{2} x_{15} \bar x_{8} \bar x_{7} \bar x_{7} x_{10}$\\
 & $w_{2}$ & $x_{10} x_{13} \bar x_{2} x_{15} \bar x_{8} \bar x_{7} x_{10}$\\
 & $w_{3}$ & $\bar x_{8} x_{10} x_{10} \bar x_{12} x_{11} x_{10} x_{13} x_{19} \bar x_{2} x_{15} \bar x_{14} x_{15}$\\
 & $w_{4}$ & $\bar x_{8} x_{7} x_{10} x_{10} \bar x_{12} x_{11} x_{10} x_{13} \bar x_{2} x_{15} \bar x_{14} x_{15}$\\
 & $w_{5}$ & $\bar x_{8} x_{10} x_{11} x_{10} x_{13} x_{19} \bar x_{2} x_{15} x_{16} \bar x_{17}$\\
 & $w_{6}$ & $\bar x_{8} x_{7} x_{10} x_{11} x_{10} x_{13} \bar x_{2} x_{15} x_{16} \bar x_{17}$\\
 & $w_{7}$ & $\bar x_{8} x_{10} x_{13} x_{19} \bar x_{2} x_{16} \bar x_{17}$\\
 & $w_{8}$ & $\bar x_{8} x_{7} x_{10} x_{13} \bar x_{2} x_{16} \bar x_{17}$\\
\addlinespace[2pt]
$M_*$ & $w_{9}$ & $x_{21} x_{3} x_{20} \bar x_{10} x_{11} x_{14}$\\
 & $w_{10}$ & $\bar x_{3} x_{4} x_{22} \bar x_{1} x_{2} \bar x_{19} \bar x_{2} x_{21} x_{3} x_{20} \bar x_{10} x_{11} x_{7} \bar x_{11} x_{10}$\\
 & $w_{11}$ & $x_{1} \bar x_{18} \bar x_{4} x_{5} \bar x_{6} x_{7} x_{10} \bar x_{11} x_{12} \bar x_{3} x_{4} x_{22} \bar x_{1} x_{2} \bar x_{19} \bar x_{2} x_{21}$\\
 & $w_{12}$ & $x_{1} \bar x_{18} \bar x_{4} x_{5} \bar x_{6} x_{7} x_{14}$\\
 & $w_{13}$ & $x_{1} \bar x_{18} x_{22} x_{18} \bar x_{1} x_{3} x_{20} \bar x_{10} x_{11} x_{14}$\\
\addlinespace[2pt]
$M'_*$ & $w_{14}$ & $x_{24} \bar x_{5} x_{6} x_{23} \bar x_{17} \bar x_{13} \bar x_{12} x_{13}$\\
 & $w_{15}$ & $x_{17} \bar x_{8} x_{9} x_{25} x_{19} x_{24} \bar x_{5} x_{6} x_{23} \bar x_{17} \bar x_{8} \bar x_{7} x_{8}$\\
 & $w_{16}$ & $\bar x_{7} x_{8} \bar x_{14} x_{15} x_{17} \bar x_{16} \bar x_{15} x_{16} \bar x_{8} x_{9} x_{25} x_{19} x_{24} x_{18} \bar x_{9}$\\
 & $w_{17}$ & $\bar x_{7} x_{8} \bar x_{13} \bar x_{12} x_{13} x_{18} \bar x_{9}$\\
 & $w_{18}$ & $x_{25} \bar x_{18} \bar x_{5} x_{6} x_{23} \bar x_{17} \bar x_{13} \bar x_{12} x_{13} x_{18}$\\
\addlinespace[2pt]
$P_1$ & $w_{19}$ & $x_{14} \bar x_{22} \bar x_{4} x_{3} \bar x_{10}$\\
 & $w_{20}$ & $\bar x_{1} x_{3} x_{20} \bar x_{10}$\\
 & $w_{21}$ & $\bar x_{14} \bar x_{18} \bar x_{22} \bar x_{4} x_{3} \bar x_{11}$\\
 & $w_{22}$ & $\bar x_{14} \bar x_{14} \bar x_{18} \bar x_{1} x_{3} x_{20} \bar x_{11}$\\
\addlinespace[2pt]
$t_{a_{22}}$ & $w_{23}$ & $\bar x_{4} x_{3} \bar x_{12} x_{1} \bar x_{18} \bar x_{22}$\\
\addlinespace[2pt]
$P_3$ & $w_{24}$ & $x_{14} \bar x_{18} \bar x_{13} \bar x_{12} \bar x_{12} \bar x_{12} x_{1} \bar x_{18} x_{14} \bar x_{25} \bar x_{9} x_{8} \bar x_{17} \bar x_{15} x_{18}$\\
 & $w_{25}$ & $x_{14} \bar x_{18} \bar x_{13} \bar x_{12} \bar x_{12} x_{1} \bar x_{18} x_{14} \bar x_{5} x_{6} x_{23} \bar x_{17} \bar x_{15} x_{18}$\\
 & $w_{26}$ & $x_{14} \bar x_{18} \bar x_{13} \bar x_{12} x_{1} x_{14} \bar x_{25} \bar x_{9} x_{8} \bar x_{16} \bar x_{15} x_{18}$\\
 & $w_{27}$ & $x_{14} \bar x_{18} \bar x_{13} x_{1} x_{14} \bar x_{5} x_{6} x_{23} \bar x_{16} \bar x_{15} x_{18}$\\
\addlinespace[2pt]
$t_{a'_{22}}$ & $w_{28}$ & $\bar x_{9} x_{8} \bar x_{16} x_{18} x_{14} \bar x_{25}$\\
\addlinespace[2pt]
$P_2$ & $w_{29}$ & $\bar x_{20} \bar x_{3} x_{2} \bar x_{19} \bar x_{6} x_{10}$\\
 & $w_{30}$ & $\bar x_{20} \bar x_{3} x_{2} \bar x_{6} x_{3} \bar x_{12} x_{11}$\\
 & $w_{31}$ & $\bar x_{20} \bar x_{3} x_{2} x_{19} \bar x_{6} x_{5} \bar x_{6} x_{11}$\\
 & $w_{32}$ & $\bar x_{20} \bar x_{3} x_{2} x_{19} x_{19} \bar x_{6} x_{5} \bar x_{6} x_{3} \bar x_{12} x_{11} \bar x_{10} x_{11}$\\
\addlinespace[2pt]
$P_5$ & $w_{33}$ & $x_{13} x_{18} \bar x_{1} x_{19} \bar x_{5}$\\
 & $w_{34}$ & $\bar x_{12} x_{13} x_{18} \bar x_{1} \bar x_{14} x_{19} \bar x_{5}$\\
 & $w_{35}$ & $\bar x_{6} \bar x_{12} x_{13} \bar x_{1} \bar x_{14} x_{19}$\\
 & $w_{36}$ & $\bar x_{6} \bar x_{12} \bar x_{12} x_{13} \bar x_{1} \bar x_{14} \bar x_{14} x_{19}$\\
\addlinespace[2pt]
$t_{a_7}$ & $w_{37}$ & $x_{5} \bar x_{6} \bar x_{20} \bar x_{3} x_{2} x_{19} \bar x_{2}$\\
\addlinespace[2pt]
$P_4$ & $w_{38}$ & $\bar x_{23} x_{19} x_{19} \bar x_{2} x_{5} \bar x_{6} x_{5} \bar x_{19} x_{15} x_{17}$\\
 & $w_{39}$ & $x_{16} \bar x_{23} x_{19} \bar x_{2} x_{5} \bar x_{19} x_{14} \bar x_{16} x_{15}$\\
 & $w_{40}$ & $x_{16} \bar x_{23} \bar x_{2} x_{5} \bar x_{19} x_{15}$\\
 & $w_{41}$ & $x_{16} \bar x_{23} \bar x_{19} \bar x_{2} x_{6} \bar x_{19} x_{14} \bar x_{16} x_{15} x_{16} \bar x_{17}$\\
\addlinespace[2pt]
$t_{a'_7}$ & $w_{42}$ & $\bar x_{19} x_{16} \bar x_{23}$\\
\addlinespace[2pt]
$Z_0$ & $w_{43}$ & $\bar x_{4} x_{5} \bar x_{6} x_{12} \bar x_{20} \bar x_{3} x_{2} x_{19} \bar x_{2} x_{14} x_{1} \bar x_{22}$\\
 & $w_{44}$ & $\bar x_{14} x_{16} \bar x_{23} \bar x_{6} x_{5} \bar x_{19} \bar x_{13} \bar x_{12} x_{13} \bar x_{25} \bar x_{9} x_{8}$\\
\midrule
 & $s_{1}$ & $x_{6} x_{23} \bar x_{17} \bar x_{13} \bar x_{12} x_{13} x_{18} \bar x_{9} \bar x_{7} x_{8} \bar x_{14} x_{15} x_{17} \bar x_{16} \bar x_{15} x_{16} \bar x_{8} x_{9} x_{25} x_{19} x_{24} \bar x_{5}$\\
 & $s_{2}$ & $x_{1} \bar x_{18} \bar x_{4} x_{5} \bar x_{6} x_{7} x_{10} \bar x_{11} x_{12} \bar x_{3} x_{4} x_{22} \bar x_{1} x_{2} \bar x_{19} \bar x_{2} x_{21} x_{3} x_{20} \bar x_{10} x_{11} x_{14}$\\
 & $s_{3}$ & $\bar x_{20}$\\
 & $s_{4}$ & $\bar x_{21}$\\
 & $s_{5}$ & $\bar x_{22}$\\
 & $s_{6}$ & $\bar x_{23}$\\
 & $s_{7}$ & $\bar x_{24}$\\
 & $s_{8}$ & $\bar x_{25}$\\

\bottomrule
\end{tabular}
\end{table}

\begin{table}[!p]
\centering
\caption{The odd gluing. The words $w_i$ of $c_i^1$ are grouped according to the factors in \eqref{new}, followed by the eight peripheral words $s_j$.}\label{oddwords}
\small\setlength{\tabcolsep}{6pt}
\renewcommand{\arraystretch}{.92}
\begin{tabular}{@{}cr@{$\,=\, $}l@{}}
\toprule
$P_0$ & $w_{1}$ & $x_{5} \bar x_{13} \bar x_{7} \bar x_{20} x_{19} x_{18} x_{4} x_{22} \bar x_{17} x_{11} x_{23} \bar x_{10} x_{16} \bar x_{25} x_{24} \bar x_{8} x_{16} \bar x_{12}$\\
 & $w_{2}$ & $x_{5} \bar x_{13} \bar x_{7} \bar x_{1} x_{22} x_{11} x_{23} \bar x_{10} x_{16} \bar x_{25} x_{24} \bar x_{12}$\\
 & $w_{3}$ & $x_{5} x_{4} x_{13} x_{5} \bar x_{21} x_{5} \bar x_{13} \bar x_{7} \bar x_{20} x_{19} x_{18} x_{4} x_{22} \bar x_{17} x_{11} x_{23}$\\
\multicolumn{2}{c}{} & $\qquad \bar x_{10} x_{16} \bar x_{25} x_{24} \bar x_{16} x_{10} \bar x_{23} \bar x_{11} x_{17} x_{11} x_{23} \bar x_{10} x_{16} \bar x_{25} x_{24} \bar x_{12}$\\
 & $w_{4}$ & $x_{5} x_{4} x_{13} x_{5} \bar x_{21} x_{5} \bar x_{13} \bar x_{7} \bar x_{1} x_{22} x_{11} x_{23} \bar x_{10} x_{16} \bar x_{25}$\\
\multicolumn{2}{c}{} & $\qquad x_{24} \bar x_{16} x_{10} \bar x_{23} \bar x_{11} x_{17} x_{11} x_{23} \bar x_{10} x_{16} \bar x_{25} x_{24} \bar x_{16} x_{8} \bar x_{12}$\\
 & $w_{5}$ & $x_{5} \bar x_{21} x_{5} \bar x_{13} \bar x_{7} \bar x_{20} x_{19} x_{18} x_{4} x_{22} \bar x_{17} x_{11} x_{23} \bar x_{10} x_{16} \bar x_{25} x_{24} \bar x_{25} \bar x_{12}$\\
 & $w_{6}$ & $x_{5} \bar x_{21} x_{5} \bar x_{13} \bar x_{7} \bar x_{1} x_{22} x_{11} x_{23} \bar x_{10} x_{16} \bar x_{25} x_{24} \bar x_{25} \bar x_{16} x_{8} \bar x_{12}$\\
 & $w_{7}$ & $\bar x_{13} \bar x_{7} \bar x_{20} x_{19} x_{18} x_{4} x_{22} \bar x_{17} x_{11} x_{23} \bar x_{10} x_{16} \bar x_{25} \bar x_{12}$\\
 & $w_{8}$ & $\bar x_{13} \bar x_{7} \bar x_{1} x_{22} x_{11} x_{23} \bar x_{10} x_{16} \bar x_{25} \bar x_{16} x_{8} \bar x_{12}$\\
 & $w_{9}$ & $x_{13} x_{4} \bar x_{7} \bar x_{1} x_{22} x_{17} \bar x_{22} \bar x_{4} \bar x_{18} \bar x_{19} x_{20} \bar x_{16} x_{7}$\\
 & $w_{10}$ & $x_{13} x_{4} \bar x_{7} x_{16} x_{7} \bar x_{15}$\\
\addlinespace[2pt]
$P_5$ & $w_{11}$ & $\bar x_{4} \bar x_{18} \bar x_{6} x_{15} x_{17} \bar x_{22}$\\
 & $w_{12}$ & $\bar x_{4} \bar x_{18} \bar x_{6} \bar x_{22}$\\
 & $w_{13}$ & $\bar x_{4} x_{19} \bar x_{6} x_{23} \bar x_{22}$\\
 & $w_{14}$ & $\bar x_{4} x_{19} \bar x_{6} \bar x_{15} x_{23} \bar x_{17} \bar x_{22}$\\
\addlinespace[2pt]
$P_4$ & $w_{15}$ & $\bar x_{1} \bar x_{15} x_{11} x_{24}$\\
 & $w_{16}$ & $\bar x_{1} \bar x_{15} x_{23} \bar x_{17} \bar x_{23} x_{24} \bar x_{25} x_{16}$\\
 & $w_{17}$ & $\bar x_{1} \bar x_{15} x_{23} x_{11} x_{24} \bar x_{25} x_{16} x_{16}$\\
 & $w_{18}$ & $\bar x_{1} \bar x_{15} x_{23} x_{23} \bar x_{17} \bar x_{23} x_{24} \bar x_{25} \bar x_{25} x_{16} x_{16} x_{16}$\\
\addlinespace[2pt]
$Z_1$ & $w_{19}$ & $x_{25} \bar x_{24} \bar x_{11} \bar x_{17} \bar x_{23} \bar x_{16} x_{8} \bar x_{9} \bar x_{6} \bar x_{15} \bar x_{14}$\\
 & $w_{20}$ & $x_{25} x_{10} \bar x_{11} \bar x_{17} \bar x_{23} \bar x_{9} \bar x_{6} \bar x_{15} \bar x_{14} \bar x_{24} \bar x_{11} \bar x_{17} \bar x_{23} \bar x_{16}$\\
 & $w_{21}$ & $x_{18} x_{19} x_{9} \bar x_{8} x_{16} x_{23} x_{17} x_{11} x_{24} \bar x_{25} x_{14} \bar x_{15} \bar x_{14} x_{25} \bar x_{24} \bar x_{11} \bar x_{17} \bar x_{23} \bar x_{16} x_{25} x_{7} x_{6}$\\
 & $w_{22}$ & $x_{7} x_{6} x_{9} \bar x_{8} x_{16} x_{23} x_{17} \bar x_{23} \bar x_{16} x_{8} \bar x_{10}$\\
\addlinespace[2pt]
$P_1$ & $w_{23}$ & $x_{17} \bar x_{22} \bar x_{18} x_{9} \bar x_{8} x_{16} x_{23} x_{17}$\\
 & $w_{24}$ & $\bar x_{21} x_{19} x_{9} \bar x_{8} x_{16} x_{23} x_{17} \bar x_{22}$\\
 & $w_{25}$ & $\bar x_{21} \bar x_{21} x_{19} x_{18} x_{19} x_{9} \bar x_{8} x_{16} x_{23} \bar x_{22}$\\
\addlinespace[2pt]
$P_2$ & $w_{26}$ & $x_{16} x_{23} x_{23} x_{21} x_{20}$\\
 & $w_{27}$ & $x_{20} x_{23}$\\
 & $w_{28}$ & $\bar x_{21} x_{20} \bar x_{16}$\\
\addlinespace[2pt]
$P_3$ & $w_{29}$ & $x_{23} \bar x_{21} \bar x_{4} \bar x_{21} \bar x_{18} \bar x_{19} \bar x_{18} x_{14} x_{15} x_{21}$\\
 & $w_{30}$ & $x_{23} \bar x_{21} \bar x_{4} \bar x_{21} \bar x_{18} x_{10} \bar x_{9} \bar x_{19} \bar x_{18} x_{25} x_{14} x_{21}$\\
 & $w_{31}$ & $x_{23} \bar x_{21} \bar x_{4} \bar x_{21} \bar x_{18} x_{25} x_{14} \bar x_{15} x_{21}$\\
 & $w_{32}$ & $x_{23} \bar x_{21} \bar x_{4} \bar x_{21} x_{19} x_{10} \bar x_{9} \bar x_{19} \bar x_{18} x_{25} x_{25} x_{14} \bar x_{15} \bar x_{15} x_{21}$\\
\addlinespace[2pt]
$N$ & $w_{33}$ & $x_{23} \bar x_{21} \bar x_{4} \bar x_{21} x_{20} x_{16} \bar x_{20} x_{21} x_{20} \bar x_{16} \bar x_{1} \bar x_{15} x_{21}$\\
 & $w_{34}$ & $\bar x_{4} \bar x_{21} \bar x_{18} \bar x_{19} x_{20} x_{16} \bar x_{20} x_{21} x_{20} \bar x_{16} \bar x_{1} x_{21} x_{23} x_{22} x_{17} \bar x_{22} \bar x_{5} \bar x_{13}$\\
 & $w_{35}$ & $x_{4} x_{21} x_{23} x_{22} x_{17} \bar x_{22} x_{2}$\\
 & $w_{36}$ & $x_{19} x_{18} x_{5} x_{2} \bar x_{21} x_{20} \bar x_{16} \bar x_{20}$\\
 & $w_{37}$ & $x_{5} x_{12} \bar x_{16} x_{8} \bar x_{12} x_{2} x_{20} \bar x_{16} \bar x_{1} \bar x_{21} \bar x_{4} x_{3}$\\
 & $w_{38}$ & $x_{3}$\\
 & $w_{39}$ & $\bar x_{20} x_{3} x_{21} x_{4} x_{13} x_{5} x_{1} x_{16}$\\
 & $w_{40}$ & $\bar x_{5} x_{4}$\\
\addlinespace[2pt]
$N'_*$ & $w_{41}$ & $x_{9} \bar x_{11} \bar x_{10} x_{7} \bar x_{14} \bar x_{24} \bar x_{11} \bar x_{17} \bar x_{23} x_{8} \bar x_{10} \bar x_{25}$\\
 & $w_{42}$ & $x_{9} \bar x_{11} \bar x_{16} \bar x_{23} x_{8} \bar x_{10} \bar x_{25}$\\
 & $w_{43}$ & $x_{17} x_{11} x_{24} x_{14} x_{6} x_{23}$\\
 & $w_{44}$ & $x_{10}$\\
\midrule
 & $s_{1}$ & $\bar x_{10} x_{7} x_{6} x_{10} \bar x_{11}$\\
 & $s_{2}$ & $x_{12} \bar x_{16} x_{8} \bar x_{12} x_{2} x_{3} x_{5}$\\
 & $s_{3}$ & $\bar x_{1} \bar x_{15} x_{13} \bar x_{18} \bar x_{19} x_{20}$\\
 & $s_{4}$ & $x_{22} \bar x_{17} \bar x_{22} \bar x_{23} x_{1} x_{16} \bar x_{20} \bar x_{2}$\\
 & $s_{5}$ & $\bar x_{5} \bar x_{13} \bar x_{4} \bar x_{21} \bar x_{3} x_{4} x_{21}$\\
 & $s_{6}$ & $\bar x_{9} \bar x_{6} \bar x_{14} x_{25} \bar x_{24}$\\
 & $s_{7}$ & $x_{17} x_{11} x_{24} x_{14} x_{15} \bar x_{7} \bar x_{25} x_{23}$\\
 & $s_{8}$ & $\bar x_{8} x_{18} x_{19} x_{9}$\\

\bottomrule
\end{tabular}
\end{table}

The map on the two spines thus extends over the annuli. Since it preserves the oriented boundary classes it has degree one. Lifting to the cover corresponding to the image on fundamental groups shows that this image has index one. The groups are free of the same finite rank, hence the induced epimorphism is an isomorphism. The Dehn--Nielsen--Baer theorem gives the desired marking. For the involution $\iota$ of Section~\ref{longitudes} interchange $e_i$ and $e'_i$, interchange $\nu_1,\nu_2$, reverse $\nu_3,\nu_4,\nu_7,\nu_8$ and interchange $\nu_5,\nu_6$ with reversal.

Let us trace $a_{17}$, which was unchanged in Section~\ref{global}. Substitute for the letters of $e_{12}\bar e_{13}e_7$ using Table~\ref{marking}. We get
\[
\begin{aligned}
 c_{12}^0 &\sim (x_{14} x_{1} \bar x_{18} \bar x_{4} x_{5} \bar x_{6} x_{14})\, \bar x_{14}\, x_{7}
                    \ \sim\ x_{1} \bar x_{18} \bar x_{4} x_{5} \bar x_{6} x_{7} x_{14},\\
 c_{38}^1 &\sim (x_{3} x_{21} x_{4} x_{21})\, (\bar x_{21} \bar x_{4})\, \bar x_{21}
                    \ \sim\ x_{3},
\end{aligned}
\]
after free reduction and cyclic permutation.

We next trace the arcs used in Section~\ref{longitudes}. First contract $e_{13},e'_{13}$. In the odd case, the band defining $\delta^\prime_3$ goes from $v_3$ to $v_2$ along $\nu_5\bar e'_4\bar e'_{10}\bar\nu_8$, between the two outer pairs of pants.

On $D_i$, denote the bands of its two holes by $e_f,e_g$. From Table~\ref{input}, write $a_i\sim e_f u e_g\bar u$ with $u$ as short as possible. This gives the arc from the point before $\bar e_f$ to the point before $\bar e_g$. For example, the arc from $h_2$ to $v_1$ in $D_{21}$ reads $\bar e_7\bar e_{12}$. In $V,H$, the arcs from $v_4$ to $v_2$ and from $v_3$ to $v_1$ read $\bar e_{11}\bar e_{14}e_5e_7$ and $\bar e_7\bar e_{12}$.

Apply the twists of Section~\ref{locating} using the second formula of~\eqref{action}. For the odd $T_3^*$ use the image of the arc of $D'_8$ under $t'_{18}$, so for $T_3$ this is just the original arc of $D'_8$. On the image of $V'$ apply one more twist about $\eta_3$ to its arc. Join endpoints by the $\nu_j$, reversing paths as necessary and transporting endpoints on the second disk along the contracted band. Write $l_i$ for the resulting longitude. We use $\lambda_i=l_i$ except for
\[
\begin{array}{c|l}
 \text{even} & \lambda_3=t_{\alpha_5}^{2}(l_3),\\
 \text{odd} & \lambda_2=t_{\alpha_3}(l_2),\quad
 \lambda_3=t_{\alpha_4}^{-1}t_{\alpha_5}^{-1}(l_3),\quad
 \lambda_4=t_{\alpha_3}^{-2}(l_4).
\end{array}
\]
In particular, in the even case $l_3=t'_1\iota(\lambda_1)$ and $l_4=t'_8t'_5\iota(\lambda_2)$.

For example, restore the bands and start at $\alpha_4$ in the even embedding in Figure~\ref{cutfirst}:
\[
 \bar\nu_4\,(\bar e_{11}\bar e_{14}e_5e_7)\,
 \bar\nu_1\,(e_{12}\bar e_{13}e_7e_{13})\,
 \nu_6\,(e'_7e'_{13}\bar e'_6),
\]
giving $\lambda_1=c_{19}^0$ by Table~\ref{marking}. From this we get $c_{20}^0$ by~\eqref{four} as follows.
\[
\begin{aligned}
 x_{14} \bar x_{22} \bar x_{4} x_{3} \bar x_{10}&\xrightarrow{t_{\eta_1}} x_{14} x_{18} \bar x_{1} x_{3} x_{20} \bar x_{10} x_{11} \bar x_{10}
 \xrightarrow{t_{\alpha_6}^{-1}} x_{18} \bar x_{1} x_{3} x_{20} \bar x_{10} x_{11} \bar x_{10}\\
 &\xrightarrow{t_{\alpha_4}^{-1}} \bar x_{1} x_{3} x_{20} \bar x_{10} x_{11} \bar x_{10}
 \xrightarrow{t_{\alpha_1}^{-1}} \bar x_{1} x_{3} x_{20} \bar x_{10}.
\end{aligned}
\]

For each fiber, the file \texttt{pencils.g} gives a single change of basis taking the words read off from Figure~\ref{cycles0} or~\ref{cycles1} to those of Table~\ref{evenwords} or~\ref{oddwords}, respectively, including $\alpha_3$ from Table~\ref{marking} and all eight labeled boundary classes.

\begingroup
\setlength{\parskip}{4pt}
\subsection{The fundamental groups}
We are now ready to prove Proposition~\ref{groups}. Let $w_i=w_i^\eps$ and $s_j$ be the words for $c_i^\eps$ and $\delta_j$ in Tables~\ref{evenwords} and~\ref{oddwords}. For a regular fiber $F_\eps$, as in Section~\ref{topology}, we have
\begin{align*}
 \pi_1(X_\eps\setminus F_\eps)&=\langle x_1,\ldots,x_{25}\mid w_1,\ldots,w_{44}\rangle,\\
 \pi_1(X_\eps)&=\langle x_1,\ldots,x_{25}\mid w_1,\ldots,w_{44},s_1,\ldots,s_8\rangle .
\end{align*}
In Figure~\ref{traces} we have drawn two consecutive vanishing cycles on $T_5$ in each case.

\begin{figure}[!htb]
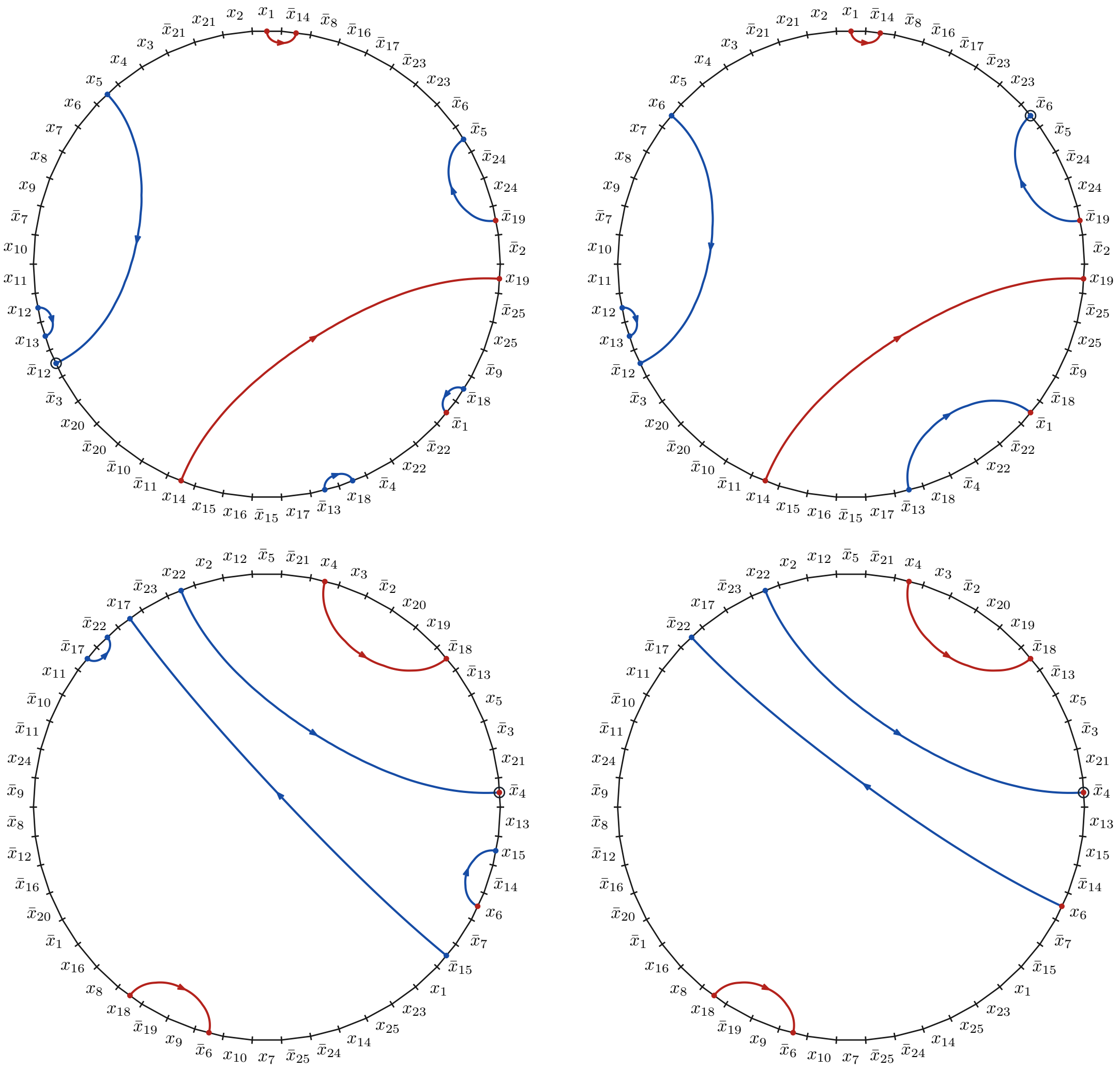

\centering
\includegraphics[page=28,width=.427\linewidth]{figures.pdf}\hspace{.04\linewidth}\includegraphics[page=29,width=.427\linewidth]{figures.pdf}\par\smallskip
\includegraphics[page=30,width=.427\linewidth]{figures.pdf}\hspace{.04\linewidth}\includegraphics[page=31,width=.427\linewidth]{figures.pdf}
\caption{Tracing $c_{34}^0,c_{35}^0$ (top) and $c_{11}^1,c_{12}^1$ (bottom) from the circled ends. The paths common to each pair are in red.}\label{traces}
\end{figure}
Tracing these curves in the two polygons, we get
\[
\begin{aligned}
 \eps=0\qquad &w_{34}=\bar x_{12} x_{13} x_{18} \bar x_{1} \bar x_{14} x_{19} \bar x_{5}, & w_{35}&=\bar x_{6} \bar x_{12} x_{13} \bar x_{1} \bar x_{14} x_{19},\\
 \eps=1\qquad &w_{11}=\bar x_{4} \bar x_{18} \bar x_{6} x_{15} x_{17} \bar x_{22}, & w_{12}&=\bar x_{4} \bar x_{18} \bar x_{6} \bar x_{22}.
\end{aligned}
\]
Move $\bar x_5$ to the front of $w_{34}$ and cancel the common path $\bar x_{1} \bar x_{14} x_{19}$ to get $\bar x_{5} \bar x_{12} x_{13} x_{18}=\bar x_{6} \bar x_{12} x_{13}$. In the odd case we immediately get $x_{15}x_{17}=1$.

For the surgeries in the Addendum we will need a slightly different presentation. We add a generator $\zeta$ that commutes with $\alpha_3$. In our marking, $\alpha_3$ is $\bar x_6 x_5$ in the even case and $\bar x_{23}$ in the odd case (Table~\ref{marking}).

Now insert $\zeta$ once into each of the four words of $P_4$. We keep the names $w_i$ for the new words. In Table~\ref{evenwords}, put it after $\bar x_2 x_5$ in $w_{38},w_{39},w_{40}$, and after $\bar x_2 x_6$ in $w_{41}$. In Table~\ref{oddwords}, put it after $\bar x_1\bar x_{15}$ in $w_{15},\ldots,w_{18}$. Call the resulting group $\Gamma_\eps$.

Now set $\zeta=\alpha_3^{d-1}$. By~\eqref{action}, this applies $t_{\alpha_3}^{d-1}$ to the four curves of $P_4$. Denote this quotient by $G_{\eps,d}$; in particular, $G_{\eps,1}=\pi_1(X_\eps)$.

\begin{proof}[Proof of Proposition~\ref{groups}]
Set $\zeta=1$ in Lemmas~\ref{oddgroup} and~\ref{evengroup} below to get the first assertion.

For the mod~$2$ assertion, first take the even case. Use the homomorphism $\pi_1(\Sigma_9^8)\to\Z_2$ given by
\[
 x_i\longmapsto
 \begin{cases}
  1 &\text{if }i\in\{3,4,9,12,14,16,17,20,21,22,23,24,25\},\\
  0 &\text{otherwise}.
 \end{cases}
\]
By Table~\ref{evenwords}, all $w_i$ map to $0$ and all $s_j$ to $1$. In the odd case Table~\ref{oddwords} gives the following equality in $H_1(\Sigma_9^8;\Z)$, which we will use again in the Addendum.
\begin{equation}\label{oddmeridian}
 [s_5]=[w_{10}]-[w_{11}]+[w_{13}]-2[w_{33}]+[w_{34}]-[w_{39}]-[w_{40}].\qedhere
\end{equation}
\end{proof}

\begin{lemma}[Odd case]\label{oddgroup}
The group $\Gamma_1$ is cyclic, generated by $x_{23}=\zeta=\bar\alpha_3$.
\end{lemma}
\begin{proof}
Write $w=x_{23}$ and put
\[
 a=x_4,\quad b=x_{16},\quad t=x_{15},\quad q=bw,\quad
 g=x_7,\quad y=x_{12},\quad h=x_{24},\quad p=x_{25}.
\]
Figure~\ref{traces} gives $x_{17}=\bar t$. The relators $w_{38},w_{44},w_{40}$ give $x_3=x_{10}=1$ and $x_5=a$. We then compare $w_{13},w_{14}$ to get $tw=wt$. From $w_{27},w_{28},w_{26}$ we get $x_{20}=\bar w$, $x_{21}=\bar q$ and $bw=wb$.

Now put $A=\bar x_1$ and $c=x_{13}a$. We use $w_{39},s_5$, followed by $w_{33}$, to obtain
\[
 A=ac=q a\bar q,\qquad t=w\bar a\bar w A,\qquad\text{so}\quad b a\bar b=a t.
\]
Let us write $r=x_{18}$, $s=x_{19}$, $B=x_8$, $n=x_9$ and put $D=\bar b B$, $L=yD\bar y$. By $s_3,w_{36},s_2$, respectively, we get
\[
 sr=\bar w A\bar t x_{13},\qquad x_2=\bar c t\bar A,\qquad L=c\bar t c .
\]
Next, $s_1$ gives $x_{11}=gx_6$. Comparing $w_{41},w_{42}$, we get $\bar t x_{11}h x_{14}=b g$. We substitute this in $w_{43}$ to get $b x_{11}w=1$, so $x_{11}=\bar q$. Now $w_{42}$ reads $n=p\bar B$, and $s_7$ gives $p=qgt\bar g$.

To see that $n=qt$, we use $c_{22}^1=a'_{14}$ in $Z_1$. Since each vanishing cycle of $P_1$ is trivial in $\Gamma_1$, twisting about it does not change the class of a loop in this quotient. So we can replace $a'_{14}$ by $P_1(a'_{14})$. From~\eqref{local} the latter is $t'_{15}(a'_{14})$, whose word we read using~\eqref{action}:
\[
 x_7x_6x_{18}x_{19}x_9\bar x_8 x_{16}x_{23}x_{17}\bar x_{23}\bar x_{16}x_8\bar x_9\bar x_{19}\bar x_{18}x_9\bar x_{10}.
\]
Put $R=rsn\bar B$. As $gx_6=\bar q$ and $x_{17}=\bar t$, we get $\bar q R q\bar t\bar q\bar R n=1$. But $R=1$ by $s_8$, giving $n=qt$.

We then compare the four words $w_{15},\ldots,w_{18}$ after the insertion. They all start with $A\bar t\zeta$. Cancel this initial word to get
\begin{equation}\label{oddcomp}
       \bar q h=t h\bar p b=w\bar q h\bar p b^2=w t h\bar p^2 b^3 .
\end{equation}
Use the second expression in the third and compare the result with the fourth: this gives $bp=pb$. The first three also give $h\bar b p\bar h=qt$ and $h\bar b^2p\bar h=w$. Taking their quotient, we get $h b\bar h=bt$.

We next have $\bar h w h=A w\bar A$: use $\bar q h=\bar\zeta t\bar A$ from $w_{15}$ and the fact that $\zeta$ commutes with $w$. Thus
\[
                p=b^2 A w\bar A=b q a t\bar c\bar a,
\]
where we used $A=q a\bar q$ and $ba=atb$.

Let us now use the genus--$3$ pencil. In $w_7,w_8$ the subwords preceding $\bar y,D\bar y$ equal $y,y\bar D$, respectively. Substituting in $w_1,\ldots,w_6$ gives
\[
 U y V=y,\qquad U y\bar D V=y\bar D,\qquad
 \begin{array}{c|cc}
     & U&V\\ \hline
 w_1,w_2&a&h\bar D\\
 w_5,w_6&a q a&h\bar p\\
 w_3,w_4&a q a^2&h\bar t\bar p h .
 \end{array}
\]
Thus $D$ commutes with each $V$, hence with $h,p,t$, and $L$ with each $U$, hence with $a,q,c$. In particular $t=c^2\bar L$. Solving for the conjugates of $h,p,t$ in this order gives
\begin{equation}\label{oddconj}
 y h\bar y=\bar a L,\qquad y p\bar y=a q L,\qquad y t\bar y=\bar q c q L .
\end{equation}
Now $p$ commutes with $B=bD$, so $p=nB=Bn$. With $v=\bar c t=c\bar L$ we have
\[
             p=B n=q g t\bar g=b q a v\bar a .
\]

Let $H=\langle a,b,q,h\rangle$, which by the above equalities contains $w,A,c,t,L,p,n,B,D$. We use the following observation to show first that $[q,t]=1$ and then that $L=1$. If $u,g u\bar g\in Z(H)$, then $g u\bar g=u$. Indeed, by $w_{31},w_{41},w_{42}$ and $w_{12},w_{23}$,
\[
 r=p x_{14}\bar t w\bar a q,\qquad h x_{14}=q t b g,\qquad
 e:=x_{22}=\bar a\bar r q g=\bar r n\bar D w\bar t^2 .
\]
Thus $r\in H g H$, so $r u\bar r=g u\bar g$. The first expression for $e$ gives $e u\bar e=u$, and the second gives $r u\bar r=u$.\par

Put $k=\bar t q t\bar q$. Since $w$ commutes with $t,b$, we have $bt\bar b=tk$. Conjugating $c=\bar a q a\bar q$ and $L=c\bar t c$ by $b$ gives
\[
              b c\bar b=\bar t c t k=c k,\qquad b L\bar b=L k .
\]
Since $L$ commutes with $a,q,t$, it also commutes with $k$. Conjugating by $b$, we see that $Lk$ commutes with $at,q,tk$. Canceling $L$, we get that $k$ commutes with $t,q,a$. Conjugating $k=\bar t q t\bar q$ by $b$ now gives $bk\bar b=k$. Since $bn\bar b=nk$ and $bp=pb$, we have $bB\bar b=B\bar k$. Thus $k=[b,\bar D]$ as $B=bD$. Now $hk\bar h=[bt,\bar D]=k$ since $D$ commutes with $h,t$. Hence $k\in Z(H)$.

Since $B=bD$ commutes with $n=qt$ and $D$ commutes with $t$, we have $Bt\bar B=tk$ and $Bq\bar B=q\bar k$. Thus $[q,B]=[q,n]=k$, so $[q,p]=k^2$. On the other hand, $qa\bar q=ac$ gives
\[
     bqac(qv\bar q)\bar c\bar a=q p\bar q=p k^2=bqav\bar a k^2 .
\]
Since $v=c\bar L$ commutes with $c$, we get $qv\bar q=vk^2$ and $qc\bar q=ck^2$. Thus $wc\bar w=ck$ and, as $v=\bar c t$, we have $[v,w]=k$.

By $w_{10}$ we have $gv\bar g=b$, and comparing $w_{12},w_{13}$ gives $qg w\bar g\bar q=\bar s\bar r=n\bar B$. It follows that
\[
           (qg)k\overline{qg}=(qg)[v,w]\overline{qg}=[b,n\bar B]=k^2 .
\]
Thus $g k\bar g=k^2$ and our observation gives $k=1$.

Now $c$ commutes with $q,b$ and $t$ commutes with $p=Bqt$. By~\eqref{oddconj}, $cL$ commutes with $aqL$, so $c$ commutes with $a$ as well. Comparing $p=bqv=bDqt$ gives $D=\bar c$, so $h$ commutes with $c$. It also commutes with $t$ by~\eqref{oddconj}, since $\bar a L$ commutes with $cL$. Thus $c,v\in Z(H)$. Comparing $p=bqv=qgt\bar g$, where $t=cv$ and $gv\bar g=b$, gives $gc\bar g=v$. Our observation gives $c=v$, so $L=1$ and hence $D=1$. Now $bqv=p=bqt$, so $v=t$ and $c=1$. It follows that $t=b=B=1$.

We are left with $p=q=w$ and $A=a$. Hence $w$ commutes with $a,h$. It commutes with $g$ too, since $qg w\bar g\bar q=n\bar B=w$. It then commutes with $r$ and $e$ as well. By $w_8$ we have $y=\bar x_{13}\bar g A e\bar p D$, so it commutes with $y$ too.

We now use~\eqref{oddconj} to get $w=y p\bar y=a w$. Thus $a=1$, and hence $h=1$. Since $e=\bar r w^2=\bar r w g$, we get $g=w$, followed by $x_{14}=w^2$ and $r=w^5$. The word $w_{15}$ now gives $\zeta=w$. So all generators are powers of $w$.
\end{proof}

\begin{lemma}[Even case] \label{evengroup}
The group $\Gamma_0$ is cyclic, generated by $x_1=\alpha_3=\bar\zeta$.
\end{lemma}

\begin{proof}
Put $G=\Gamma_0$. First use the boundary relators $s_3,\ldots,s_8$ to set $x_{20}=\cdots=x_{25}=1$. We eliminate these six generators and write
\[
 g=x_7,\quad m=x_{13},\quad n=x_{14},\quad r=x_{18},\quad s=x_{19},
 \qquad p=nx_1,\quad b=rn,\quad B=bn .
\]
Also write $c=\bar p n p=\bar x_1 n x_1$ and $L=\bar x_{12}$. By $w_{42},w_{20},w_{19},w_{9},w_{29}$ we have, respectively,
\[
 x_{16}=s,\quad x_3=x_1x_{10},\quad x_4=x_1n,\quad
 x_{11}=\bar x_1\bar n,\quad x_2=x_1x_6s .
\]
Now $w_{21},w_{22}$ give $x_{10}p=nrn=rn^2=B$. In particular, $r$ and $n$ commute. The word $w_{23}$ gives $x_{10}L=b\bar x_1$, so $\bar L=x_1 n\bar x_1\bar n=\bar n p n\bar p$. We then compare $w_{35},w_{36}$ and use $w_{33}$ to get
\[
 L=m c\bar m,\qquad x_6=m\bar x_1s,\qquad x_5=mr\bar x_1s .
\]
Thus the relation $\bar x_5 L m r=\bar x_6 L m$ from Figure~\ref{traces} reduces to $\bar r c r=c$, i.e., $[r,c]=1$.

Put $z=m x_1\bar m\bar x_1$ and $y=s\bar x_{17}$. Comparing $w_7,w_8$ gives $g=x_{10}m s\bar m\bar x_{10}$. In the other three pairs $w_1,w_2$, $w_5,w_6$ and $w_3,w_4$, the same comparison shows that $g$ commutes with $x_{10}$, $x_{10}\bar p$ and $x_{10}^2L\bar p$, respectively. Thus
\[
 g=m s\bar m,\qquad [g,p]=[g,B]=[g,L]=1 .
\]
Put $Z=x_{10}m\bar x_6\bar x_1=x_{10}\bar g z$. By $w_7,w_5,w_1,w_3$, respectively,
\[
 x_8=Zy=x_{10}\bar p Zx_{15}y
       =\bar g^2 x_{10}Zx_{15}
       =x_{10}^2L\bar p Zx_{15}\bar n x_{15}.
\]
Canceling common factors we obtain
\begin{equation}\label{evconj}
 Zx_{15}\bar Z=p\bar x_{10},\qquad z y\bar z=\bar g^2p,\qquad
 z n\bar z=g^2L.
\end{equation}

Next put $t=x_6s\bar x_6=m\bar x_1s x_1\bar m$. By $w_{10}$ we have $n\bar t\bar p g p=1$, so $t=gn$. By $w_{30},w_{31}$,
\[
 t x_1 b\bar x_1=B=t^2mr\bar m.
\]
Thus $p b\bar p=n\bar t B\bar n=\bar g b$. By $w_{28}$ we have $\bar x_9 x_8=\bar n\bar r s$.\par

From $w_{26},w_{27}$ we get, respectively,
\begin{equation}\label{evo}
 x_{15}=n\bar m p\bar b
       =n\bar m x_1 n\bar s x_1\bar r\bar x_1 .
\end{equation}
Writing $u=x_1r\bar x_1$, these equalities give $us=rn\bar c n$. Hence by $w_{14}$,
\begin{equation}\label{evy}
 y=us\bar c=r(n\bar c)^2 .
\end{equation}

We claim that $K=\langle p,b,n\rangle$ is all of $G$. Note that $x_1=\bar n p$, $r=b\bar n$ and $s=\bar u rn\bar c n$ belong to $K$. We first show that $\bar m K m\subseteq K$.

As $g=[b,p]$, we have $A=\langle b,g\rangle\leq K$. Both $p$ and $n=\bar b B$ normalize $A$, since $p b\bar p=\bar g b$, $[p,g]=1$ and $B$ centralizes $A$. Thus $A$ is normal in $K$.

Put $h=\bar b g b$ and $C=\bar p Bp$. As $B,C$ centralize $A$ and $r=b^2\bar B$ commutes with $c=\bar b\bar g C$, we have
\[
 [b^2,\bar b\bar g]=[\bar B,C]^{-1}\in Z(A).
\]
So $b^2$ is central in $A/Z(A)$. We conjugate by $p$, which normalizes $A$. We conclude that $\bar p b^2p=(gb)^2=gb^2 h$ is central there as well, and it follows that $[h,g]\in Z(A)$.

Conjugation by $b$ interchanges $g,h$ modulo $Z(A)$, and thus sends $[h,g]$ to its inverse. We just saw that this commutator is central. Hence $[h,g]^2=1$.

Write $n\bar c=h B\bar C$ and $\bar c n=g\bar C B$. Both $B\bar C$ and $\bar C B$ centralize $A$. Their quotient is $(B\bar C)^{-1}(\bar C B)=[\bar B,C]^{-1}\in Z(A)$, so these two factors commute.

We now return to~\eqref{evy}. Using that $r$ commutes with $n,c$, we get
\[
 [y,\bar n y n]=[(n\bar c)^2,(\bar c n)^2]=[h^2,g^2]=[h,g]^4=1 .
\]
Conjugate this equality by $z$. Using~\eqref{evconj} and $[g,p]=[g,L]=1$, we obtain $[p,\bar L p L]=1$, or $\bar L p L\bar p=\bar p\bar L p L$.

Now use $\bar p L p=\bar n c$ to write conjugation by $p$ as
\[
 c\longmapsto n,\quad n\longmapsto n\bar L,\quad L\longmapsto L\bar c n L .
\]
Since we can solve for $n,L,c$ in this order, $p$ normalizes $J=\langle A,c,n,L\rangle$.

We now have $\bar m J m\subseteq K$. Indeed, $n=\bar g t$, $b=B\bar n$ and
\[
 \bar m g m=s,\quad \bar m t m=\bar x_1s x_1,\quad
 \bar m Bm=(\bar x_1s x_1)^2r,\quad
 \bar m Lm=c,\quad \bar m c m=\bar x_1s^2 c x_1 ,
\]
where the last equality follows by expanding $z n\bar z=g^2L$. By~\eqref{evy}, $y\in J$. As $x_1=\bar n p$ normalizes $J$, we get from~\eqref{evconj}
\[
 \bar m p m=s^2 x_1\big(\bar m(\bar x_1 y x_1)m\big)\bar x_1\in K.
\]
As $b,n\in J$, this proves $\bar m K m\subseteq K$, or $K\subseteq mK\bar m$. Thus $Z=x_{10}\bar g m x_1\bar m\bar x_1$ lies in $mK\bar m$, as does $x_{15}=\bar Zp\bar x_{10}Z$ by~\eqref{evconj}. But $x_{15}=n\bar m p\bar b$ by~\eqref{evo}, so $m\in mK\bar m$, whence $m\in K$. This accounts for all the $x_i$, and $w_{40}$ gives $\zeta\in K$ as well.

In $G/A$ we have $b=g=1$. Since $s,t$ are conjugate to $g$ and $t=gn$, we get $s=t=n=r=1$, so $y=1$ by~\eqref{evy} and $p=1$ by~\eqref{evconj}. Hence $G=A$.

In $G/Z(G)$ the images of $g,h$ commute and are interchanged by $b$, so they generate an abelian normal subgroup. It contains the image of $t$, a conjugate of $g$, and hence that of $b=B\bar t g$ since $B$ is central. Thus $G/Z(G)$ is abelian and $g=[b,p]$ is central. It follows that $G=\langle b,g\rangle$ is abelian and $g=1$.

We now have $s=t=n=1$, so $p=y=r=b=x_1$ by~\eqref{evconj} and~\eqref{evy}. Hence $x_{10}=B\bar p=1$ and $x_{15}=p$ by~\eqref{evconj}. As $x_2=x_5=m$ and $\alpha_3=\bar x_6 x_5=p$, the relation $w_{40}$ reads $\zeta p=1$.
\end{proof}

\begin{remark}\label{gapcheck}
The ancillary file \texttt{pencils.g} verifies Remark~\ref{directcheck}, Proposition~\ref{groups} and Lemmas~\ref{oddgroup} and~\ref{evengroup} in GAP~\cite{GAP}. It also checks that $P_4$ preserves the oriented curve $\alpha_3$, giving~\eqref{cyclicword} for all $d$. Even omitting $[\zeta,\alpha_3]=1$, a coset enumeration followed by Tietze transformations reduces the presentation of $\Gamma_\eps$ to one generator and no relations.
\end{remark}

\endgroup

\stepcounter{section}
\clearpage
\section*{Addendum. Higher summands and infinite families}

By passing to cyclic covers we extend Theorem~\ref{main} to any odd number of summands.

\enlargethispage{2\baselineskip}
\begin{mainthm}\label{larger}
For every $d\geq1$ there are genus--$9$ Lefschetz pencils $(Y_{\eps,d},f_{\eps,d})$, $\eps=0,1$, with eight base points, where the $Y_{\eps,d}$ are symplectic $4$--manifolds with $\pi_1(Y_{\eps,d})=\Z_d$. Their monodromies are given in $\Mod(\Sigma_9^8)$ by the positive factorizations
\begin{equation}\label{cyclicword}
\begin{aligned}
 t_{c_{44}^0}t_{c_{43}^0}t_{c_{42}^0}\,\bigl(t_{c_{41}^0}t_{c_{40}^0}t_{c_{39}^0}t_{c_{38}^0}\bigr)^{t_{\alpha_3}^{d-1}}\,
 t_{c_{37}^0}\cdots t_{c_1^0}
 &=t_{\delta_1}\cdots t_{\delta_8},\\
 t_{c_{44}^1}\cdots t_{c_{19}^1}\,\bigl(t_{c_{18}^1}t_{c_{17}^1}t_{c_{16}^1}t_{c_{15}^1}\bigr)^{t_{\alpha_3}^{d-1}}\,
 t_{c_{14}^1}\cdots t_{c_1^1}
 &=t_{\delta_1}\cdots t_{\delta_8},
\end{aligned}
\end{equation}
where in each case we have conjugated just the four twists of $P_4$ in~\eqref{new}.

Pulling back to the universal covers and separating the critical values, we get genus--$(8d+1)$ Lefschetz pencils with $8d$ base points on minimal symplectic $4$--manifolds homeomorphic but not diffeomorphic to $\#_{2d-1}(S^2\times S^2)$ and $\#_{2d-1}(\CP\#\CPb)$, respectively. Their monodromies~\eqref{liftedword} in $\Mod(\Sigma_{8d+1}^{8d})$ are products of $44d$ positive twists about nonseparating curves.
\end{mainthm}

\begin{proof}
For $d\in\Z$, replace $\lambda_4$ on $T_4$ in Figure~\ref{Tfour} by $t_{\alpha_3}^{d-1}(\lambda_4)$. By~\eqref{local}, $P_4=K_4^{-1}Q_4$ fixes the oriented curve $\alpha_3$. This gives~\eqref{cyclicword} with $Y_{\eps,1}=X_\eps$. For $d>1$ the conjugation amounts to a fibered Luttinger surgery~\cite[Section~4]{BL} along the Lagrangian torus $L_\eps$ traced by $\alpha_3$ around the four critical values of $P_4$.

By Lemmas~\ref{oddgroup} and~\ref{evengroup}, $\Gamma_\eps$ is generated by $\alpha_3=\bar\zeta$. To see that it is infinite cyclic, send $\zeta$ to $(-1)^{\eps+1}$ and $x_1,\ldots,x_{25}$ to the respective entries of
\[
\begin{aligned}
 \eps=0\quad &(1,-1,1,1,-1,-2,0,1,2,0,-1,0,-1,0,1,0,-1,1,0,0,0,0,0,0,0),\\
 \eps=1\quad &(0,0,0,0,0,-2,1,0,1,0,-1,-5,0,2,0,0,0,5,-6,-1,-1,-3,1,0,1).
\end{aligned}
\]
Indeed, before inserting $\zeta$, the four words of $P_4$ and $\alpha_3$ have sum $(-1)^\eps$ and all other relators have sum zero. Setting $\zeta=\alpha_3^{d-1}$ now gives an isomorphism $\chi_\eps\colon\pi_1(Y_{\eps,d})=G_{\eps,d}\to\Z_d$.

\smallskip\noindent\emph{Pulling back the pencils:}\quad Let $F$ be a regular fiber in $Y=Y_{\eps,d}$. Since $\pi_1(F)\to\pi_1(Y)$ is onto, the preimage $\widetilde F$ in the universal cover $\widetilde Y$ is connected of genus $8d+1$. In $d$ copies of the polygon~\eqref{polygons} run the band $x_i$ from sheet $j$ to sheet $j+\chi_\eps(x_i)$. Now the vanishing cycles in~\eqref{cyclicword} and the $\delta_i$ all map to zero. Each therefore has $d$ disjoint lifts, which we denote by $\widetilde c_{i,j}$ and $\widetilde\delta_{i,j}$. The lifted relation is
\begin{equation}\label{liftedword}
 \textstyle
 \bigl(\prod_{j\in\Z_d}\, t_{\widetilde c_{44,j}}\bigr)\,\cdots\,
 \bigl(\prod_{j\in\Z_d}\, t_{\widetilde c_{1,j}}\bigr)
   =\prod_{i=1}^8\,\prod_{j\in\Z_d}\, t_{\widetilde\delta_{i,j}}
    \quad\text{in }\Mod(\Sigma_{8d+1}^{8d}).
\end{equation}
To obtain this relation, we lift each twist to be the identity off the preimage of its annulus. We then lift the isotopy. There is no choice of deck transformation left, since one fixing a boundary point is the identity.

Note that each $\widetilde c_{i,j}$ is nonseparating: its image is homologically essential in the closed fiber. We separate the critical values by a small perturbation.

We now look at the topology of the cover. We have $b_1(Y)=0$ and $\mathrm e(Y)=4$. As in Section~\ref{topology}, this gives $\sigma(Y)=0$ and $c_1(Y)=-\PD[F]$ modulo torsion. Pulling back kills the torsion, so $c_1(\widetilde Y)=-\PD[\widetilde F]$ integrally. The same argument as before proves that $\widetilde Y$ is minimal symplectic and irreducible. Its invariants are $\mathrm e(\widetilde Y)=4d$ and $\sigma(\widetilde Y)=0$.

We then have $b_2^\pm(\widetilde Y)=2d-1$ and $w_2(\widetilde Y)=\PD[\widetilde F]\bmod 2$. For the even case, take the homomorphism to $\Z_2$ from the proof of Proposition~\ref{groups}. It kills $\alpha_3$, so it still kills the vanishing cycles and sends a meridian to $1$. Pull it back to the cover. The exact sequence in Section~\ref{topology} now gives $[\widetilde F]=0$ modulo $2$.

For the odd case, we still have~\eqref{oddmeridian}. Thus a meridian vanishes in $H_1(Y\setminus F;\Z)$. Let us see why it vanishes upstairs too. Put $H=\pi_1(Y\setminus F)$ and $L=\pi_1(\widetilde Y\setminus\widetilde F)$. As $\widetilde Y$ is simply connected and $\widetilde F$ is connected, a meridian generates $L/L'$.

The deck group preserves the orientation of this meridian. Hence $L/L'$ is central in $H/L'$, with cyclic quotient $H/L=\Z_d$. It follows that $H/L'$ is abelian, so $H'=L'$. Our meridian lies in $L'$, as desired. The same exact sequence then gives $w_2(\widetilde Y)\ne 0$.

For $d>1$ we now appeal to Freedman~\cite{F} and irreducibility. The case $d=1$ is Theorem~\ref{main}.
\end{proof}

\begin{remark}\label{earlier}
For odd $n\geq3$, infinite families on both $\#_n(S^2\times S^2)$ and $\#_n(\CP\#\CPb)$ were constructed by the first author in~\cite[Theorem~A]{B0}. These include infinitely many symplectic and infinitely many nonsymplectic irreducible exotica. Earlier signature-zero examples with larger topology appear in~\cite{APspin,APspinII,APS,ASY,BH,BH0,Chen,MRT,MT,MT2,Pgeo,Pspin}; see also the references there.
\end{remark}

Let us return to $d=1$ and vary the surgery coefficient along $L_\eps$, as in~\cite{ABP,BayK,FPS,FSpin}.

\begin{mainthm}\label{infinite}
For $\eps=0,1$, surgeries along the Lagrangian torus $L_\eps\subset X_\eps$ give infinitely many pairwise nondiffeomorphic $4$--manifolds homeomorphic to $X_\eps$, none of which admits a symplectic form inducing the given orientation.
\end{mainthm}

\begin{proof}
For this proof put $X=X_\eps$, $L=L_\eps$ and $M=X\setminus\operatorname{int}\nu L$. We need two facts about the torus: it is nullhomologous, and $\pi_1(M)\cong\Z$. Choose a regular fiber $F$ away from $L$. We have $L^2=L\cdot F=0$. Negative definiteness of $F^\perp$ then gives $[L]=0$ in $H_2(X;\Z)$.

We can arrange for $L$ to be Lagrangian as follows. Blow up the base points and start with the usual closed $2$--form positive on the fibers. The restriction to $L$ is exact, so write it as $d\beta$.

Now $\alpha_3$ is nonseparating. We can therefore choose a closed form on a fiber with any prescribed period along it. This lets us extend $\beta$ off $L$, avoiding the sections, so that the extension is closed on every fiber. We do this locally, adding an exact form and a function times a base $1$--form to match $\beta$ on $L$, and then patch by a partition of unity on the base.

Subtract the differential of the resulting extension from our closed $2$--form. It now vanishes on $L$ and still has the same restriction to each fiber. We then add a large multiple of the pullback of an area form on the base and blow down the sections.

\enlargethispage{2\baselineskip}
\smallskip\noindent\emph{The complement of the torus:}\quad Let $\mu$ be a meridian of $L$ and $a$ the Lagrangian push-off of $\alpha_3$, which we can take in the fiber. Writing slopes additively, we claim that
\begin{equation}\label{peripheral}
 \pi_1(M)=\langle\mu\rangle\cong\Z,\qquad a=-\mu.
\end{equation}
We will identify the extra generator $\zeta$ of Appendix~\ref{polygon} with the meridian $\mu$.

Cut the base along the circle surrounding $P_4$. We then remove $\nu L$ from the common boundary. Each side keeps its homotopy type, and their intersection is the mapping torus of $F$ cut along $\alpha_3$.

A section kills the loop around the base circle on either side. Now apply van Kampen. For loops on the cut fiber we identify the two images. A loop crossing $\alpha_3$ needs more care: we have cut its passage through a normal disk, and the two images differ by a meridian for each crossing.

Use the generators on the outside piece. We then read the four inside relators by~\eqref{action}, putting $\mu$ in the places where the twist put $\alpha_3$. The opposite crossing contributes $\bar\mu$, fixing the meridian orientation. Transport along $a$ is well defined since $[\mu,a]=1$.

On the even polygon~\eqref{polygons}, the substitutions are $x_5,x_6\mapsto x_5\mu,x_6\mu$.

On the odd polygon, we send $x_1$ to $x_1\bar\mu$ and keep $x_{15}$ fixed. For the other generators in these four relators, we use $x_i\mapsto\mu x_i\bar\mu$. For instance, the new $w_{15}$ is $\mu\bar x_1\bar x_{15}\mu x_{11}x_{24}\bar\mu$. We move the initial meridian to the end and cancel, leaving $\bar x_1\bar x_{15}\mu x_{11}x_{24}$.

These are the words defining $\Gamma_\eps$ in Appendix~\ref{polygon}, with $\mu$ in place of $\zeta$. To match the even $w_{38}$, we also commute $\mu$ past $a$ on $\partial M$.

We now have a surjection $\Gamma_\eps\to\pi_1(M)$ sending $\zeta\mapsto\mu$ and $\alpha_3\mapsto a$. By Lemmas~\ref{oddgroup} and~\ref{evengroup}, this quotient is cyclic and $a$ is the inverse of the meridian. On the other hand, nullhomology of $L$ gives $H_1(M;\Z)=\Z$, so the meridian has infinite order. This proves~\eqref{peripheral}.

\smallskip\noindent\emph{The surgeries:}\quad Denote filling along a meridian $\gamma$ by $M(\gamma)$. We need the slope $\lambda=\mu+a$, which is zero in the homology of $M$ by~\eqref{peripheral}. Set
\begin{equation}\label{fillings}
 Z=M(\lambda),\qquad X(n)=M(\mu+n\lambda),\quad n\in\Z .
\end{equation}
The original filling is $X(0)=X$. To compare with~\eqref{cyclicword}, recall that partial conjugation imposes $\mu=(d-1)a$. Its meridian is therefore $\mu-(d-1)a$.

\newpage
We can also put $d=0$ or $d=-1$ in the factorizations. This gives $Z$ and $X(-2)$: for the latter, use $\mu-2\lambda=-(\mu+2a)$. We have only changed the sign of the slope.

Both fillings are Luttinger surgeries~\cite{ADK,BL}. So we retain the symplectic form over the common exterior $M$, and the new core tori are Lagrangian. Filling the meridians in~\eqref{peripheral}, we get $\pi_1(Z)=\Z$ and trivial fundamental group for every $X(n)$. The map $H_2(X(n),M;\Z)\to H_1(M;\Z)$ sends the normal disk of the core to the generator $\mu$, and consequently, it is  an isomorphism. The core of the surgery torus is therefore nullhomologous. Moreover, $H_2(M;\Z)$ maps onto $H_2(X(n);\Z)$. Squares can be calculated in the exterior as in Remark~\ref{twisted}, so the parity stays the same. With Euler characteristic and signature also unchanged, Freedman's theorem~\cite{F} identifies the homeomorphism type as that of $X$.

In $Z$ the boundary map is zero. Thus we have a class meeting the core $T$ once, making $[T]$ primitive. The push-off $a$ generates $H_1(Z;\Z)$, again by~\eqref{peripheral}.

\smallskip\noindent\emph{The Seiberg--Witten invariants:}\quad We can recover $X$ from $Z$ by surgery on the primitive Lagrangian torus $T\subset Z$, using the meridian $\lambda-a=\mu$. By~\cite[Theorem~1]{FSpin}, there are already infinitely many diffeomorphism types among the $X(n)$.

Here we can compute the invariant for every $n\geq1$. This will distinguish the oriented types, at most two per unoriented type, and rule out symplectic forms inducing the given orientation.

Write $f=\PD[F]$ in each filling. Section~\ref{topology} gives $K_X=K_{X(-2)}=f$. We first check that a small perturbation basic class of $X(n)$ must be one of $\pm f$.

Let $k$ be such a class. Nonnegative expected dimension gives $k^2\geq 2\mathrm e+3\sigma=8$, so no wall is crossed by small perturbations. We may conjugate to arrange $k\cdot F<0$. Apply the adjunction inequality~\cite[Theorem~1.1]{OS} in the chamber containing $f$:
\[
 8\leq\sqrt{k^2 F^2}\leq -k\cdot F\leq 2g(F)-2-F^2=8 ,
\]
whence $k=-f$ by negative definiteness of $F^\perp$.

\enlargethispage{2\baselineskip}
We now apply the Morgan--Mrowka--Szab\'o product formula~\cite{MMS}. Choose compatible signs and use the chambers determined by $F$. As in~\cite[proof of Theorem~1]{FPS}, \cite[Remark~4]{ABP} and~\cite[proof of Theorem~1]{FSpin}, we get
\begin{equation}\label{surgerySW}
 \big|\operatorname{SW}_{X(n)}(-f)\big|=|A+nB|,\qquad
 A=\operatorname{SW}_{X}(-f),\quad B=\operatorname{SW}_{Z}(-K_Z).
\end{equation}
Here is why the formula has just these terms: By the surjectivity of the exterior, $-f$ is characteristic. Since the core in $X(n)$ is nullhomologous, we see that $-f|_M$ has just one extension. Also, $H^2(M;\Z)$ has no torsion, so the first Chern class determines the restricted $\operatorname{Spin}^c$ structure.

Now consider the filling $Z$. The symplectic forms coincide on $M$, and hence $-K_Z|_M=-f|_M$. The classes to sum over are therefore $-K_Z+2j\PD[T]$.

They all pair equally with the symplectic form, because $T$ is Lagrangian. We have $b^+(Z)=2$, so Taubes' theorem~\cite{Tau,TauGr} leaves only the term $j=0$. Its absolute value is $1$, giving $|B|=1$.

We then use the two symplectic fillings $X$ and $X(-2)$ to determine the sign. The class $-f$ pairs negatively with either symplectic form. Taubes' chamber thus gives $|A|=|A-2B|=1$. Since $|B|=1$, we must have $A=B$, and~\eqref{surgerySW} gives $n+1$ for $n\geq1$.

Finally, suppose that $X(n)$ has a symplectic form $\omega$ inducing the given orientation. Choose the sign in $k=\pm f$ so that $k\cdot[\omega]<0$, and write $k=-K_\omega+2e$. Its invariant is nonzero in Taubes' chamber, so $e\cdot[\omega]\geq0$ by~\cite[Theorem~2.9]{LL}.

It follows that $K_\omega\cdot[\omega]>0$. Thus $-K_\omega$ is a small perturbation basic class with invariant $\pm1$, which contradicts the value we just computed.
\end{proof}

\begin{remark}\label{corelift}
For $d>1$ the core torus in $Y_{\eps,d}$ represents a class of order $d$. Indeed, by~\eqref{peripheral} its meridian generates the kernel $d\,\Z$ of $\pi_1(M)\to\Z_d$. Thus the image of $H^1(M;\Z)$ in $H^2(Y_{\eps,d},M;\Z)=\Z$ is $d\,\Z$, and the generator of the latter group maps to the Poincar\'e dual of the core. Since the push-off $a$ runs along the core and $\chi_\eps(\alpha_3)=(-1)^\eps$, the preimage of the core in the universal cover is a single Lagrangian torus. Its Poincar\'e dual is the pullback of a torsion class and hence vanishes.
\end{remark}

\clearpage
\renewcommand{\bibliofont}{\footnotesize\setlength{\baselineskip}{10.8pt}}
\bibliographystyle{amsplain}
\enlargethispage{2\baselineskip}
\bibliography{exoticbreeding}
\enlargethispage{2\baselineskip}
\end{document}